\documentclass[11pt]{amsart}
\usepackage[T1]{fontenc}
\usepackage[margin=1.04in]{geometry}
\usepackage{lmodern,mathtools,amssymb,enumitem,microtype,graphicx,tikz}
\usepackage[colorlinks=true, allcolors=blue, hypertexnames=false]{hyperref}
\definecolor{mechanismBlue}{RGB}{28,82,105}
\definecolor{mechanismRust}{RGB}{155,67,39}
\numberwithin{equation}{section}
\newtheorem{theorem}{Theorem}[section]
\newtheorem{proposition}[theorem]{Proposition}
\newtheorem{lemma}[theorem]{Lemma}
\newtheorem{corollary}[theorem]{Corollary}
\newtheorem{remark}[theorem]{Remark}
\DeclareMathOperator{\Div}{div}
\setlist[enumerate]{label=\textup{(\roman*)},leftmargin=*,itemsep=3pt}
\allowdisplaybreaks[2]

\title[Interior Blow-Up of Axisymmetric Euler Flows in a Cylinder]{
Interior Blow-Up of Smooth Axisymmetric Euler Flows in a Cylinder
}
\date{December 9, 2026}

\author{Jeaheang Bang}
\address{Institute for Theoretical Sciences, Westlake University, 600 Dunyu Road, Xihu District, Hangzhou 310030, Zhejiang Province, P.R. China. \newline Westlake Institute for Advanced Study, 18 Shilongshan Road, Xihu District, Hangzhou 310024, Zhejiang Province, P.R. China.
}
\email{jhbang@westlake.edu.cn}

\author{Alexey Cheskidov}
\address{Institute for Theoretical Sciences, Westlake University, 600 Dunyu Road, 310030 Hangzhou, Zhejiang, China}
\email{cheskidov@westlake.edu.cn}

\author{Hedong Hou}
\address{Department of Mathematics, R\"amistrasse 101, ETH Z\"urich, 8092 Z\"urich, Switzerland}
\email{hedong.hou@math.ethz.ch}

\begin{document}
\begin{abstract}
    We construct smooth pure-swirl initial data for the three-dimensional incompressible Euler equations in the region between two coaxial cylinders, with periodicity along their common axis. The resulting axisymmetric solution develops a singularity in finite time. As the singular time approaches, the axial vorticity tends to minus infinity along a particle trajectory that stays a positive distance from both walls. Our multiscale construction uses conservation of angular momentum along particle paths. At each scale, a wave steepens the radial gradient of angular momentum and generates the shear that amplifies the next wave.
\end{abstract}

\maketitle

\section{Introduction}\label{sec:intro}
Let $0<r_-<r_+$ and $\mathcal D=\{x\in\mathbb T\times\mathbb R^2:r_-\leq r\leq r_+\}$ be a cylinder, where $\mathbb T=\mathbb R/\mathbb Z$ denotes the 1-dimensional torus. Take the cylindrical coordinates
\[ z:=x_1, \qquad r:=(x_2^2+x_3^2)^{1/2}, \qquad \theta:=\arctan(x_3/x_2), \]
and the oriented orthonormal frame
\[
 \mathbf e_1=(1,0,0),\qquad \mathbf e_r=(0,\cos\theta,\sin\theta),
 \qquad \mathbf e_\theta=\mathbf e_1\times\mathbf e_r.
\]

Consider the incompressible Euler equations
\begin{equation}\tag{E}\label{intro:euler}
\begin{cases}
 \partial_tu+(u\cdot\nabla)u+\nabla p=0 & \text{in }\mathcal D^\circ, \\
 \Div u=0 & \text{in }\mathcal D^\circ, \\
 u\cdot\mathbf e_r=0 & \text{on }\{r=r_\pm\}, \\
 u(0)=u_0, \quad \Div u_0 = 0.
\end{cases}
\end{equation}
An \emph{axisymmetric solution} $u$ is of the form
$u=u^z\mathbf e_1+u^r\mathbf e_r+u^\theta\mathbf e_\theta$, with all three
components independent of $\theta$. A \emph{pure swirl} has $u^z=u^r=0$.
Smooth divergence-free data tangent to the walls admit a unique local smooth solution
\cite{bb,ebin}. By uniqueness, rotational symmetry persists.
For $x\in\mathcal D$, write $X(t,x)$ for the solution of $\partial_tX=u(t,X)$, $X(0,x)=x$,
and $\omega_z=(\nabla\times u)\cdot\mathbf e_1$ for axial vorticity.

We construct smooth pure-swirl initial data for which the corresponding Euler solution develops a singularity in finite time. The axial vorticity tends to $-\infty$ along a particle trajectory that stays a positive distance from both walls. 

\subsection{Main result}\label{sec:main}
For $0\leq t<T_*$, define
\[ \Lambda(t) := \log\frac{eT_*}{T_*-t},\qquad \beta_* := \frac{2\log 2}{\log(11/10)},\qquad R(t) := \frac{\Lambda(t)^{\beta_*}}{(T_*-t)^2}. \]
\begin{theorem}[Finite-time blow-up of smooth axisymmetric solutions]
\label{intro:main}
There exist a smooth divergence-free pure-swirl datum $u_0 \in C^\infty(\mathcal D)$, a time $0<T_*<\infty$, and a point $x_*\in\mathcal D^\circ$ such that the following properties hold.
\begin{enumerate}
\item \emph{(Regularity)} The axisymmetric solution $u$ to the Euler equations \eqref{intro:euler} with initial data $u_0$ satisfies
\[ u\in C^\infty([0,T_*) \times \mathcal D) \cap \bigcap_{1 \le p < \infty, ~ 0<\alpha<1} C([0,T_*]; W^{1,p}(\mathcal D^\circ) \cap C^\alpha(\mathcal D)). \]
\item \emph{(Trajectory)} The trajectory $X_*(t):=X(t,x_*)$ has a positive distance from $\partial\mathcal D$, converges as $t \to T_*$, and satisfies
\[
 0<\liminf_{t\to T_*^-}\frac{-\omega_z(t,X_*(t))}{R(t)}<\infty .
\]
\item Write $u_\ast := u(T_*)$, $X_*(T_*)=:(z_\infty,r_\infty,\theta_\infty)$ and $\mathcal C_* := \{x \in \mathcal D:z=z_\infty, r=r_\infty\}$. Then
\[ \lim_{\substack{t\to T_*^-\\ \operatorname{dist}(x,\mathcal C_*)\to0}} \omega_z(t,x)=-\infty, \qquad \lim_{h\to0} \frac{1}{h} \left( u^\theta_*(z_\infty,r_\infty+h)-u^\theta_*(z_\infty,r_\infty) \right) = -\infty. \]
\end{enumerate}
\end{theorem}

Corollary~\ref{lim:offring} complements item (iii): every spatial derivative of
$u$ extends continuously to $t=T_*$ locally on $\mathcal D\setminus\mathcal C_*$,
including at both walls. Thus the loss of spatial regularity at time $T_*$ takes place
precisely on $\mathcal C_*$.

\begin{remark}[The rate]\label{rem:rate}
Write $s=T_*-t$ and $W(t)=-\omega_z(t,X_*(t))$. By item (ii), for $\alpha>2$,
\[
 s^2 W(t)\to\infty,\qquad \liminf_{t\to T_*^-}s^\alpha W(t)=0.
\]
The second limit follows along a sequence on which $W/R$ is bounded, since
$s^{\alpha-2}\Lambda(t)^{\beta_*}\to0$. Thus $W$ has no single power-law rate
and $\int_0^{T_*}\|\omega(t)\|_\infty\,dt=\infty$.
\end{remark}

\subsection{Main ideas of the construction}\label{sec:ideas}\label{sec:swirl}
On the meridional strip $D=\mathbb T\times(r_-,r_+)$ write
$\mathbf{v}=(u^z,u^r)$, $\nabla=(\partial_z,\partial_r)$ and $D_t=\partial_t+\mathbf{v}\cdot\nabla$.
Let $e_z=(1,0)$ and $e_r=(0,1)$. The angular momentum $\Gamma=ru^\theta$
satisfies $D_t\Gamma=rD_tu^\theta+u^ru^\theta=0$. Fix $r_*\in(r_-,r_+)$ and a constant $C$, and write
$\Gamma^2=C+r_*^3\varrho$. With $b(r)=(r_*/r)^3$, $B=b(r)e_r$ and
$p_{\mathrm m}=p+C/(2r^2)$, the meridional equations become
\begin{equation}\label{intro:reduced}
 \begin{aligned}
 D_t\mathbf{v}+\nabla p_{\mathrm m}&=B\varrho, &D_t\varrho&=0,\\
 \partial_z(ru^z)+\partial_r(ru^r)&=0, &u^r|_{r=r_\pm}&=0.
 \end{aligned}
\end{equation}

System \eqref{intro:reduced} has Boussinesq form with radial force $B\varrho$ and
invariant area measure $r\,dz\,dr$ \cite{chenhouI}. Conversely, if $\mathbf{v}(0)=0$
and $C>r_*^3\|\varrho(0)\|_\infty$, then $u^\theta=\sqrt{C+r_*^3\varrho}/r$
recovers an Euler solution with pure-swirl initial data.

The two derivatives of $\varrho$ play different roles. For the axial vorticity
$\omega_z$ and the meridional curl $\omega_m=\partial_z u^r-\partial_r u^z$,
\begin{equation}\label{intro:axial}
 \omega_z=\frac{\partial_r\Gamma}{r}
 =\frac{r_*^3}{2r\Gamma}\,\partial_r\varrho,\qquad
 D_t\!\left(\frac{\omega_m}{r}\right)=\frac{b(r)}{r}\,\partial_z\varrho .
\end{equation}
Along the marked particle $\Gamma>0$ is constant, so it suffices to drive
$\partial_r\varrho$ to $-\infty$. Axial variation generates the meridional motion
from rest. For a stationary swirl depending only on $r$, $b\,\partial_r\varrho=r^{-3}\partial_r(\Gamma^2)$
is Rayleigh's discriminant \cite{rayleigh}. At a fixed radius the ray equations
\eqref{ry:system} for an axial wave vector $k=e_z$ reduce to
$\ddot\sigma=-b\,\partial_r\varrho\,\sigma$, where $\sigma$ is the scalar amplitude.
A negative discriminant therefore yields exponential growth at rate
$\sqrt{-b\,\partial_r\varrho}$. Taylor observed the onset of
axisymmetric vortices in viscous flow between rotating cylinders \cite{taylor1923}.

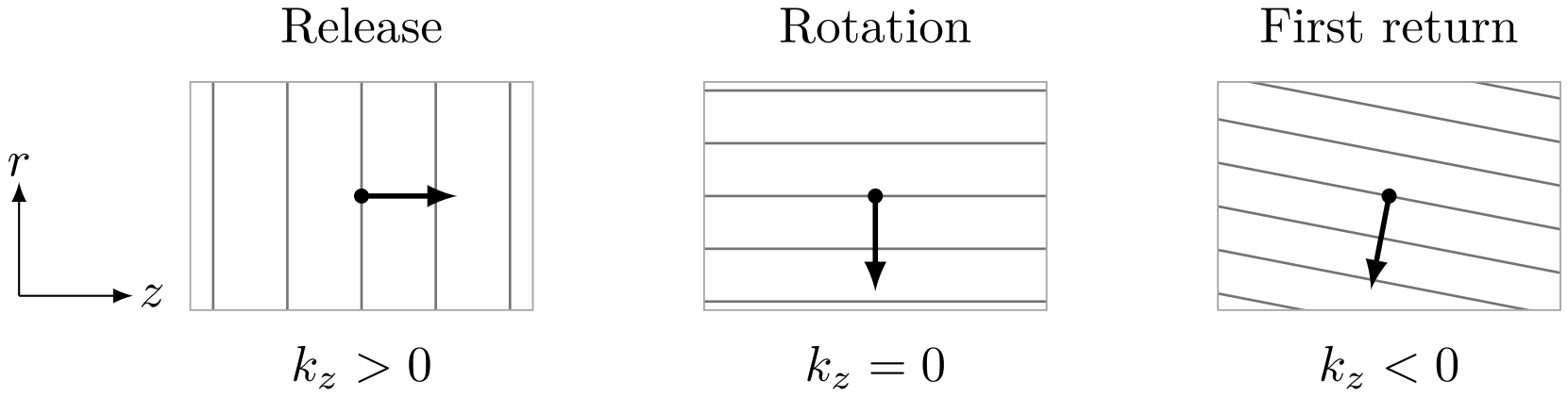
\begin{figure}[htbp]
\centering
\begin{tikzpicture}[x=1mm,y=1mm,>=latex,font=\small]
  \draw[->,thin] (-23,-7) -- (-15,-7) node[right,inner sep=1pt] {$z$};
  \draw[->,thin] (-23,-7) -- (-23,1) node[above,inner sep=1pt] {$r$};
  \foreach \cx/\ang/\gap/\stage/\component in
    {1/0/5.2/Release/{>0},37/-90/3.7/Rotation/{=0},73/-101/3/{First return}/{<0}} {
    \begin{scope}[shift={(\cx,0)}]
      \node at (0,12) {\stage};
      \begin{scope}
        \clip (-12,-8) rectangle (12,8);
        \begin{scope}[rotate=\ang]
          \foreach \i in {-7,...,7}
            \draw[black!55,line width=.5pt] (\i*\gap,-22) -- (\i*\gap,22);
        \end{scope}
      \end{scope}
      \draw[black!35,line width=.35pt] (-12,-8) rectangle (12,8);
      \fill (0,0) circle[radius=.53mm];
      \draw[->,line width=1.05pt] (0,0) -- (\ang:6.7mm);
      \node at (0,-12) {$k_z\component$};
    \end{scope}
  }
\end{tikzpicture}
\caption{Wave fronts and their normal $k$ at the marked particle.
Curl production changes sign in the middle panel. The accumulated curl
vanishes in the right panel.}
\label{fig:mechanism-rotation}
\end{figure}

At the $j$th release time $a_j$, the scalar gradient at the marked particle
is close to $-G_j\nu_j$, where $G_j>0$ and
$\nu_j=(\delta_j,\sqrt{1-\delta_j^2})$ points almost radially outward.
At release the next wave has axial wave vector $k=e_z$ and radial velocity.
An outward displacement carries larger values of $\varrho$ into a region of smaller ones,
amplifying the wave. The shear then rotates $k$. If $A$ is the wave's leading
meridional curl and $\sigma>0$ its scalar amplitude at the crest, \eqref{ry:system} reads
\[
 \frac{d}{dt}\left(\frac Ar\right)=\frac{b(r)}r\,k_z\sigma .
\]
Thus $A/r$ increases for $k_z>0$ and decreases for $k_z<0$
(Figure~\ref{fig:mechanism-rotation}).

At the first return of $A$ to zero, the scalar gradient $\sigma k$ drives the next shear.
By linearity we choose the incident amplitude so that
\[
 A(a_{j+1})=0,\qquad (\sigma k)(a_{j+1})=-G_{j+1}\nu_{j+1},
 \qquad G_{j+1}=G_j^{11/10}.
\]
Proposition~\ref{ry:return} and \eqref{rn:time} yield
\[
 \delta_{j+1}=\tfrac12\delta_j+O(\delta_j^3),\qquad
 a_{j+1}-a_j\sim(\delta_j\sqrt{G_j})^{-1}.
\]
Since $\delta_j\sim 2^{-j}\delta_0$ and $G_j=G_0^{(11/10)^j}$ with $G_0>1$,
the release intervals are summable and $a_j\to T_*<\infty$.
Proposition~\ref{ep:correction} realizes the waves in an exact flow with
prescribed terminal positions and zero initial meridional velocity.
In Section~\ref{sec:firstpaths} we compute the particle paths up to $a_1$ and chose
the swirl so that the marked particle makes a quarter-turn.

\subsection{Relation to earlier work}\label{sec:related}\label{sec:comparison}
For Euler in $\mathbb R^3$, Beale, Kato, and Majda \cite{bkm} related smooth
continuation to the time integral of the maximum vorticity. In the
axisymmetric class without swirl, Elgindi \cite{elgindi} obtained blow-up
from $C^{1,\alpha}$ data for small $\alpha>0$. For stability, localization
to finite energy, and multiscale constructions see \cite{egm,cmzz,bc1}.
Blow-up is known for each $0<\alpha<1/3$ \cite{chenI,chenII,swzz,shkoller},
and a single datum realizes the full range by a forward cascade of rings
\cite{bc2}. For $1/3\leq\alpha<1$, finite-energy axisymmetric data without
swirl with $C^{1,\alpha}$ velocity and compactly supported vorticity give
global solutions \cite[Section~1.2]{bc2}. With swirl, Elgindi and Pasqualotto
\cite{ep} exploit centrifugal instability for $C^{1,\alpha}$ flows.

For smooth data, Luo and Hou \cite{luohou} observed concentration at a
cylinder wall, and J.~Chen and T.~Y.~Hou established boundary blow-up
\cite{chenhou,chenhouI,chenhouII}. See \cite{houinterior} for computations
of interior concentration. In $\mathbb R^3$, Shao, Wei, and Zhang
\cite[Theorem~1.1]{swz} obtain divergence of $|\nabla\Gamma|$ along a
particle converging off the axis and allow zero initial meridional velocity.
In the annulus we obtain $\omega_z\to-\infty$ as $(t,x)$ approaches the terminal circle,
with the rate in Theorem~\ref{intro:main}(ii) along the marked particle. By
Corollary~\ref{lim:offring} the terminal velocity is smooth elsewhere.

Multiscale constructions for smooth Euler data include forced examples
\cite{cmz,abeuler} and unforced examples in the whole space
\cite{openai,zhengeuler} and on the torus \cite{abc}. For the forced
Boussinesq system see \cite{abbous}. Quadratic averages cancel stresses in
convex integration \cite{cl,dls}. In the inverse cascade of \cite{cdp},
energy passes from high to low frequencies, see also \cite{cdpcascade}.
Here each wave generates a mean whose effect before release must be summable.

The first return and the Jacobi comparison before release follow the
inviscid Boussinesq construction of X.~Chen, H.~Hou, and H.~Xiang \cite{chx}.
Squared angular momentum plays the role of temperature and the radial force
depends on $r$. The ray equations are related to short-wave stability
\cite{lh} and to exact waves on linear shears \cite{cc}. The particle-map
formulation goes back to \cite{arnold,ebin}. One-sided pressure Hessian
bounds enter the endpoint problems of \cite{openai,abc,zhengeuler}, and
one-sided wave profiles and terminal conditions for the means appear in
\cite{zhengipm,chx}. In \cite{chx} both endpoints are prescribed and odd
symmetry fixes the singular point. Here we impose terminal positions and
initial rest, solve for the initial positions subject to the weighted area
constraint and both walls, and follow the marked particle to its limiting circle.

\subsection{Notation and frequency scales}\label{sec:scales}
We write $D^k$ for the spatial derivatives of order $k$ and $\|\cdot\|_\infty$
for the spatial supremum norm. We use Euclidean operator norms for matrices and write
$F^{-T}=(F^{-1})^T$, $(v\otimes w)\xi=v(w\cdot\xi)$ and $[s]_+=\max\{s,0\}$.
On the time interval $I$ under consideration, for a normed space $V$ we use
\[
 C_t^j V=C^j(I;V),\qquad C_t V=C_t^0 V,\qquad
 \|f\|_{C_t^j V}=\sum_{i=0}^j\sup_{t\in I}\|\partial_t^i f(t)\|_V .
\]
For nonnegative quantities, $a\lesssim b$ means $a\leq Cb$, and $a\sim b$
means $a\lesssim b\lesssim a$. Constants may depend on the annulus, fixed
cutoffs and derivative orders, and are uniform in the stage and carrier frequencies.
A factor $P$ is polynomial in the indicated bounds and reciprocals of positive
margins. Its degree may depend on the derivative and truncation orders.
At fixed orders such factors grow more slowly than any positive power of the frequency.

Let $N$ be the preceding frequency. The new frequency $M$ and the inverse
widths $K,H$ of the packet in the particle labels are
\[
 M=N^{7/5},\qquad K=N^{5/4},\qquad H=N^{19/20}.
\]
The phase is local, so the frequencies need not be integers. The short
side of the packet is normal to the preceding fronts. We smooth the
incoming velocity and initial scalar at the same frequency $K$.
Let $\ell\geq50$ be the number of tangential derivatives used to
estimate the Fourier tail in \eqref{ln:tail}. We control $4\ell$ ordinary
derivatives and $\ell+1$ tangential derivatives, reserving the last
tangential derivative for the embedding \eqref{ln:embed}. Up to polynomial
factors each costs $N^{1+1/(4\ell)}$ and $N^{9/10}$, respectively. The ratios
\[
 \frac{N^{1+1/(4\ell)}}K=N^{-1/4+1/(4\ell)},\qquad
 \frac{N^{9/10}}H=\frac HN=N^{-1/20},\qquad
 \frac K{M^{9/10}}=N^{-1/100}
\]
explain the choice of scales. The first two control variation across and
along the packet. Retaining the tangential frequencies $|k|\leq\lfloor N\rfloor$
in \eqref{ln:tail} gains a factor $H/N$ per extra derivative. The last
ratio allows any smoothed derivative to become tangential after rotation.

In particle coordinates we keep vectors in their physical components unless a change of basis
is indicated. The area coordinates $(r^2/2,-z)$ satisfy $d(r^2/2)\wedge d(-z)=r\,dz\wedge dr$. We use smooth local well-posedness with
impermeable walls \cite{ebin,bb}, elliptic boundary estimates for the fixed-domain projection \cite{adn,gt},
and spatial interpolation on the fixed strip \cite[Lecture~II]{nir}.

\subsection{Acknowledgements}
Hedong Hou was supported by Simons Initiative of Geometry of Flows. The paper was finished during Hedong Hou's visit to Westlake University. Hedong Hou thanks Westlake University for its hospitality.

\subsection{AI disclosure} 
We began this project in September 2026 and obtained its main mechanism in mid-November. During the preparation of this manuscript, ChatGPT 6.1 Sol was used to assist with computations. We are currently rewriting the manuscript by hand. The appearance on arXiv of the closely related preprint by Shao, Wei, and Zhang \cite{swz} compelled us to post this preliminary version before the rewrite is complete.

\section{Amplification and the first return}\label{sec:ray}

The axial derivative of a scalar wave generates meridional curl. The resulting
velocity transports the background scalar and changes the amplitude of the wave.
We study this interaction along one particle before localizing the wave in
Section~\ref{sec:profiles}.

\subsection{Comparison along a particle}

Let $\mathbf{v}\in C^1([0,E];C^2(\overline D))$ satisfy the divergence and wall conditions
in \eqref{intro:reduced}, with $\mathbf{v}(0)=0$. We do not require the momentum equation
here, since we shall also use the comparison for the smoothed paths of
Section~\ref{sec:handoff}. Let $Z(t,y)$ be the meridional trajectory starting at the
physical point $y\in\overline D$, $F=D_yZ$ its deformation and $L=\nabla \mathbf{v}$. Along this particle write
$r(t)$ for the radius and a dot for differentiation in time. For a scalar $\varrho$ and a phase $\phi$ transported from $C^1$ data,
let $g=\nabla\varrho$ and $k=\nabla\phi$, with
$k(0)\ne0$. Transport and conservation of $r\,dz\,dr$ imply
\[
 \begin{gathered}
 \dot F=LF,\qquad F(0)=I,\qquad r(t)\det F(t)=r(0),\\
 \dot k=-L^Tk,\qquad k=F^{-T}k(0),\qquad g=F^{-T}g(0).
 \end{gathered}
\]
After removing the common oscillatory factor, write the leading scalar and velocity
gradients as $\sigma k$ and $V\otimes k$. With $J(v_z,v_r)=(-v_r,v_z)$, the
divergence constraint and the definition of the curl amplitude $A$ read
\[
 k\cdot V=0,\qquad Jk\cdot V=A,\qquad V=\frac{AJk}{|k|^2}.
\]
The scalar equation and the component of momentum tangent to the wave crests are
\[
 \dot\sigma=-g\cdot V,\qquad Jk\cdot(\dot V+LV)=bk_z\sigma
 \qquad\text{(Section~\ref{sec:profiles})}.
\]
Fix a release time $a\in[0,E]$. Let $h=r(t)/r(a)$ and $\beta=-g(a)\cdot Jk(a)$.
By the determinant identity, $-g\cdot Jk=h\beta$ and $\dot h/h=-\operatorname{tr}L$.
Since $J\dot k=LJk-(\operatorname{tr}L)Jk$ and $V$ is parallel to $Jk$,
\[
 \dot A+(\operatorname{tr}L)A=(LJk)\cdot V+Jk\cdot\dot V
 =Jk\cdot(\dot V+LV)=bk_z\sigma .
\]
Thus the amplitude equations are
\begin{equation}\label{ry:system}
 \frac{d}{dt}\left(\frac Ah\right)=\frac bh k_z\sigma,\qquad
 \dot\sigma=\frac{\beta h}{|k|^2}A,\qquad A(0)=0,\quad \sigma(0)>0.
\end{equation}

The matrix $\Pi=B\otimes g-\nabla D_t\mathbf{v}$ governs the separation of nearby particles.
For a solution of \eqref{intro:reduced}, $\Pi=D^2p_{\mathrm m}-\varrho DB$.
Only an upper bound on its quadratic form is needed. Let
$\kappa(t)=\sup_{x\in D}[\lambda_{\max}((\Pi+\Pi^T)/2)(t,x)]_+$ and assume
\begin{equation}\label{ry:cap}
 E\leq1,\qquad \kappa(t)\leq 1, \quad 0\leq t\leq E.
\end{equation}

\begin{lemma}\label{ry:deform}
Under \eqref{ry:cap}, the following estimates hold for $0\leq v\leq t\leq E$.
\begin{enumerate}
\item With $b_*=\sup b$, the deformation satisfies
\[
 \|F(t)^{-1}\|\leq2+b_*|g(t)|,\qquad
 \|F(t)\|=\frac{r(0)}{r(t)}\|F(t)^{-1}\|.
\]
\item The weighted slope $d=|k|\sigma/h$ is positive, with
$d(v)\leq2d(t)$ and $\dot d(t)/d(t)\geq-2$.
\item The solution operator of \eqref{ry:system} in $(\sigma,A/h)$ from $v$ to $t$
has norm at most $P\sigma(t)/\sigma(v)$, where $P$ is polynomial in the bounds
for $F$, $F^{-1}$, $|g(0)|$, $|k(0)|$ and $|k(0)|^{-1}$.
\end{enumerate}
\end{lemma}

\begin{proof}
We use the same comparison for a material line element and for the wave slope.
If $z(0)>0$, $\dot z(0)=0$ and $\ddot z+z\geq0$ while $z>0$, then
\[
 \frac{d}{dt}(\dot z\cos t+z\sin t)=(\ddot z+z)\cos t\geq0.
\]
Since $(z/\cos t)'=(\dot z\cos t+z\sin t)/\cos^2t\geq0$ while $z>0$,
we have $z(t)\geq z(0)\cos t>0$ up to any first zero. Hence
\begin{equation}\label{ry:past}
 z(t)\geq\frac{\cos t}{\cos v}z(v)\geq\tfrac12 z(v),\qquad
 \frac{\dot z(t)}{z(t)}\geq-\tan t\geq-2 .
\end{equation}

For a fixed vector $l\ne0$, write $W=Fl$, $S=|W|$ and $e=W/S$.
Differentiating the particle acceleration in the direction $l$ and projecting onto
$e$, we obtain
\[
 \ddot W+\Pi W=B(g(0)\cdot l),\qquad
 \ddot S=(|\dot e|^2-e\cdot\Pi e)S+(e\cdot B)(g(0)\cdot l).
\]
For $|l|=1$, let $c=b_*|g(0)\cdot l|$. Then $\ddot S\geq-S-c$ and
$\dot S(0)=0$ since $\mathbf{v}(0)=0$. Applying \eqref{ry:past} to $S+c$ yields
\[
 1\leq2S+c=2S+b_*|g\cdot W|\leq(2+b_*|g|)S.
\]
Thus $\|F^{-1}\|^{-1}=\min_{|l|=1}|Fl|\geq(2+b_*|g|)^{-1}$.
Since $F$ is two-dimensional, $\|F\|=(\det F)\|F^{-1}\|
=(r(0)/r(t))\|F^{-1}\|$.

Now choose $l=Jk(0)/h(0)$ tangent to the initial wave crests. Since
$JF^{-T}=FJ/\det F$, we have $W=Jk/h$, $g(0)\cdot l=-\beta$ and $d=S\sigma$.
By \eqref{ry:system},
\[
 \frac{d}{dt}(S^2\dot\sigma)=\frac{d}{dt}\left(\frac{\beta A}{h}\right)
 =\beta(B\cdot W)\sigma .
\]
The two terms containing $B$ cancel in the equation for $d$,
\begin{equation}\label{ry:jacobi}
 \ddot d=\sigma\ddot S+S^{-1}\frac{d}{dt}(S^2\dot\sigma)
 =(|\dot e|^2-e\cdot\Pi e)d,\qquad \dot d(0)=0 .
\end{equation}
Hence $\ddot d\geq-d$ while $d>0$, and \eqref{ry:past} implies (ii).

Using (ii), $h\sim1$ and $|k|+|k|^{-1}\leq P$, we obtain
\[
 \sigma(v)\leq P\sigma(t),\qquad
 \left|\frac{A(t)}{h(t)}\right|\leq\int_0^t|bk_z/h|\,\sigma\,ds\leq P\sigma(t).
\]
For a second solution $(\eta,\zeta)$ of unit length at $v$, the determinant
$\mathcal W=\sigma\zeta-(A/h)\eta$ is constant since the system has zero trace.
Hence $|\mathcal W|\leq P\sigma(v)$ and
\[
 \frac{d}{dt}\frac{\eta}{\sigma}=\frac{\beta h^2\mathcal W}{|k|^2\sigma^2},
 \qquad
 \left|\frac{\eta(t)}{\sigma(t)}\right|
 \leq\frac1{\sigma(v)}+P|\mathcal W|\int_v^t\frac{ds}{\sigma(s)^2}
 \leq\frac P{\sigma(v)} .
\]
The same bound for $\zeta(t)/\sigma(t)$ follows from
$\zeta=(A/h)(\eta/\sigma)+\mathcal W/\sigma$.
\end{proof}

\subsection{The first return of the curl}

The pressure amplitude $\lambda$ is determined by
$B\sigma-\dot V-LV=\lambda k/|k|^2$, since the left side is orthogonal to $Jk$.
Using $k\cdot\dot V=k\cdot LV$ from $k\cdot V=0$, we obtain
\begin{equation}\label{ry:symbol}
 \lambda=b\sigma k_r-2k\cdot LV
 =b\sigma k_r-2A\,\frac{k\cdot LJk}{|k|^2}.
\end{equation}

On the marked particle take $k(a)=e_z$. Let $-G\nu$ be the target scalar
gradient at release, with $G>0$, $\nu=(\delta,\nu_r)$, $\nu_r=\sqrt{1-\delta^2}$
and $0<\delta\ll1$. The growth rate $\Omega=\sqrt{b(r(a))G}$ determines two
time scales. We measure initial amplification by $s=\Omega(t-a)$ and rotation
by $\gamma=\delta\sqrt{\nu_r}\,s$. Suppose the path exists through $\gamma=3$
and satisfies
\begin{equation}\label{ry:shear}
 \left|L/\Omega+s\delta J\nu\otimes\nu\right|+|g/G+\nu|
 \leq C\delta^{10}, \qquad 0 \leq\gamma \leq 3.
\end{equation}
Write $q=\sigma|k|$ for the slope and $n=k/|k|$ for its direction.

\begin{proposition}[Return of the curl amplitude]\label{ry:return}
Under \eqref{ry:cap} and \eqref{ry:shear}, for sufficiently small $\delta$,
the following hold with constants depending only on the annulus and $C$ in
\eqref{ry:shear}.
\begin{enumerate}
\item The first zero $a_+$ of $A$ after $s=1$ is simple. The return time and the
direction $\nu_+=-n(a_+)$ satisfy
\[
 \gamma(a_+)=2+O(\delta^2),\qquad
 (\nu_+)_r>0,\qquad (\nu_+)_z=\delta/2+O(\delta^3).
\]
\item For some $c>0$, the slope and curl satisfy
\[
 q(t)+|A(t)|\lesssim e^{-c/\sqrt\delta}q(a_+),\qquad \gamma\leq\sqrt\delta.
\]
\item For $s\geq1$ and $\gamma\leq3$ we have $k_r<0$ and $\lambda<0$.
On $1\leq\gamma(t)\leq3$ we have $|k|\sim\delta^{-1}$ and
\[
 \begin{gathered}
 \frac{-\sigma(t)k_r(t)}{q(a_+)}
 =\frac{\gamma}{2}e^{1-2/\gamma}\bigl(1+O(\delta^2)\bigr),\\
 |\partial_\gamma\log q|+\delta^{-1}|\partial_\gamma n|
 +|\partial_\gamma\log h|\lesssim1 .
 \end{gathered}
\]
\end{enumerate}
\end{proposition}

\begin{proof}
The model covector solves $\partial_s k_m=s\delta(\nu\otimes J\nu)k_m$.
Since $(\nu\otimes J\nu)^2=0$,
\[
 k_m(s)=\big[I+\tfrac12\delta(s^2-s_0^2)\nu\otimes J\nu\big]k_m(s_0),
 \qquad k_m(0)=e_z .
\]
In particular $k_m=e_z-\gamma^2\nu/(2\delta)$ and
$|k_m|^2=1-\gamma^2+\gamma^4/(4\delta^2)$.
The propagator norm, $|k_m|$ and the length of the $s$ interval are bounded by $C\delta^{-1}$.
Variation of constants yields
$\|k-k_m\|_\infty\lesssim\delta^8(\delta^{-1}+\|k-k_m\|_\infty)$.
The covector equation and the zero trace of the model shear then imply
\[
 \|k-k_m\|_\infty\lesssim\delta^7,\qquad
 \|\partial_\gamma(k-k_m)\|_\infty\lesssim\delta^6,\qquad
 \|h-1\|_{C^1_\gamma}\lesssim\delta^9 .
\]

To follow the curl through its change of sign, write $U(\gamma)=\sigma(t)$ and
let a prime denote $d/d\gamma$. For $p_\delta=\delta^2|k|^2/h^2$ the flux
$Y=p_\delta U'$ is proportional to $A/h$. Indeed, $\beta/G=\nu_r+O(\delta^{10})$
and $b(r(t))=b(r(a))h^{-3}$, so \eqref{ry:system} yields
\begin{align*}
 Y&=\frac{\delta\beta}{\sqrt{\nu_r}\,\Omega}\frac Ah,\qquad
 Y'=v_\delta U,\\
 p_\delta&=\gamma^4/4+\delta^2(1-\gamma^2)+O_{C^1_\gamma}(\delta^7)
 \sim\delta^2+\gamma^4,\\
 v_\delta&=\frac{\beta k_z}{G\nu_r h^4}=1-\gamma^2/2+O(\delta^7).
\end{align*}
In particular $Y$ has the sign of $A$, and $U>0$ by Lemma~\ref{ry:deform}.

Let $\gamma_{\rm f}=\delta\sqrt{\nu_r}$. At release,
Lemma~\ref{ry:deform}(ii) and \eqref{ry:shear} yield
$Y(0)/U(0)\geq-C(\delta/\Omega+\delta^{11})\geq-C'\delta^2$
since $3/(\delta\sqrt{\nu_r}\,\Omega)\leq1$.
On $[0,\gamma_{\rm f}]$, $|k|\sim1$ and $U\gtrsim U(0)$ by the same lemma.
Since $Y'=v_\delta U\geq U/3$ on $[0,1]$,
\[
 Y(\gamma_{\rm f})\geq Y(0)+\tfrac13\int_0^{\gamma_{\rm f}}U(x)\,dx
 \geq(c\gamma_{\rm f}-C'\delta^2)U(0)>0 .
\]
Thus $Y,U'>0$ on $[\gamma_{\rm f},1]$. On $[\gamma_{\rm f},2\sqrt\delta]$,
$U'\geq Y/(C\delta^2)$ and $Y'\geq U/3$. Comparison with this constant-coefficient
system yields $U(x)\geq U(y)\cosh(c(x-y)/\delta)$ for $x\geq y$ there. Hence
$U(\sqrt\delta)\lesssim e^{-c/\sqrt\delta}U(2\sqrt\delta)\leq e^{-c/\sqrt\delta}U(1)$.

Let $f_*(\gamma)=\gamma^{-1}e^{-2/\gamma}$, extended by zero at zero.
It solves $((\gamma^4/4)f_*')'=(1-\gamma^2/2)f_*$.
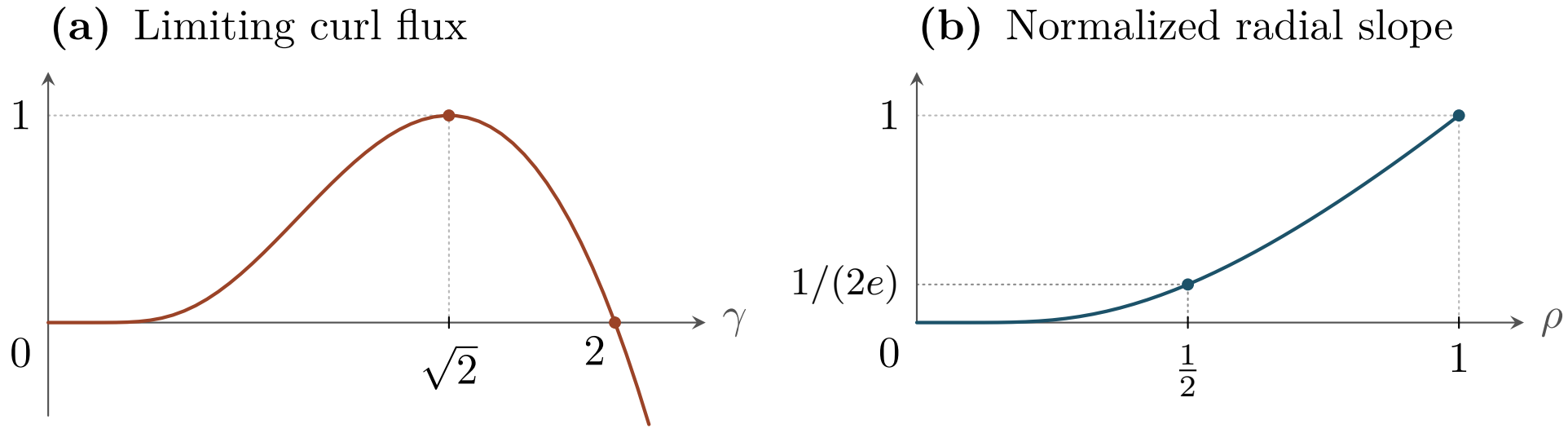
\begin{figure}[tbp]
\centering
\begin{tikzpicture}[font=\small,>=stealth,line join=round,line cap=round]
  \begin{scope}[x=2.30cm,y=1.68cm]
    \node[anchor=west,inner sep=0pt] at (0,1.42) {\textbf{(a)}\enspace Limiting curl flux};
    \draw[black!28,densely dotted] (0,1) -- (1.41421,1) -- (1.41421,0);
    \draw[->,black!68] (0,-.45) -- (0,1.21);
    \draw[->,black!68] (0,0) -- (2.32,0) node[right] {$\gamma$};
    \node[left] at (0,1) {$1$};
    \node[below left] at (0,0) {$0$};
    \draw (1.41421,.026) -- (1.41421,-.026) node[below] {$\sqrt{2}$};
    \draw (2,.026) -- (2,-.026) node[below left,inner sep=2pt] {$2$};
    \draw[mechanismRust,thick] plot coordinates {
    (0.0000,0.0000) (0.0400,0.0000) (0.0800,0.0000) (0.1200,0.0000)
    (0.1600,0.0000) (0.2000,0.0001) (0.2400,0.0005) (0.2800,0.0019)
    (0.3200,0.0052) (0.3600,0.0113) (0.4000,0.0214) (0.4400,0.0362)
    (0.4800,0.0562) (0.5200,0.0816) (0.5600,0.1126) (0.6000,0.1488)
    (0.6400,0.1899) (0.6800,0.2353) (0.7200,0.2845) (0.7600,0.3367)
    (0.8000,0.3913) (0.8400,0.4473) (0.8800,0.5042) (0.9200,0.5611)
    (0.9600,0.6172) (1.0000,0.6720) (1.0400,0.7245) (1.0800,0.7743)
    (1.1200,0.8206) (1.1600,0.8627) (1.2000,0.9003) (1.2400,0.9326)
    (1.2800,0.9592) (1.3200,0.9795) (1.3600,0.9931) (1.4000,0.9995)
    (1.4142,1.0000) (1.4400,0.9984) (1.4800,0.9893) (1.5200,0.9718)
    (1.5600,0.9456) (1.6000,0.9104) (1.6400,0.8659) (1.6800,0.8117)
    (1.7200,0.7475) (1.7600,0.6732) (1.8000,0.5884) (1.8400,0.4930)
    (1.8800,0.3866) (1.9200,0.2691) (1.9600,0.1403) (2.0000,0.0000)
    (2.0400,-0.1520) (2.0800,-0.3159) (2.1200,-0.4917)
    };
    \fill[mechanismRust] (1.41421,1) circle[radius=1.4pt];
    \fill[mechanismRust] (2,0) circle[radius=1.4pt];
  \end{scope}
  \begin{scope}[xshift=7.05cm,x=4.4cm,y=1.68cm]
    \node[anchor=west,inner sep=0pt] at (0,1.42) {\textbf{(b)}\enspace Normalized radial slope};
    \draw[black!28,densely dotted] (0,1) -- (1,1) -- (1,0);
    \draw[black!45,densely dotted] (0,.18394) -- (.5,.18394) -- (.5,0);
    \draw[->,black!68] (0,0) -- (0,1.21);
    \draw[->,black!68] (0,0) -- (1.12,0) node[right] {$\rho$};
    \node[left] at (0,1) {$1$};
    \node[left,font=\footnotesize] at (0,.18394) {$1/(2e)$};
    \node[below left] at (0,0) {$0$};
    \draw (.5,.026) -- (.5,-.026) node[below] {$\tfrac12$};
    \draw (1,.026) -- (1,-.026) node[below] {$1$};
    \draw[mechanismBlue,thick] plot coordinates {
    (0.0000,0.0000) (0.0250,0.0000) (0.0500,0.0000) (0.0750,0.0000)
    (0.1000,0.0000) (0.1250,0.0001) (0.1500,0.0005) (0.1750,0.0016)
    (0.2000,0.0037) (0.2250,0.0072) (0.2500,0.0124) (0.2750,0.0197)
    (0.3000,0.0291) (0.3250,0.0407) (0.3500,0.0546) (0.3750,0.0708)
    (0.4000,0.0893) (0.4250,0.1099) (0.4500,0.1326) (0.4750,0.1573)
    (0.5000,0.1839) (0.5250,0.2124) (0.5500,0.2427) (0.5750,0.2746)
    (0.6000,0.3081) (0.6250,0.3430) (0.6500,0.3794) (0.6750,0.4171)
    (0.7000,0.4560) (0.7250,0.4961) (0.7500,0.5374) (0.7750,0.5797)
    (0.8000,0.6230) (0.8250,0.6673) (0.8500,0.7125) (0.8750,0.7585)
    (0.9000,0.8054) (0.9250,0.8530) (0.9500,0.9013) (0.9750,0.9503)
    (1.0000,1.0000)
    };
    \fill[mechanismBlue] (.5,.18394) circle[radius=1.4pt];
    \fill[mechanismBlue] (1,1) circle[radius=1.4pt];
  \end{scope}
\end{tikzpicture}
\caption{One passage between releases. In (a) the limiting flux
$Y_*(\gamma)=(\gamma^4/4)f_*'(\gamma)$ is divided by its maximum.
Curl production changes sign at $\sqrt2$ and the flux returns to zero at $2$.
Panel (b) shows the normalized radial slope of the limiting wave,
$\rho e^{1-1/\rho}$, where $\rho=\gamma/2\in(0,1]$.
On the portion $1/2\leq\rho\leq1$ the relative error for the perturbed wave
is $O(\delta^2)$ by Proposition~\ref{ry:return}(iii).}
\label{fig:wave-profile}
\end{figure}

Since $f_*$ and $f_*'$ vanish at zero, the flux equation yields
\[
 p_\delta f_*\left(\frac{U'}U-\frac{f_*'}{f_*}\right)
 =-\int_0^\gamma \frac{U(x)}{U(\gamma)}
       \big[(p_\delta f_*')'-v_\delta f_*\big](x)\,dx .
\]
For $0<x\leq\gamma$ and $1\leq\gamma\leq3$, Lemma~\ref{ry:deform}(ii)
implies $U(x)/U(\gamma)\leq2\sqrt{p_\delta(\gamma)/p_\delta(x)}\lesssim x^{-2}$.
Since $p_\delta f_*\gtrsim1$ on $[1,3]$, the coefficient estimates above yield
\[
 \left|\frac{U'}U-\frac{f_*'}{f_*}\right|
 \lesssim\delta^2\int_0^3\frac{|f_*|+|f_*'|+|f_*''|}{x^2}\,dx
 \lesssim\delta^2,\qquad \frac{f_*'}{f_*}=\frac{2-\gamma}{\gamma^2}.
\]
Here $f_*$ is flat at zero.
Now $Y>0$ on $[\gamma_{\rm f},1]$. On $[1,3]$ its sign is that of
$(2-\gamma)/\gamma^2+O(\delta^2)$, with $Y'=v_\delta U<0$ near $2$.
Hence the first zero $\gamma_+=\gamma(a_+)=2+O(\delta^2)$ is simple. There
$-k_z=1+O(\delta^2)$, $k_r<0$ and $|k|=(2/\delta)(1+O(\delta^2))$, as required in (i).
Integration from $\gamma_+$ and comparison with $k_m$ yield
\[
 \frac{U(\gamma)}{U(\gamma_+)}
 =\frac{2}{\gamma}e^{1-2/\gamma}\bigl(1+O(\delta^2)\bigr),\qquad
 \frac{-k_r(t)}{|k(a_+)|}=\frac{\gamma^2}{4}\bigl(1+O(\delta^2)\bigr).
\]
Their product is the radial profile in (iii). In particular $U(1)\sim U(\gamma_+)$.
Since $|k(\sqrt\delta)|\sim1$, Lemma~\ref{ry:deform}(ii) and \eqref{ry:system}
yield, for $\gamma\leq\sqrt\delta$,
\[
 |A(t)|\lesssim\int_0^t q(v)\,dv\lesssim q(t)
 \lesssim U(\sqrt\delta)\lesssim e^{-c/\sqrt\delta}q(a_+).
\]

It remains to check the pressure sign. For $\gamma_{\rm f}\leq\gamma\leq3$,
$k_r\leq-c\delta$, $k\cdot J\nu=-\nu_r+O(\delta^7)$ and
\[
 \frac{k\cdot LJk}{\Omega}
 =s\delta(k\cdot J\nu)^2+O(\delta^{10}|k|^2)>0 .
\]
On $[\gamma_{\rm f},1]$ we have $A>0$, so both terms in \eqref{ry:symbol} are negative.
On $[1,3]$ the covector comparison yields
\[
 -k_r\sim|k|\sim\delta^{-1},\qquad |k'|\lesssim\delta^{-1},\qquad
 |k_z|+|k_z'|\lesssim1 .
\]
Thus $|(\log|k|)'|\lesssim1$, $|n_z|+|n_z'|\lesssim\delta$ and
$n_r=-\sqrt{1-n_z^2}=-1+O(\delta^2)$ with $|n_r'|\lesssim\delta^2$.
Together with $|U'|\lesssim U$ and the bound for $h$, these imply the
variation estimate in (iii). Finally $|k\cdot LJk|\lesssim\Omega$,
$|\dot\sigma|\lesssim\delta\Omega\sigma$ and $b\beta\sim\Omega^2$. Hence
\[
 \frac{\lambda}{bq}
 =n_r-\frac{2\dot\sigma\,k\cdot LJk}{b\beta h\sigma|k|}
 =-1+O(\delta^2)<0 .
\]
\end{proof}

\section{Changes of particle paths and the linear inverses}\label{sec:linear}

The mean of the wave can move particles outside its support. We solve for
this displacement on the whole strip and use the same projected equation
to correct the particle paths in Section~\ref{sec:endpoint}.

\subsection{The displacement equation}
In the area labels $y=(r^2/2,-z)$, Lebesgue measure on
$D_0=(r_-^2/2,r_+^2/2)\times\mathbb T$ corresponds to $r\,dz\,dr$ on $D$.
Let $\Xi\in C_t^2C_y^1$ map these strips diffeomorphically, preserving
orientation, the indicated measures and the corresponding walls. Write $F=D_y\Xi$, $B_\Xi=B\circ\Xi$,
and $g_0=\nabla Q$ for the gradient of the fixed material scalar
$Q=\varrho\circ\Xi\in C_y^1$. Then $r(\Xi)\det F=1$. Let $\mathbb P$ be
the orthogonal $L^2(D_0)$ projection onto divergence-free fields $\mathcal S$
with zero normal trace. Its kernel consists of periodic gradients, so the
constant tangential field remains in $\mathcal S$. Define
\begin{equation}\label{ln:defect}
 r_\Xi=\mathbb P[F^T(\Xi_{tt}-B_\Xi Q)],\qquad
 \Pi_\Xi=(B_\Xi\otimes g_0-F_{tt})F^{-1}.
\end{equation}
Since $F^T(\nabla p_{\mathrm m}\circ\Xi)=\nabla(p_{\mathrm m}\circ\Xi)$,
$r_\Xi=0$ is equivalent to the reduced momentum equation. With
$a=\Xi_{tt}\circ\Xi^{-1}$, we have $\Pi_\Xi=(B\otimes\nabla\varrho-Da)\circ\Xi$,
which equals $(D^2p_{\mathrm m}-\varrho DB)\circ\Xi$ on an exact path.

\begin{lemma}[Change of particle paths]\label{ln:change}
Let $Y=\Xi\circ C$ carry the material scalar $Q'\in C_y^1$, where $C$ is a
diffeomorphism of $D_0$ with $\det DC=1$ preserving each wall. Assume also $\Xi\in C_t^1C_y^2\cap C_tC_y^3$ and
$C\in C_t^2C_y^2$. Let $V=C_t\circ C^{-1}$, $\xi=Q'\circ C^{-1}-Q$ and
$Z=FV_t+2F_tV+(V\cdot\nabla)(FV)$. Then $V\in\mathcal S$ and
\begin{align}
 \xi_t+V\cdot\nabla(Q+\xi)&=0,\label{ln:change-scalar}\\
 r_Y&=\mathbb P\big[(DC)^T((r_\Xi+F^T(Z-B_\Xi\xi))\circ C)\big],
 \label{ln:change-res}\\
 \Pi_Y&=[\Pi_\Xi+(B_\Xi\otimes\nabla\xi-DZ)F^{-1}]\circ C.
 \label{ln:change-curv}
\end{align}
\end{lemma}
\begin{proof}
Differentiating $\det DC=1$, the wall conditions and $(Q+\xi)\circ C=Q'$
yields $V\in\mathcal S$ and \eqref{ln:change-scalar}. The identities
$DY=(F\circ C)DC$, $Y_{tt}=(\Xi_{tt}+Z)\circ C$ and
$(DC)^T(\nabla q\circ C)=\nabla(q\circ C)$ imply \eqref{ln:change-res}.
For the curvature,
\[
 \Pi_Y-\Pi_\Xi\circ C
 =[B(Y)\otimes\nabla(\xi\circ C)-D(Z\circ C)](DY)^{-1}
 =[(B_\Xi\otimes\nabla\xi-DZ)F^{-1}]\circ C .
\]
\end{proof}

Under dilation $\Xi_m(my)=m\Xi(y)$, $Q_m(my)=mQ(y)$, $B_m(x)=B(x/m)$,
the projection commutes with rescaling. Thus $r_{\Xi_m}(my)=mr_\Xi(y)$
and $\Pi_{\Xi_m}(my)=\Pi_\Xi(y)$. For $C_t=0$ and $Q'=Q\circ C$, we have $r_Y=\mathbb P[(DC)^T(r_\Xi\circ C)]$.

Let $W\in\mathcal S$ be the variation of $C$ at the identity.
Then $(\delta\mathbf v)\circ\Xi=FW_t$. With scalar source $f_\varrho$ and
fixed initial material scalar, the Eulerian variation $h=(\delta\varrho)\circ\Xi$
satisfies $\partial_t(h+g_0\cdot W)=f_\varrho$ and $h(0)=-g_0\cdot W(0)$. Thus
\begin{equation}\label{ln:scalar}
 h=I_\varrho-g_0\cdot W,\qquad I_\varrho(t)=\int_0^t f_\varrho(s)\,ds .
\end{equation}
With acceleration source $f_v$, linearizing the increment in \eqref{ln:change-res}
and retaining $r_\Xi$ in the defect yields
\begin{equation}\label{ln:strong}
 \begin{aligned}
 \mathbb P(\mathcal AW-f)&=0,\qquad f=F^T(f_v+B_\Xi I_\varrho),\\
 \mathcal AW&=F^T[FW_{tt}+2F_tW_t+B_\Xi(g_0\cdot W)] .
 \end{aligned}
\end{equation}
Since $F_{tt}+\Pi_\Xi F=B_\Xi\otimes g_0$, the same operator on $\mathcal S$ is
\begin{equation}\label{ln:jacobiop}
 \mathcal L_\Xi W=\mathbb P\mathcal AW=\mathbb P F^T[(FW)_{tt}+\Pi_\Xi FW].
\end{equation}

\subsection{Estimates on the strip}
In the chart with the preceding fronts normal to $y_1$ near the packet,
let $K,H$ be the inverse widths across and along the fronts, $1\leq H\leq K$.
For integers $d,b\geq0$ let
\begin{equation}\label{ln:norm}
 \|v\|_{B^{d,b}}=\sum_{|\alpha|\leq d,\;0\leq j\leq b}
 K^{-|\alpha|}H^{-j}\|\partial^\alpha\partial_2^jv\|_2 .
\end{equation}
Leibniz's rule yields the multiplier norm upon replacing $L^2$ by $L^\infty$.

\begin{lemma}[Estimates on the strip]\label{ln:spatial}
Uniformly in $H,K$ the following estimates hold.
\begin{enumerate}
\item We have
\begin{align}
 \|v\|_\infty&\lesssim(KH)^{1/2}\|v\|_{B^{1,1}},\label{ln:embed}\\
 \|vw\|_{B^{d,b}}&\lesssim_{d,b}(KH)^{1/2}
   \|v\|_{B^{d+1,b}}\|w\|_{B^{d+1,b}},\qquad b\geq1.\label{ln:product}
\end{align}
\item $\|\mathbb Pv\|_{B^{d,b}}\lesssim_{d,b}\|v\|_{B^{d,b}}$.
\item For $s\geq1$ and $v$ with zero normal trace,
\begin{equation}\label{ln:divcurl}
 \|D^sv\|_2\lesssim_s\|D^{s-1}\operatorname{div}v\|_2+
                       \|D^{s-1}\operatorname{curl}v\|_2 .
\end{equation}
The constants in \textup{(ii)} and \textup{(iii)} are uniform under dilation.
\end{enumerate}
\end{lemma}
\begin{proof}
Apply one-dimensional $H^1$ embedding in both variables on rectangles of
sides comparable to $K^{-1},H^{-1}$. In each differentiated product one factor
has at most $b-1$ extra tangential derivatives, so \eqref{ln:embed} puts it
in $L^\infty$. For smooth tangent fields,
\[
 \|\operatorname{div}v\|_2^2+\|\operatorname{curl}v\|_2^2-\|Dv\|_2^2
 =2\int_{D_0}\operatorname{div}(v_1\partial_2v_2,-v_1\partial_1v_2)=0
\]
since $v_1$ vanishes on both walls. For weak fields, odd reflection of $v_1$
and even reflection of $v_2$ extend divergence evenly and curl oddly, since the
normal trace vanishes. Mollification on the doubled strip yields the same estimate.
Apply it to tangential difference quotients of order $s-1$. The identities
$\partial_1v_1=\operatorname{div}v-\partial_2v_2$ and
$\partial_1v_2=\operatorname{curl}v+\partial_2v_1$ recover successive normal
derivatives in (iii). For (ii), $[\partial_2,\mathbb P]=0$, $\|\mathbb Pv\|_2\leq\|v\|_2$
and (iii) implies, for $i\geq1$,
\[
 \|D^i\partial_2^j\mathbb Pv\|_2\lesssim_i
 \|D^{i-1}\partial_2^j\operatorname{curl}v\|_2\lesssim_i\|D^i\partial_2^jv\|_2 .
\]
\end{proof}

We also need mixed derivatives of a smoothed coefficient. With the scales
in Section~\ref{sec:scales}, suppose
\[
 \begin{gathered}
 \|v\|_\infty\leq P,\quad \|D^{4\ell}v\|_\infty\leq PN^{4\ell+1},\quad
 \|\partial_2^{\ell+1}v\|_\infty\leq PN^{9(\ell+1)/10},\\
 \|\bar v-v\|_\infty\leq P_\ell N^{-4\ell/5},\qquad
 \|D^q\bar v\|_\infty\leq P_qK^q
 \end{gathered}
\]
at the required orders $q$. By interpolation on the strip and on periodic lines
\cite[Lecture~II]{nir},
\[
 \|D^iv\|_\infty\leq P_\ell N^{i(1+1/(4\ell))},\qquad
 \|\partial_2^jv\|_\infty\leq P_\ell N^{9j/10},
 \qquad i\leq4\ell,\quad j\leq\ell+1 .
\]
Interpolating $\bar v-v$ through order $4\ell$ and using $N^{4\ell+1}\leq K^{4\ell}$,
we obtain $N^{-9j/10}\|\partial_2^j(\bar v-v)\|_\infty
\leq P_\ell N^{-4\ell/5+11j/20}\leq P_\ell$.
Interpolating $\partial_2^j\bar v$ between orders $0$ and $7n$ yields
\[
 \|D^n\partial_2^j\bar v\|_\infty\leq PK^n[(N^{9/10})^{6/7}K^{1/7}]^j=PK^nH^j.
\]

\subsection{Two choices of time data}
The nonlinear correction must keep each terminal position and impose initial
rest. For this mixed problem assume
\begin{equation}\label{ln:jac}
 F_t(0)=0,\qquad T\leq1,\qquad
 \tfrac12(\Pi_\Xi+\Pi_\Xi^T)\leq I, \quad 0 \leq t\leq T.
\end{equation}
For the mean displacement we can choose the terminal position. To limit the
effect before release of a force acting afterwards, we first solve forward
from $0\leq a<T$ on low tangential modes. Let $P_L$ retain the Fourier
modes $e^{2\pi iky_2}$, $|k|\leq L$, for an integer $L\geq0$. With $\Delta=T-a$ and
$B_{\max}=\|B_\Xi\|_{L^\infty([a,T]\times D_0)}$, suppose throughout $[a,T]$ that
\begin{equation}\label{ln:small}
 \Delta\|F_tY\|_2+\Delta^2 B_{\max}\|g_0\cdot Y\|_2
 \leq\eta\|FY\|_2,\qquad 0<\eta\leq1/8,
\end{equation}
for $Y\in P_L\mathcal S$ and for $Y=(0,w)$ with $P_Lw=w$.

\begin{proposition}[Linear inverses]\label{ln:inverse}
Suppose the three matrix coefficients of $\mathcal A$ in \eqref{ln:strong}
are continuous in time in the multiplier norm of order $(d,b)$. For
$f\in C_tB^{d,b}$ on the indicated interval there is a unique solution
in each of the following cases.
\begin{enumerate}
\item Under \eqref{ln:jac}, solve $\mathbb P(\mathcal AW-f)=0$ in $\mathcal S$
on $[0,T]$ with $W_t(0)=W(T)=0$.
\item Under \eqref{ln:small}, solve $P_L\mathbb P(\mathcal AW-f)=0$ in
$P_L\mathcal S$ on $[a,T]$ with $W(a)=W_t(a)=0$.
\end{enumerate}
The bound in both cases is $\|W\|_{C_t^2 B^{d,b}}\leq P\|f\|_{C_t B^{d,b}}$.
The polynomial $P$ depends on the multiplier bounds, the suprema of
$F,F^{-1},F_t$, and the interval length. In \textup{(i)} it is uniform under dilation.
\end{proposition}
\begin{proof}
Take $P_*=I$ in (i) and $P_*=P_L$ in (ii). Since $[P_*,\mathbb P]=0$, their
product projects orthogonally onto $P_*\mathcal S$. For $0\leq\lambda\leq1$
write $\mathcal A_\lambda=(1-\lambda)\partial_{tt}+\lambda\mathcal A$ and
$g=P_*\mathbb P\mathcal A_\lambda W$. The mass on the projected subspace
has quadratic form
$|Y|_t^2=(1-\lambda)\|Y\|_2^2+\lambda\|F(t)Y\|_2^2
\geq\min(1,\|F^{-1}\|_\infty^{-2})\|Y\|_2^2$.

For (i), $Z=FW$ has $Z(T)=Z_t(0)=0$. Cauchy--Schwarz in
$Z(t)=-\int_t^T Z_s\,ds$ yields
$\int|Z|^2\leq(T^2/2)\int|Z_t|^2$, with space-time integrals.
Testing \eqref{ln:jacobiop} along the homotopy against $-W$ yields
\begin{equation}\label{ln:coerc}
 \begin{aligned}
 -\int g\cdot W&=(1-\lambda)\int |W_t|^2+\lambda\int(|Z_t|^2-Z\cdot\Pi_\Xi Z)\\
 &\geq(1-\lambda)\int|W_t|^2+\tfrac\lambda2\int|Z_t|^2
 \geq P^{-1}\int|W_t|^2,
 \end{aligned}
\end{equation}
using \eqref{ln:jac} and $W_t=F^{-1}(Z_t-F_tF^{-1}Z)$.
Since $W(T)=0$, \eqref{ln:coerc} implies
$\|W\|_{L^2_{t,y}}+\|W_t\|_{L^2_{t,y}}\leq P\|g\|_{L^2_{t,y}}$.
Testing against $W_{tt}$ at each time and integrating from the endpoints, we have
\[
 \begin{aligned}
 \|W_{tt}(t)\|_2&\leq P(\|g(t)\|_2+\|W_t(t)\|_2+\|W(t)\|_2),\\
 \|W\|_{C_tL^2}+\|W_t\|_{C_tL^2}
 &\leq\sqrt T(\|W_t\|_{L^2_{t,y}}+\|W_{tt}\|_{L^2_{t,y}}).
 \end{aligned}
\]
Applying the first inequality in $L_t^2$, then in $L_t^\infty$, yields
$\|W\|_{C_t^2L^2}\leq P\|g\|_{C_tL^2}$.

For (ii), \eqref{ln:small} implies
$|\partial_t\log|Y|_t|\leq\eta/\Delta$ for fixed nonzero $Y\in P_L\mathcal S$.
Let $A(t)=|W_{tt}(t)|_t$. Test against $W_{tt}(t)$ using
$W_t(t)=\int_a^tW_{tt}(s)\,ds$ and $W(t)=\int_a^t(t-s)W_{tt}(s)\,ds$.
By \eqref{ln:small} with $Y=W_{tt}(s)$ and $|Y|_t\leq e^\eta|Y|_s$,
\[
 A(t)\leq\max(1,\|F^{-1}\|_\infty)\|g(t)\|_2+
 (2\eta e^\eta/\Delta)\int_a^t A(s)\,ds .
\]
Thus $(1-2\eta e^\eta)\sup A\leq P\|g\|_{C_tL^2}$. Since $2\eta e^\eta<1/2$,
integration from $a$ yields the same $C_t^2L^2$ bound.

Both arguments work with the orthogonal projection onto $\{(0,w):P_*w=w\}$.
Indeed \eqref{ln:coerc} uses only the time data, and \eqref{ln:small}
was assumed on this space too. Thus
$\|w\|_{C_t^2L^2}\leq P\|P_*(\mathcal A_\lambda)_{22}w\|_{C_tL^2}$
with the respective time data and no wall condition on $w$.

Normal differentiation need not preserve the wall condition. To use the
scalar estimate above, induct on total spatial order, then on the number of
normal derivatives.
Pure tangential differentiation commutes with $P_*\mathbb P$ and preserves
the time and wall conditions. For $D=\partial_1^i\partial_2^{l+j}$ with
$i\geq1$, $i+l\leq d$, $j\leq b$, let $D'=\partial_1^{i-1}\partial_2^{l+j+1}$.
Since $\operatorname{div}W=0$, $DW_1=-D'W_2$. Since projection removes a
gradient, the differentiated curl equation reads
\[
 \begin{aligned}
 P_*(\mathcal A_\lambda)_{22}DW_2=P_*\big[&Dg_2-D'g_1+D'(\mathcal A_\lambda W)_1\\
 &+(\mathcal A_\lambda)_{21}D'W_2-([D,\mathcal A_\lambda]W)_2\big].
 \end{aligned}
\]
Apply the scalar estimate to $DW_2$. Each $D'$ term has one fewer normal
derivative and the same weight $K^{-i-l}H^{-j}$. In commutators the weights
split and the order on $W$ decreases. Hence $\|W\|_{C_t^2B^{d,b}}\leq P\|g\|_{C_tB^{d,b}}$ uniformly in $\lambda$. Lemma~\ref{ln:spatial}(ii) bounds $P_*\mathbb P\mathcal A_\lambda$
from the closed constraint space in $C_t^2B^{d,b}$ to $P_*\mathbb P C_tB^{d,b}$.
Two time integrations invert it at $\lambda=0$. Continuity in operator
norm and the uniform bound allow finitely many Neumann steps to
$\lambda=1$. Apply the inverse to $P_*\mathbb P f$.
\end{proof}

\subsection{Choice of terminal displacement}
To verify \eqref{ln:small} in Section~\ref{sec:renew}, take $L=\lfloor N\rfloor$.
In the aligned chart the preceding phase is affine on the packet,
with covector $n_o$ parallel to the first coordinate axis and normal frequency $\nu=N|n_o|$. Its normalized Fej\'er slope is
\[
 \Theta_p(s)=\frac{p^{-1}|\sum_{k=0}^{p-1}e^{iks}|^2-1}{p-1},
 \qquad p\in\mathbb N,\quad p\geq2 .
\]
Write $\langle\cdot\rangle$ for the period average. Since $\langle\Theta_p\rangle=0$,
$\Theta_p(0)=1$ and $-1/(p-1)\leq\Theta_p\leq1$, we have
$0\leq\langle(\Theta_p+1/(p-1))(1-\Theta_p)\rangle
=1/(p-1)-\langle\Theta_p^2\rangle$.
Thus $\Theta_p^2-\langle\Theta_p^2\rangle$ has $L^1(0,2\pi)$ norm at most
$4\pi/(p-1)$ and a periodic primitive bounded by $C/p$.
For $Y\in P_L\mathcal S$, $Y_1=0$ on the walls and
$\partial_1Y_1=-\partial_2Y_2\in L^2$. Integration by parts against $|Y_1|^2$ yields, for any constant $\beta$,
\begin{equation}\label{ln:fejer}
 \|\Theta_p(\nu y_1+\beta)Y_1\|_2^2
 \leq\frac C p\big(\|Y_1\|_2^2+
 \nu^{-1}\|Y_1\|_2\|\partial_2Y_2\|_2\big)
 \leq\frac C p(1+L/\nu)\|Y\|_2^2 .
\end{equation}
For $Y=(0,w)$ the left side vanishes.

Suppose both inverses apply with $b=\ell+1$. Use (ii) with
$f_c=\mathbf 1_{[a,T]}(f-f(a))$ to obtain $W_c$. Since $f_c(a)=0$,
positivity of the mass implies $(W_c)_{tt}(a)=0$, so extension by zero preserves
$C_t^2B^{d,\ell+1}$. Then
$W=W_c+\mathcal L_\Xi^{-1}\mathbb P(f-\mathcal AW_c)$ solves
\eqref{ln:strong} with $W_t(0)=0$ and $W(T)=W_c(T)$. Its correction
source equals $\mathbb P[f-f_c-(I-P_L)(\mathcal AW_c-f_c)]$.
Since $f-f_c=f(\min\{t,a\})$, $W_c|_{[0,a]}=0$ and Plancherel's inequality yields
\[
 \|(I-P_L)v\|_{B^{d,1}}\leq
 \left(\frac H{2\pi(L+1)}\right)^\ell\|v\|_{B^{d,\ell+1}},
\]
Proposition~\ref{ln:inverse} implies
\begin{equation}\label{ln:tail}
 \begin{aligned}
 \|W\|_{C_t^2 B^{d,\ell+1}}&\leq P\|f\|_{C_tB^{d,\ell+1}},\\
 \|W\|_{C^2([0,a];B^{d,1})}&\leq
 P\big(\|f\|_{C([0,a];B^{d,1})}+
 (H/(L+1))^\ell\|f\|_{C_t B^{d,\ell+1}}\big).
 \end{aligned}
\end{equation}
For $L=\lfloor N\rfloor$ and $H=N^{19/20}$, we have $H/(L+1)\leq N^{-1/20}$. The scalar variation in \eqref{ln:scalar}
uses the original source $f_\varrho$.

\section{Correction with prescribed terminal positions}\label{sec:endpoint}

Dilate positions and labels by the frequency $m\geq1$ as above. The physical
measure is $(r/m)\,dz\,dr$ and $\|D^jB\|_\infty\lesssim_j m^{-j}$. All
Sobolev norms on $mD_0$ use unnormalized measure. Let the trial path $\Xi\in C_t^2C_y^1$
carry flat measure to physical measure, preserve each wall, and satisfy
$\Xi_t(0)=0$ and \eqref{ln:jac}. For an integer $s\geq4$ take $H_{\rm ep}\geq2$ with
$\|F^{-1}\|_\infty+\|(F,F_t,\nabla Q)\|_{C_tW^{s+3,\infty}}\leq H_{\rm ep}$.

\begin{proposition}[Correction and initial positions]\label{ep:correction}
There is a polynomial $P_s$, depending only on $s$, the force coefficient $b$ and the original
annulus, such that if $P_s(H_{\rm ep})\|r_\Xi\|_{C_tH^{s+1}}\leq1$, an
area-preserving diffeomorphism $S(t)=\mathrm{id}+h(t)$ of $mD_0$ preserves
each wall and has the following properties.
\begin{enumerate}
\item $Y=\Xi\circ S$ carries $Q$ and satisfies $r_Y=0$, $Y_t(0)=0$,
$Y(T)=\Xi(T)$, with
\begin{equation}\label{ep:bound}
 \|h\|_{C_t^2H^s}+\|Y-\Xi\|_{C_t^1H^s}
 +\|\Pi_Y-\Pi_\Xi\circ S\|_\infty
 \leq P_s(H_{\rm ep})\|r_\Xi\|_{C_tH^s}.
\end{equation}
\item For $S_0=S(0)$ and $R=S\circ S_0^{-1}$, the path
$Y\circ S_0^{-1}=\Xi\circ R$ starts at $\Xi(0)$ and carries $Q\circ S_0^{-1}$.
Moreover
\begin{equation}\label{ep:restore}
 \|R-\mathrm{id}\|_{C_t^2H^s}+\|S_0^{-1}-\mathrm{id}\|_{H^s}
 \leq P_s(H_{\rm ep})\|r_\Xi\|_{C_tH^s}.
\end{equation}
\end{enumerate}
\end{proposition}
\begin{proof}
Consider the closed ball
\[
 \|h\|_{C_t^2H^s}\leq\varepsilon,\qquad h^1|_{\partial(mD_0)}=0,
 \qquad h_t(0)=0,\qquad h(T)=0.
\]
Localization on fixed-size rectangles of bounded overlap up to the walls makes
the Sobolev and product constants uniform in $m$ \cite[Ch.~4]{adams}. For small
$\varepsilon$, $\|Dh\|_\infty<1/2$, so the periodic lift satisfies
$|S(y)-S(z)|\geq|y-z|/2$ and $\partial_1 S^1>1/2$. Thus $S$ is injective and maps
the closed strip into itself. Its image is relatively open by local invertibility up to
the walls, and closed by compactness.

The determinant determines the gradient part of $h$, leaving its solenoidal
part free to cancel the momentum defect. Let
$G(h)=-(I-\mathbb P)[h^1(\partial_2h^2,-\partial_1h^2)]$.
The bracket vanishes on the walls and has divergence $\det Dh$.
Since $\det DS=1+\operatorname{div}h+\det Dh$,
$\det DS=1\iff(I-\mathbb P)h=G(h)$. The gradient $G(h)$ has zero normal
trace, so $L^2$ contraction and \eqref{ln:divcurl} yield
\[
 \|G(h)\|_{H^s}\lesssim_s\|h\|_\infty\|Dh\|_2+\|\det Dh\|_{H^{s-1}}
 \lesssim_s\|h\|_{H^s}^2.
\]
By polarization and the time product rule, $G$ is $C_s\varepsilon$-Lipschitz
in $C_t^2H^s$ and $(G(h))_t(0)=G(h)(T)=0$. The companion bound is
\begin{equation}\label{ep:product}
 \|\mathbb P[(De)^Tk]\|_{H^s}\lesssim_s\|e\|_{H^s}\|k\|_{H^s}.
\end{equation}
Indeed its $L^2$ norm is at most $\|De\|_2\|k\|_\infty$ and its curl is
$\sum_i(\partial_1k_i\partial_2e_i-\partial_2k_i\partial_1e_i)$.
Equation \eqref{ln:divcurl} thus controls the top derivatives.

In the labels of $Y$, the scalar and acceleration increments are
\[
 \xi_S=Q-Q\circ S,\qquad
 Z_S=(F\circ S)h_{tt}+2(F_t\circ S)h_t+(D^2\Xi\circ S)[h_t,h_t].
\]
Let $f_h=r_\Xi\circ S+(F\circ S)^T[Z_S-B(Y)\xi_S]$ and
$\mathcal N(h)=\mathbb P[(DS)^Tf_h]-r_\Xi-\mathbb P\mathcal Ah$.
For $\det DS=1$, \eqref{ln:change-res} reads $\mathbb P[(DS)^Tf_h]=r_Y$.
For a polynomial $P$ in $H_{\rm ep}$ we have
\begin{equation}\label{ep:taylor}
 \|\mathcal N(h_2)-\mathcal N(h_1)\|_{C_tH^s}
 \leq P(\varepsilon+\|r_\Xi\|_{C_tH^{s+1}})\|h_2-h_1\|_{C_t^2H^s}.
\end{equation}

Change of variables yields $\|v\circ S^{\pm1}\|_2\lesssim\|v\|_2$. By the Neumann series,
$\|DS-I\|_{H^{s-1}}+\|(DS)^{-1}-I\|_{H^{s-1}}\lesssim_s\varepsilon$,
so $DS$ and $(DS)^{-1}$ multiply $H^k$ for $0\leq k\leq s-1$. Induction using
\[
 D(v\circ S)=(Dv\circ S)DS,\qquad D(v\circ S^{-1})=[Dv(DS)^{-1}]\circ S^{-1}
\]
yields $\|v\circ S^{\pm1}\|_{H^s}\lesssim_s\|v\|_{H^s}$. Since
$(U\circ S)v=[U(v\circ S^{-1})]\circ S$, $U\circ S$ multiplies $H^s$ with
norm at most $C_s\|U\|_{W^{s,\infty}}$.
For $S_i=\mathrm{id}+h_i$ and $S_\tau=(1-\tau)S_1+\tau S_2$,
$U\circ S_2-U\circ S_1=\int_0^1(DU\circ S_\tau)(h_2-h_1)\,d\tau$. Hence
\[
 \|U\circ S_2-U\circ S_1\|_{H^s}\lesssim_s\|h_2-h_1\|_{H^s}
 \begin{cases}
 \|r_\Xi\|_{H^{s+1}},&U=r_\Xi,\\
 P,&U=F,F_t,D^2\Xi,B_\Xi,\nabla Q.
 \end{cases}
\]

The derivative of $Q\circ S-Q-g_0\cdot h$ in $h$ is multiplication by
$\nabla Q\circ S-g_0$, of norm at most $P\varepsilon$. The remaining terms of $f_h-r_\Xi\circ S-\mathcal Ah$ contain
either two factors of $h_t$ or a coefficient difference multiplied by
$h$, $h_t$ or $h_{tt}$. Thus they have the same Lipschitz bound, while
$\|f_h\|_{C_tH^s}\leq P(\|r_\Xi\|_{C_tH^s}+\varepsilon)$. Estimate \eqref{ep:taylor} now follows by applying
\eqref{ep:product} to the difference of $\mathbb P[(Dh)^Tf_h]$.

With $K=H=1$, $d=s$ and no additional tangential derivatives,
Proposition~\ref{ln:inverse}(i) yields
$\|\mathcal L_\Xi^{-1}f\|_{C_t^2H^s}\leq P\|f\|_{C_tH^s}$. The map
\[
 h\longmapsto G(h)-\mathcal L_\Xi^{-1}
 [r_\Xi+\mathbb P\mathcal A G(h)+\mathcal N(h)]
\]
preserves the wall and time conditions and has Lipschitz constant
$P(\varepsilon+\|r_\Xi\|_{C_tH^{s+1}})$. Let
$\varepsilon=2\|\mathcal L_\Xi^{-1}r_\Xi\|_{C_t^2H^s}$. The smallness hypothesis
makes the constant at most $1/2$, and the image of zero has norm $\varepsilon/2$.
The fixed point satisfies $(I-\mathbb P)h=G(h)$ and
$\mathbb P\mathcal Ah=-r_\Xi-\mathcal N(h)$, hence $\det DS=1$ and $r_Y=0$.
Since $h_t(0)=h(T)=0$, we have $Y_t(0)=0$ and $Y(T)=\Xi(T)$.

Integrating $F,F_t$ from $y$ to $S(y)$ yields $\|Y-\Xi\|_{C_t^1H^s}\leq P\varepsilon$.
For the curvature, \eqref{ln:change-curv} reads
\[
 \Pi_Y-\Pi_\Xi\circ S=[B(Y)\otimes\nabla\xi_S-DZ_S](DY)^{-1}.
\]
Since $\|(DY)^{-1}\|_\infty\leq2H_{\rm ep}$ and
$\|(\xi_S,Z_S)\|_{C_tH^s}\leq P\varepsilon$, Sobolev embedding implies \eqref{ep:bound}. Finally
$S_0^{-1}-\mathrm{id}=-h(0)\circ S_0^{-1}$ and
$R-\mathrm{id}=(h-h(0))\circ S_0^{-1}$. Since $S_0$ is independent of time, the inverse composition bound yields
\eqref{ep:restore}. In the restored labels, $(Y\circ S_0^{-1})(T)=\Xi(T)\circ S_0^{-1}$.
\end{proof}

At a common physical point the velocity and scalar increments are
\begin{equation}\label{ep:fields}
 (\mathbf{v}_Y-\mathbf{v}_\Xi)\circ Y=(F\circ S)h_t,\qquad
 (\varrho_Y-\varrho_\Xi)\circ Y=Q-Q\circ S .
\end{equation}

\section{A localized wave on the annulus}\label{sec:profiles}

The ray prescribes the leading gradient. We now construct a wave with that gradient
whose momentum defect is small enough for Proposition~\ref{ep:correction}.
Let $\Xi$ be the incoming path filtered by Lemma~\ref{hf:smoothlemma} on $[0,E]$.
Assume \eqref{ry:cap} and \eqref{ry:shear} at the marked particle through $\gamma=3$.
For incidence $k(a)=e_z$, let $a_+$ be the return of Proposition~\ref{ry:return}
and take $a_+\leq T\leq E$ with $\gamma(T)\leq3$. Assume both parts of Proposition~\ref{ln:inverse} apply through $T$, with $L=\lfloor N\rfloor$. Write
\[
 F=D_y\Xi,\quad \mathbf{v}\circ\Xi=\Xi_t,\quad Q=\varrho\circ\Xi,\quad
 g_0=\nabla_yQ,\quad g=F^{-T}g_0,\quad B_\Xi=B\circ\Xi .
\]
Here $Q$ is independent of time, $r\det F=1$ for $r=r(\Xi)$, and $\Xi_t(0)=0$.
Lemma~\ref{hf:smoothlemma} yields $\|D^i\Xi\|_\infty+\|D^i\Xi^{-1}\|_\infty\leq P_iK^{i-1}$ for $i\geq1$.

\subsection{Construction of the profiles}

At the marked label $y_*$ take the envelope
\[
 \chi(y)=\chi_1(K(y_1-y_{*,1}))\chi_1(H(y_2-y_{*,2})),
 \qquad n=\nabla_y\phi_0,\quad k=F^{-T}n,\quad l=Jn .
\]
Here $\chi_1\in C_c^\infty((-1,1))$, $0\leq\chi_1\leq1$ and $\chi_1=1$ on $[-1/2,1/2]$. On a fixed interior disk containing the rectangle, take
$\phi_0=F(a,y_*)^Te_z\cdot(y-y_*)$, so $k(a,y_*)=e_z$.
A fixed cutoff extends the phase with $\|D^i\phi_0\|_\infty\lesssim_i |n(y_*)|$ for $i\geq1$.

Write $\langle f\rangle$ for the average in $\zeta\in\mathbb R/(2\pi\mathbb Z)$,
$f^\circ=f-\langle f\rangle$, $\varepsilon=M^{-1}$ and
$f^\sharp(t,y)=f(t,y,M\phi_0(y))$. The components of
$D_\varepsilon=\nabla_y+\varepsilon^{-1}n\partial_\zeta$ commute and
$\nabla_y f^\sharp=(D_\varepsilon f)^\sharp$. For $D_*\geq1$ let
\begin{equation}\label{pf:ansatz}
 V=\sum_{d=1}^{D_*}\varepsilon^d(w_d+\varepsilon JD_\varepsilon s_d),\qquad
 \xi^f=\sum_{d=1}^{D_*}\varepsilon^d(h_d+\varrho_d^\circ).
\end{equation}
The means are defined on the strip, $w_d\in\mathcal S$, and the streams and
oscillatory scalars are mean zero. With absent indices understood as zero, we have
$V_d=w_d+J\nabla_y s_{d-1}+l\partial_\zeta s_d$, including
$V_{D_*+1}=J\nabla_y s_{D_*}$. Thus $D_\varepsilon\cdot V=0$ exactly.
With $\pi^\circ=\sum_{d=1}^{D_*}\varepsilon^{d+1}\pi_d^\circ$, the two
incremental residuals of Lemma~\ref{ln:change} are
\begin{align}
 R_v^f&=F^T[FV_t+2F_tV+(V\cdot D_\varepsilon)(FV)-B_\Xi\xi^f]
            +D_\varepsilon\pi^\circ,\label{pf:momentum}\\
 R_\varrho&=\partial_t\xi^f+V\cdot(g_0+D_\varepsilon\xi^f).\label{pf:scalar}
\end{align}

\emph{The mean on the strip.}
Take $w_1=h_1=0$. Since $n\cdot V_1=0$, the field $(V,Mn\cdot V)$ starts at
degree one, with coefficients $(V_i,a_i)$ satisfying
\[
 a_i=n\cdot V_{i+1}=n\cdot w_{i+1}-l\cdot\nabla_y s_i,\qquad
 \operatorname{div}_y V_i+\partial_\zeta a_i=0 .
\]
For $f=FV$ or $\xi^f$ the transport coefficient and its mean are therefore
\begin{align}
 \mathcal T_d(f)&=\sum_{i+j=d}\big[\operatorname{div}_y(f_j\otimes V_i)
                     +\partial_\zeta(f_ja_i)\big],\label{pf:transport}\\
 \langle\mathcal T_d(f)\rangle&=\operatorname{div}_y
           \sum_{i+j=d}\langle f_j\otimes V_i\rangle.\label{pf:forcing}
\end{align}
Both sums use $i,j\geq1$, with $f_j\otimes V_i=f_jV_i$ for scalars.
For $d\geq2$ only $(n\cdot w_d)\partial_\zeta f_1$ involves $w_d$, and $\langle\partial_\zeta f_1\rangle=0$. Thus
$f_d^v=-\langle\mathcal T_d(FV)\rangle$ and $f_d^\varrho=-\langle\mathcal T_d(\xi^f)\rangle$
are known. Let $I_d(t)=\int_0^t f_d^\varrho(s)\,ds$ and solve \eqref{ln:strong}
with source $f=F^T(f_d^v+B_\Xi I_d)$, $(W_d)_t(0)=0$ and the terminal
displacement of \eqref{ln:tail}. With $W_1=0$, let
\[
 w_d=\partial_tW_d,\qquad h_d=I_d-g_0\cdot W_d .
\]
Thus $\partial_t h_d+g_0\cdot w_d=f_d^\varrho$ and $\mathbb P(\mathcal A W_d-f)=0$ by \eqref{ln:strong}.

\emph{Oscillations along the rays.}
After solving for $w_d$, take $U_d=J\nabla_y s_{d-1}$ and define the known terms
\begin{align*}
 E_d^v&=F^T[F\partial_tU_d+2F_tU_d+\mathcal T_d(FV)^\circ]+\nabla_y\pi_{d-1}^\circ,\\
 E_d^\varrho&=g_0\cdot U_d+\mathcal T_d(\xi^f)^\circ.
\end{align*}
For $z_d=\partial_\zeta s_d$, the oscillatory momentum equation is
\[
 F^T[Fl\partial_tz_d+2F_tl\,z_d-B_\Xi\varrho_d^\circ]
 +E_d^v+n\partial_\zeta\pi_d^\circ=0 .
\]
Since $l\cdot n=0$ and $\partial_t|Fl|^2=2Fl\cdot F_tl$, the tangential and scalar equations read
\begin{equation}\label{pf:ray}
 \partial_t\binom{Y_d}{\varrho_d^\circ}
 =\begin{pmatrix}0&Fl\cdot B_\Xi\\-(g_0\cdot l)/|Fl|^2&0\end{pmatrix}
    \binom{Y_d}{\varrho_d^\circ}-\binom{l\cdot E_d^v}{E_d^\varrho},
 \qquad Y_d=|Fl|^2z_d .
\end{equation}
Testing momentum against $n/|n|^2$ determines $\partial_\zeta\pi_d^\circ$.
Take the mean-zero primitives of $Y_d/|Fl|^2$ and $\partial_\zeta\pi_d^\circ$ for $s_d$ and $\pi_d^\circ$.
On the disk $|Fl|\geq |n|/\|F^{-1}\|$ and $|n|^{-1}\leq P$.

For $G_+=G^{11/10}$ take $p=\lceil G_+^{16}\rceil$ as in \eqref{rn:degree}.
The mean-zero primitive $\psi=\psi_p$ of the even Fej\'er slope $\Theta_p$ is odd. Solve
\eqref{ry:system} on the disk with $A(0)=0$ and common $\sigma(0)>0$.
Since $Fl=Jk/r$, $g_0\cdot l=g\cdot Jk/r$ and $h/r=1/r(a)$,
$(A/r,\sigma)$ satisfies the homogeneous system \eqref{pf:ray}. Take
\begin{equation}\label{pf:leading}
 (Y_1,\varrho_1^\circ)=\chi\psi(\zeta)(A/r,\sigma),\qquad
 FV_1=\chi\psi(\zeta)v_0,\qquad v_0=AJk/|k|^2 .
\end{equation}
Take zero initial data at higher orders. Every oscillatory source contains an earlier
oscillation, including $(n\cdot w_d)\partial_\zeta f_1$. Since \eqref{pf:ray} is pointwise in $y$,
the oscillations extend smoothly by zero outside $\operatorname{supp}\chi$.
Thus $s_d(0)=w_d(0)=0$, while $h_d(0)=-g_0\cdot W_d(0)$ may be nonzero.

\subsection{Estimates for the profiles}

Write $*$ for evaluation at $y_*$. By linearity and Lemma~\ref{ry:deform}(ii),
we may choose $\sigma(0)$ so that $q_*(a_+)=\sigma_*(a_+)|k_*(a_+)|=G_+$.
Before return, $q_*/h_*\leq2G_+/h_*(a_+)$ by the same lemma.
After return, $|\partial_\gamma\log q_*|\lesssim1$ by Proposition~\ref{ry:return}(iii).
Hence $q_*\lesssim G_+$ on $[0,T]$. By Proposition~\ref{ry:return}(ii) and $|k_*|^{-1}\leq P$, for some $c>0$ we have
\[
 \sup_{[0,T]}\sigma_*\leq P,\qquad
 \sup_{[0,a+\Omega^{-1}]}\sigma_*\leq Pe^{-c/\sqrt\delta}.
\]
For $b\geq1$ let $\mathcal B=B^{b,\ell+1}$ and
$\mathcal B_1=B^{b,1}$ as in \eqref{ln:norm}. The square root of the packet
area scale and the two contributions to the mean before release are
\begin{equation}\label{pf:eta}
 v=(KH)^{-1/2},\qquad \rho=(H/(L+1))^\ell+e^{-c/\sqrt\delta}.
\end{equation}

\begin{proposition}[Profile estimates]\label{pf:bounds}
For fixed $D_*,b,\ell$ and sufficiently large $N$, the following estimates
hold for $1\leq d\leq D_*$.
\begin{enumerate}
\item Uniformly in $\zeta$, also after any fixed number of derivatives in $\zeta$,
\[
 \|(s_d,\varrho_d^\circ,\partial_t s_d,\partial_t\varrho_d^\circ,
           \pi_d^\circ)(t)\|_{\mathcal B}\leq P\sigma_*(t)vK^{d-1}.
\]
\item The mean satisfies
\begin{align*}
 \|W_d\|_{C_t^2\mathcal B}+\|h_d\|_{C_t^1\mathcal B}&\leq PvK^{d-1},\\
 \|W_d\|_{C^2([0,a];\mathcal B_1)}+
 \|h_d\|_{C^1([0,a];\mathcal B_1)}&\leq P\rho vK^{d-1}.
\end{align*}
In physical coordinates, for $i=0,1$,
\begin{equation}\label{pf:prefix}
 \left\|\sum_{d=2}^{D_*}M^{-d}(Fw_d,h_d)\circ \Xi^{-1}\right\|_{C([0,a];C^i)}
 \leq PM^{-2}K^{i+1}\rho .
\end{equation}
On $[0,T]$ the same bound holds with $1$ in place of $\rho$.
\item Throughout the rectangle, independently of the new waveform degree,
\begin{equation}\label{pf:comparison}
 |A_y-A_*|+|\sigma_y k_y-\sigma_* k_*|+|\lambda_y-\lambda_*|
 \leq PN^{-1/20},
\end{equation}
where subscripts indicate the label and $\lambda$ is defined in \eqref{ry:symbol}.
\end{enumerate}
\end{proposition}

\begin{proof}
Let $D(t,y)$ be the matrix in \eqref{pf:ray}. On the rectangle $n$ is constant, so
Lemma~\ref{hf:smoothlemma}(ii) yields, for $U=D,r,k,F_tF^{-1},B_\Xi$,
\[
 \sup_y|U(t,y)-U(t,y_*)|
 \leq P\big(N^{1+1/(4\ell)}/K+N^{9/10}/H+N^{-4\ell/5}\big)
 \leq PN^{-1/20}.
\]
Since $A/r=(A/h)/r(a)$, Lemma~\ref{ry:deform}(iii) bounds the propagator at $y_*$
by $P\sigma_*(t)/\sigma_*(s)$ for $s\leq t$. For $Z_t=DZ+f$, variation of constants
at $y_*$ and absorption of $PTN^{-1/20}\sup_{t\leq T}|Z(t)|/\sigma_*(t)$ yield
\[
 \sup_{t\leq T}\frac{|Z(t)|}{\sigma_*(t)}
 \leq P\left(\frac{|Z(0)|}{\sigma_*(0)}+\int_0^T\frac{|f(s)|}{\sigma_*(s)}\,ds\right).
\]
For $Z_y=(A_y/r_y,\sigma_y)$, the difference $Z_y-Z_*$ has zero initial data
and forcing $(D-D_*)Z_*$. Thus $|Z_y-Z_*|\leq PN^{-1/20}\sigma_*$,
since $|Z_*|\leq P\sigma_*$. With $|k_y|+|k_y|^{-1}\leq P$, \eqref{ry:symbol}
implies \eqref{pf:comparison}.

For profiles supported in the rectangle, the same estimate holds in $\mathcal B$.
Indeed $\partial_\zeta D=0$, and each normalized label derivative on $D$ is a bounded
multiplier by Lemma~\ref{hf:smoothlemma}(ii) and $|FJn|^{-1}\leq\|F^{-1}\|/|n|$.
Induction on the number of label derivatives in $L^2_y$ therefore applies at every phase order.
For $d=1$, use $\|\chi\|_{\mathcal B}\lesssim v$ in \eqref{pf:leading} and recover
the pressure from the normal momentum equation.

For $d\geq2$ we first estimate the mean, using induction at all fixed ordinary and phase
orders with $\ell+1$ extra tangential derivatives. For $i+j=d$, the divergence in
\eqref{pf:forcing} and the product estimate \eqref{ln:product} cost
\[
 K v^{-1}(vK^{i-1})(vK^{j-1})=vK^{d-1}.
\]
Since $\langle f_j\otimes V_i\rangle=\langle f_j\rangle\otimes w_i
+\langle f_j^\circ\otimes V_i^\circ\rangle$, the two terms on $[0,a]$ carry
factors $\rho$ and $\sigma_*^2\leq Pe^{-c/\sqrt\delta}\leq P\rho$, respectively. Hence
\[
 \|(f_d^v,f_d^\varrho)\|_{C_t\mathcal B}
 +\rho^{-1}\|(f_d^v,f_d^\varrho)\|_{C([0,a];\mathcal B_1)}
 \leq PvK^{d-1}.
\]
Now $I_d(t)=\int_0^t f_d^\varrho(s)\,ds$. Applying \eqref{ln:tail} to
$F^T(f_d^v+B_\Xi I_d)$ and using $(H/(L+1))^\ell\leq\rho$ yields the bounds
in (ii) for $W_d$ and $h_d=I_d-g_0\cdot W_d$.

With $w_d$ known, $\|(V_i,K^{-1}a_i)\|_{\mathcal B}\leq PvK^{i-1}$ for $1\leq i<d$.
Thus both fluxes in \eqref{pf:transport} have the same cost. Each product contributing to the oscillation contains a factor $\sigma_*(t)$, and the slow derivative of an order
$d-1$ oscillation costs $K$. Consequently
\[
 \|(E_d^v,E_d^\varrho)(t)\|_{\mathcal B}\leq P\sigma_*(t)vK^{d-1}.
\]
Apply the forced estimate to \eqref{pf:ray}, then use the equation for time derivatives
and test momentum against $n/|n|^2$ for the pressure. This yields (i). For $i=0,1$,
\eqref{ln:embed} at ordinary order $2$ and composition with $\Xi^{-1}$ yield
\eqref{pf:prefix}, since $\sum_{d=2}^{D_*}M^{-d}K^{d-1+i}\lesssim M^{-2}K^{i+1}$.
\end{proof}

\medskip
\noindent\emph{Stationary background.}\label{pf:seed}
For $\mathbf{v}=\varrho=0$ take a fixed interior envelope and $K=H=1$.
The phase is affine on its support, with nonzero gradient.
Here $F_t=g_0=0$, so the matrix $D$ in \eqref{pf:ray} is constant in time
and $D^2=0$. Its propagator is $I+(t-s)D$. Take $W_d(T)=0$ in
Proposition~\ref{ln:inverse}(i). Then $h_d(0)=I_d(0)=0$. The same induction in ordinary
Sobolev norms yields the full-interval bounds with $v=1$ and polynomial
dependence on the seed amplitudes, the waveform degree and the geometric bounds.

\subsection{Relative particle motion}

A displacement of size $M^{-1}$ could change the phase by order one.
Here the leading displacement is tangent to the fronts. Indeed, define
the accumulated shear on the rectangle, extended by zero, by
\[
 c(t,y)=\int_0^t\frac{\chi(y) A(s,y)}{(\det F(s,y))|k(s,y)|^2}\,ds .
\]
By \eqref{pf:leading} and Proposition~\ref{pf:bounds},
$V=M^{-1}c_tJn\,\psi(\zeta)+O(PK/M^2)$, also after any fixed number
of $K^{-1}\partial_y,\partial_\zeta$ derivatives.
Let $(C,\alpha)$ be the flow of $(V,Mn\cdot V)$ starting at $(y,\zeta)$,
with $\alpha$ lifted continuously to the real line, and let $C^a=C^\sharp$.

\begin{lemma}[Relative particle flow]\label{pf:relative}
For $PK/M$ sufficiently small, the following estimates hold on $[0,T]$.
\begin{enumerate}
\item In the independent variables,
\begin{equation}\label{pf:phaseflow}
 \begin{aligned}
 C&=y+M^{-1}cJn\,\psi(\zeta)+O(PK/M^2),\\
 \alpha-\zeta&=M(\phi_0(C)-\phi_0(y))=O(PK/M).
 \end{aligned}
\end{equation}
The errors retain their bounds under the normalized derivatives above
and one time derivative. Outside the $P/M$ neighborhood of the rectangle,
both changes are independent of $\zeta$.
\item The sampled map $C^a$ preserves area and, for $j\geq1$,
\begin{equation}\label{pf:relativeF}
 \|D^j C^a\|_\infty+\|D^j(C^a)^{-1}\|_\infty\leq P_j M^{j-1}.
\end{equation}
\end{enumerate}
\end{lemma}

\begin{proof}
Since $n\cdot Jn=0$, the field $(KV,Mn\cdot V)$ in coordinates $(Ky,\zeta)$
and its derivatives of each fixed order are $O(PK/M)$. Integration and
Gr\"onwall's inequality for the differentiated flow yield
$(K(C-y),\alpha-\zeta)=O(PK/M)$ at the same orders, also after one time
derivative. Replacing $(C,\alpha)$ by $(y,\zeta)$ in the leading velocity
therefore costs $O(PK/M^2)$. Integrating and using
$\partial_t(\alpha-M\phi_0(C))=0$ yields \eqref{pf:phaseflow}.
Since $|C-y|\leq P/M$, particles outside the enlarged rectangle at $t=0$
encounter only the mean.

At the sampled phase $\alpha=M\phi_0(C^a)$, so $C_t^a=V^\sharp\circ C^a$.
Since $\operatorname{div}_y V^\sharp=(D_\varepsilon\cdot V)^\sharp=0$,
we have $\det D_yC^a=1$. Equation \eqref{pf:phaseflow} yields
\[
 D_y C^a=(D_yC+M\partial_\zeta C\otimes n)^\sharp=O(P),\qquad
 \|D^j C^a\|_\infty\leq P_jM^{j-1}.
\]
Cofactors bound $D(C^a)^{-1}$. Differentiating $C^a\circ(C^a)^{-1}=\mathrm{id}$
at order $j$, each term with $i\geq2$ outer derivatives costs at most
$P_jM^{i-1}M^{j-i}=P_jM^{j-1}$ by induction.
\end{proof}

\subsection{The defect and curvature of the trial flow}

Let $\Xi^a=\Xi\circ C^a$. The trial velocity $\mathbf{v}^a$ and the finite scalar
expansion $\varrho^f$ satisfy
\[
 \mathbf{v}^a\circ \Xi=\Xi_t+FV^\sharp,\qquad \varrho^f\circ \Xi=Q+(\xi^f)^\sharp .
\]
For the correction we need the scalar transported exactly by $\Xi^a$.
Take $\varrho^a\circ \Xi^a=Q+(\xi^f)^\sharp(0)$. To measure the cost of
this replacement at frequency $M$, write
\[
 \|f\|_{s,M}=\sup_{0\leq t\leq T}\sum_{i=0}^s M^{-i}\|D^if(t)\|_2,
 \qquad q=K/M ,
\]
with flat area in labels and $r\,dz\,dr$ in physical coordinates.

\begin{proposition}[Defect and gradients of the trial flow]\label{pf:complete}
Under the hypotheses of Proposition~\ref{pf:bounds} or for the stationary
background above, the following estimates hold for each fixed integer $s\geq0$.
\begin{enumerate}
\item The scalar error satisfies
\begin{equation}\label{pf:scalarerror}
 v^{-1}\|\varrho^a-\varrho^f\|_{s,M}
 +\sum_{i=0}^s M^{-i}\|D^i(\varrho^a-\varrho^f)\|_{C_tL^\infty}
 \leq PM^{-1}q^{D_*}.
\end{equation}
\item For the dilated path $\Xi_M^a(t,My)=M\Xi^a(t,y)$ with scalar multiplied
by $M$, using unnormalized area on the dilated strip,
\begin{equation}\label{pf:defect}
 \|r_{\Xi_M^a}\|_{C_tH^s}\leq PM^2\big(vM^{-1}q^{D_*}+\|r_\Xi\|_{s,M}\big).
\end{equation}
\item At the same physical point $\Xi(t,y)$ the increments are
\begin{align}
 (\nabla \mathbf{v}^a-\nabla \mathbf{v},\nabla\varrho^a-\nabla\varrho)\circ \Xi
 &=\chi\psi'(M\phi_0)(v_0\otimes k,\sigma k)+O(Pq),\label{pf:gradients}\\
 \Pi_{\Xi^a}\circ(C^a)^{-1}-\Pi_\Xi
 &=\chi\psi'(M\phi_0)\lambda\,\frac{k\otimes k}{|k|^2}+O(Pq).
 \label{pf:curvature}
\end{align}
Both leading terms vanish off the rectangle.
\end{enumerate}
\end{proposition}

\begin{proof}
Through degree $D_*$ the scalar residual vanishes and $R_v^f$ is a sum of
single-valued slow gradients. Denote its remainder by $R_v$. By
Proposition~\ref{pf:bounds} and the product estimate used in its proof,
each remaining coefficient of degree $d$ has $\mathcal B$ norm at most
$PvK^{d-1}$, including terms with $V_{D_*+1}=J\nabla_y s_{D_*}$.
For each such coefficient $f$, $H^1(\mathbb R/(2\pi\mathbb Z))\hookrightarrow L^\infty$ and the chain rule yield
\[
 \|f^\sharp\|_{L_y^2}^2\lesssim
 \int_{D_0}\int_0^{2\pi}(|f|^2+|\partial_\zeta f|^2)\,d\zeta\,dy,
 \qquad M^{-1}\nabla_y f^\sharp
 =\big[(M^{-1}\nabla_y+n\partial_\zeta)f\big]^\sharp .
\]
Summation over $d>D_*$ yields
\[
 \|R_v^\sharp\|_{s,M}+\|R_\varrho^\sharp\|_{s,M}
 \leq PvM^{-1}q^{D_*},
\]
and \eqref{ln:embed} yields $PM^{-1}q^{D_*}$ at the same normalized orders in $L^\infty$.

Composition by $\Xi,C^a,\Xi^a$ or their inverses preserves these bounds up to
$P$. Indeed their Jacobians are bounded above and below, and a term with
$j$ outer derivatives at order $i$ carries the weight
$M^{-i}\prod_{\nu=1}^j M^{h_\nu-1}=M^{-j}$ for $\sum h_\nu=i$,
by \eqref{pf:relativeF}. The scalars agree initially, so
\[
 (\varrho^a-\varrho^f)(t,\Xi^a(t,y))
 =-\int_0^t R_\varrho^\sharp(s,C^a(s,y))\,ds .
\]
This yields \eqref{pf:scalarerror}.

The pullback of a gradient satisfies $(DC^a)^T(\nabla_y f\circ C^a)
=\nabla_y(f\circ C^a)$. Since $(D_\varepsilon\pi^\circ)^\sharp=\nabla_y(\pi^\circ)^\sharp$,
$\mathbb P$ removes the slow gradients and the sampled pressure after pullback. With $E_\varrho=(\varrho^a-\varrho^f)\circ\Xi$, \eqref{ln:change-res} yields
\[
 r_{\Xi^a}=\mathbb P\left[(DC^a)^T
       \left((r_\Xi+R_v^\sharp-F^TB_\Xi E_\varrho)\circ C^a\right)\right].
\]
The multipliers have bounded normalized derivatives up to $P$.
Lemma~\ref{ln:spatial}(ii) with ordinary weight $M^{-1}$ and no additional
tangential derivatives yields
$\|r_{\Xi^a}\|_{s,M}\leq P(\|r_\Xi\|_{s,M}+vM^{-1}q^{D_*})$.
The same bound holds in the original area chart by Lemma~\ref{ln:change}.
Since $r_{\Xi_M^a}(My)=Mr_{\Xi^a}(y)$, we have
$\|D^i r_{\Xi_M^a}\|_2=M^{2-i}\|D^i r_{\Xi^a}\|_2$, as in \eqref{pf:defect}.

For the acceleration increment $Z$ in Lemma~\ref{ln:change}, use
$FV_t+2F_tV=\partial_t(FV)+L_vFV$ with $L_v=F_tF^{-1}$.
Transport starts at degree two by \eqref{pf:transport}. Hence
\[
 \big((\mathbf{v}^a-\mathbf{v})\circ \Xi,(\varrho^a-\varrho)\circ \Xi,Z\big)
 =M^{-1}\chi\psi(M\phi_0)(v_0,\sigma,\dot v_0+L_vv_0)+O(PK/M^2),
\]
also after a normalized derivative. Since $\nabla_x(M\phi_0\circ\Xi^{-1})\circ\Xi=Mk$,
differentiating the phase yields \eqref{pf:gradients} with error $O(Pq)$.
The leading curvature in \eqref{ln:change-curv} is
$\chi\psi'(M\phi_0)(B_\Xi\sigma-\dot v_0-L_vv_0)\otimes k$.
By \eqref{ry:symbol}, $B_\Xi\sigma-\dot v_0-L_vv_0=\lambda k/|k|^2$,
as in \eqref{pf:curvature}.
\end{proof}

\section{Smoothing and propagation of derivative estimates}\label{sec:handoff}

Smoothing requires ordinary derivatives through order $4\ell$ and the Fourier
tail in \eqref{ln:tail} requires tangential derivatives through order $\ell+1$.

\subsection{Smoothing the incoming flow}

Let $(\mathbf{v},\varrho)$ be an exact solution of \eqref{intro:reduced} on $[0,T]$,
$T\leq1$, with $\mathbf{v}(0)=0$. In the area labels of Section~\ref{sec:linear} let
$\Xi$ be its flow, $F=D_y\Xi$, $Q=\varrho\circ \Xi$ and
$V_\Xi=(F,F_t,\nabla_y Q)$. The initial charts described below and their inverses
have uniform bounds at each fixed derivative order. At frequency $N$ and slope $G$ we use the bound
$\|V_\Xi\|_\infty\lesssim G^2$ from Section~\ref{sec:renew} and require
\begin{equation}\label{hf:material}
 \|D_y^{4\ell}V_\Xi\|_\infty\leq N^{4\ell+1},\qquad
 \|\partial_2^{\ell+1}V_\Xi\|_\infty\leq N^{9(\ell+1)/10} .
\end{equation}
The extra factor $N$ absorbs constants at fixed order. Interpolation
(Section~\ref{sec:linear}) yields, for $0\leq i\leq4\ell$ and $0\leq j\leq\ell+1$,
\[
 \|D_y^i V_\Xi\|_\infty\leq P_\ell N^{i(1+1/(4\ell))},\qquad
 \|\partial_2^j V_\Xi\|_\infty\leq P_\ell N^{9j/10}.
\]
These bounds extend to $r\circ\Xi$, $b\circ\Xi$ and
$F^{-1}=(r\circ\Xi)\operatorname{adj}F$. From
\[
 (\nabla \mathbf{v})\circ \Xi=F_tF^{-1},\qquad
 (\nabla\varrho)\circ \Xi=F^{-T}\nabla_y Q,\qquad
 (\partial_{x_i}f)\circ \Xi=\sum_j(F^{-1})_{ji}\partial_{y_j}(f\circ \Xi),
\]
we obtain up to both walls
\begin{equation}\label{hf:physical}
 \|D_x^i\nabla(\mathbf{v},\varrho)\|_\infty\leq P_\ell N^{i(1+1/(4\ell))}, \qquad 0 \leq i\leq 4 \ell.
\end{equation}

The zero modes require no further hypothesis. Indeed, by periodicity and slip,
\[
 \frac{\mathrm d}{\mathrm dt}\int_D ru^z\,\mathrm dz\,\mathrm dr
 =-\int_D r\partial_z p_{\mathrm m}\,\mathrm dz\,\mathrm dr=0 .
\]
Thus $u^z$ has zero weighted mean, and $u^r$ vanishes on both walls, so
$\|\mathbf{v}\|_\infty\lesssim\|\nabla \mathbf{v}\|_\infty$. The weighted mean of $\varrho$ is
conserved. A constant multiple of $B$ is a gradient, so we may subtract
this mean throughout the estimates.

\begin{lemma}[Smoothing the incoming flow]\label{hf:smoothlemma}
Assume $\|V_\Xi\|_\infty\lesssim G^2$ and \eqref{hf:material} with the scales of
Section~\ref{sec:scales}. For $\ell\geq50$ and sufficiently large $N$ at this order, there is
a spatially smooth weighted divergence-free velocity $\bar{\mathbf{v}}$, tangent to both walls,
with $\bar{\mathbf{v}}(0)=0$. Let $\bar \Xi$ be its flow with $\bar \Xi(0)=\Xi(0)$ and
$\bar\varrho$ the scalar transported from the smoothed initial datum.
\begin{enumerate}
\item At common physical points for the fields and common labels for the paths,
\begin{equation}\label{hf:force}
 \begin{aligned}
 \|(\bar{\mathbf{v}}-\mathbf{v},\bar\varrho-\varrho)\|_{C_tC^1}
 +\|\bar \Xi-\Xi\|_{C_tC^1}&\leq N^{-4\ell/5},\\
 \|V_{\bar \Xi}-V_\Xi\|_\infty+\|\Pi_{\bar \Xi}-\Pi_\Xi\|_\infty
 +\|r_{\bar \Xi}\|_{C_tL^2}&\leq N^{-4\ell/5}.
 \end{aligned}
\end{equation}
\item For each fixed $d\geq0$, the multiplier norms of $V_{\bar \Xi}$,
$(D_y\bar \Xi)^{-1}$ and $B_{\bar \Xi}$ on $B^{d,\ell+1}$ are bounded by
$P_{\ell,d}$. The oscillation of $V_{\bar \Xi}$ on a rectangle of widths
$K^{-1},H^{-1}$ is at most $PN^{-1/20}$.
\item In the normalized norm of Section~\ref{sec:profiles},
\begin{equation}\label{hf:smootheddefect}
 \|r_{\bar \Xi}\|_{d,M}\leq P_{\ell,d}N^{-2\ell/5}, \qquad d\geq 0.
\end{equation}
\end{enumerate}
\end{lemma}

\begin{proof}
To preserve the wall condition we smooth a stream function. With
$w=r^2/2$, $w_\pm=r_\pm^2/2$, let
\[
 s(t,z,w)=\int_{w_-}^w u^z(t,z,\sqrt{2v})\,\mathrm dv,\qquad
 (s_w,-s_z)=(u^z,ru^r).
\]
Indeed, weighted incompressibility and slip imply $s_z=-ru^r$. The wall traces satisfy
\[
 s|_{w_-}=0,\qquad \partial_z s|_{w_+}=0,\qquad
 \int_{\mathbb T}s(z,w_+)\,\mathrm dz=\int_D ru^z\,\mathrm dz\,\mathrm dr=0,
\]
so $s|_{w_+}=0$ as well.

Just outside each wall, extend $f$ at $w_\pm+h$ by
$\sum_{m=1}^{4\ell+1}c_m f(z,w_\pm-mh)$, where
$\sum_{m=1}^{4\ell+1}c_m(-m)^j=1$ for $0\leq j\leq4\ell$.
This matches the normal derivatives through order $4\ell$.
Let $J_K$ convolve the extension at scale $K^{-1}$ with a smooth compactly
supported signed kernel of mass one and vanishing moments of orders
$1,\dots,4\ell-1$. For large $K$, Taylor's formula and differentiation of the kernel yield
\[
 \|J_Kf-f\|_{C^d}\lesssim_\ell K^{d-k}\|f\|_{C^k},\qquad
 \|J_Kf\|_{C^{k+i}}\lesssim_{\ell,i}K^i\|f\|_{C^k},
 \quad 0\leq d\leq k\leq4\ell,\ i\geq 0.
\]
Subtract from $J_Ks$ the affine interpolant in $w$ of its wall traces.
Since interpolation is bounded on each $C^k$ and both traces of $s$ vanish,
the estimates persist. The corrected stream defines $\bar{\mathbf{v}}$ with
weighted divergence zero, slip and initial rest. The filter commutes with
$\partial_t$. Apply $J_K$ also to $\varrho(0)$ and adjust its weighted mean
by a constant bounded by the approximation error.

To estimate the acceleration, let $\mathbb P_r f=f-\nabla p_f$ denote the
weighted slip projection. With $\nu$ the outer unit normal, its pressure satisfies
\[
 \operatorname{div}(r\nabla p_f)=\operatorname{div}(rf),\qquad
 \partial_\nu p_f=f\cdot\nu\quad\text{on }\partial D.
\]
The Neumann estimate and Sobolev embedding on the fixed strip \cite{adn,gt}
yield $\|\mathbb P_r f\|_{C^d}\lesssim_d\|f\|_{H^{d+2}}$.
Apply this bound to $\mathbf{v}_t=\mathbb P_r(B\varrho-\mathbf{v}\cdot\nabla \mathbf{v})$.
By \eqref{hf:physical} and $4\ell(1+1/(4\ell))=4\ell+1$,
\[
 \|\mathbf{v}_t\|_{C^{4\ell-2}}+\|s_t\|_{C^{4\ell-1}}\leq P_\ell N^{4\ell+1},
 \qquad \|s_t\|_\infty\leq PN^{2(1+1/(4\ell))}\leq PK^2 .
\]
Recovering the velocity costs one stream derivative. Thus for $d\leq4\ell-2$,
\begin{equation}\label{hf:taylor}
 \begin{aligned}
 \|\bar{\mathbf{v}}-\mathbf{v}\|_{C_t^1C^d}+\|\bar\varrho(0)-\varrho(0)\|_{C^d}
 &\leq P_\ell N^{4\ell+1}K^{d+2-4\ell}\\
 &=P_\ell N^{-\ell+1+5(d+2)/4}.
 \end{aligned}
\end{equation}
At higher orders, apply the kernel bound with $k=2,1,0$ to
$s$, $\varrho(0)$ and $s_t$, respectively. Then
\[
 \|D^i\nabla(\bar{\mathbf{v}},\bar\varrho(0))\|_\infty\leq P_iK^i,\qquad
 \|D^i\bar{\mathbf{v}}_t\|_\infty\leq P_iK^{i+3}.
\]

We compare the paths in the moving labels of $\Xi$ to avoid exponential
dependence on $\|\nabla \mathbf{v}\|_\infty$. Indeed,
\[
 Z=\Xi^{-1}\circ\bar \Xi,\qquad Z(0)=\mathrm{id},\qquad
 Z_t=v\circ Z,\qquad v=F^{-1}[(\bar{\mathbf{v}}-\mathbf{v})\circ \Xi].
\]
Let $\epsilon=N^{-\ell+19/4}$. For $d=0,1,2$ the right side of
\eqref{hf:taylor} is $P_\ell\epsilon K^{d-1}$. Since
$\|D_y(F,F^{-1})\|_\infty\leq PK$, the equation for $Z$ and its derivative
yield
\[
 K\|v\|_\infty+\|Dv\|_\infty+
 K\|Z-\mathrm{id}\|_\infty+\|DZ-I\|_\infty\leq P_\ell\epsilon .
\]
Write $\bar F=D_y\bar \Xi$ and $\bar Q=\bar\varrho\circ\bar \Xi$. Using
$\bar \Xi=\Xi\circ Z$, $(\bar\varrho-\varrho)\circ\bar \Xi=\bar Q-Q\circ Z$
and $\bar F_t=(\nabla\bar{\mathbf{v}}\circ\bar \Xi)\bar F$, we obtain
\[
 K\|\bar \Xi-\Xi\|_\infty+\|\bar F-F\|_{C_t^1L^\infty}+\|\nabla_y(\bar Q-Q)\|_\infty
 +\|(\bar{\mathbf{v}}-\mathbf{v},\bar\varrho-\varrho)\|_{C_tC^1}\leq P_\ell\epsilon .
\]
With $a_v=\mathbf{v}_t+\mathbf{v}\cdot\nabla\mathbf{v}$, let
$e=a_{\bar v}-a_v-B(\bar\varrho-\varrho)$. By \eqref{hf:taylor} and the preceding bound for $\bar\varrho-\varrho$,
$\|e\|_{C_tC^1}\leq P_\ell K\epsilon$.
Since $a_v-B\varrho=-\nabla p_{\mathrm m}$, its pullback through $\bar\Xi$ is a gradient.
Formula \eqref{ln:defect} and $Z=\Xi^{-1}\circ\bar\Xi$ yield
\[
 \begin{aligned}
 r_{\bar\Xi}&=\mathbb P[\bar F^T(e\circ\bar\Xi)],\\
 \Pi_{\bar\Xi}-\Pi_\Xi\circ Z&=-\big[D_xe+(\bar\varrho-\varrho)D_xB\big]\circ\bar\Xi .
 \end{aligned}
\]
By \eqref{hf:physical} and the projection estimate above, $\|a_v\|_{C^2}\leq PK^4$,
so $\|D_x(B\otimes\nabla\varrho-D_xa_v)\|_\infty\leq PK^4$. At common labels,
\[
 \|r_{\bar\Xi}\|_{C_tL^2}+\|\Pi_{\bar\Xi}-\Pi_\Xi\|_\infty
 \leq P_\ell K\epsilon+PK^4\|\bar\Xi-\Xi\|_\infty
 \leq P_\ell N^{-\ell+17/2}.
\]
Since $-\ell+17/2<-4\ell/5$ for $\ell\geq50$, this implies \eqref{hf:force}.

For $i\geq1$ the term linear in $D^{i+1}\bar\Xi$ has propagator
$\bar F(t)\bar F(s)^{-1}$. Each remaining term has $k\geq2$ path factors of
orders $a_j\geq1$, $\sum_j a_j=i+1$. By induction its size is at most
$P_i K^{k-1+\sum_j(a_j-1)}=P_iK^i$, hence $\|D^i\bar F\|_\infty\leq P_iK^i$.
The same bound holds for
$\bar F_t=(\nabla\bar{\mathbf{v}}\circ\bar \Xi)\bar F$, $\nabla_y\bar Q$,
$\bar F^{-1}$ and $B_{\bar \Xi}$. The mixed interpolation of
Section~\ref{sec:linear} now applies. Comparing to $V_\Xi$ at the two
endpoints of a segment in the rectangle bounds the variation by
\[
 P\big(N^{1+1/(4\ell)}/K+N^{9/10}/H+N^{-4\ell/5}\big)\leq PN^{-1/20}.
\]

Finally the flat projection estimate of Section~\ref{sec:linear} and
the bound for $\bar{\mathbf{v}}_t$ imply $\|r_{\bar \Xi}\|_{C_tH^n}\leq P_{\ell,n}K^{n+3}$.
Choose $n=\max(2d,25)$ so that $K^{3/n}\leq N^{3/20}=M/K$.
Interpolation on the fixed label strip with \eqref{hf:force} yields
\[
 M^{-i}\|D^i r_{\bar \Xi}\|_{C_tL^2}
 \leq P_{\ell,n}N^{-(1-i/n)4\ell/5}
 \big((K/M)K^{3/n}\big)^i\leq P_{\ell,n}N^{-2\ell/5},
 \qquad 1\leq i\leq d.
\]
Summing over $i$ yields \eqref{hf:smootheddefect}.
\end{proof}

\subsection{One corrected wave}

In the outgoing chart $y'=\mathcal R(y)$ we align $n=\nabla_y\phi_0$ with the first
coordinate near $y_*$. Let $\mathcal R$ be the time-one Hamiltonian flow of
$\alpha_0|y-y_*|^2\rho(y)/2$, where $|\alpha_0|\leq\pi$ is the rotation angle
relative to the original chart and $\rho$ is a radial cutoff supported in a fixed interior disk.
On a smaller disk containing the packet and its $P/M$ neighborhood, take $\rho=1$
and $\phi_0$ affine. There $\mathcal R$ is a rigid rotation and $\partial_{y'_2}(\phi_0\circ\mathcal R^{-1})=0$.
The chart derivatives are uniformly bounded, and area preservation implies
\[
 F'=F(D\mathcal R)^{-1},\qquad n'=(D\mathcal R)^{-T}n,\qquad Jn'=D\mathcal R\,Jn .
\]
Each transition uses at most two such charts. Take the next Fourier projection
in the periodic variable of the common outgoing chart, where $K/M^{9/10}=N^{-1/100}$.

\begin{proposition}[Propagation of derivative bounds]\label{hf:handoff}
Assume the hypotheses of Lemma~\ref{hf:smoothlemma} on $[0,E]$.
Let the smoothed flow satisfy \eqref{ry:cap} there and \eqref{ry:shear}
through $\gamma=3$ with a fixed constant. After locating $a_+$, take
$a_+\leq T\leq E$ with $\gamma(T)\leq3$. On $[0,T]$ assume both parts of
Proposition~\ref{ln:inverse} apply to the smoothed flow with $L=\lfloor N\rfloor$
in \eqref{ln:small}, and assume \eqref{ln:jac} for the trial.
Use the degree and return normalization of Section~\ref{sec:profiles}.
Let $\ell\geq50$ and $\ell_+\in\{\ell,\ell+1\}$. Take
$N$ large at this order with $e^{-c/\sqrt\delta}\leq N^{-4\ell}$ for the
constant in \eqref{pf:eta}.
Let $(\mathbf{v}_+,\varrho_+)$ be the corrected fields and $\Xi_+$ their path in common
initial labels, $\Xi_+(0)=\Xi(0)$. Write $\bar \Xi$ for the smoothed path.
\begin{enumerate}
\item The estimates \eqref{hf:material} hold in the outgoing chart at frequency
$M$ and order $\ell_+$.
\item Let $D_+=(\mathbf{v}_+-\mathbf{v},\varrho_+-\varrho)$. On the common interval $[0,T]$ and
before the release time $a$, respectively,
\begin{equation}\label{hf:overlap}
 \begin{aligned}
 \|D_+\|_{C_tL^\infty}+\|\Xi_+-\Xi\|_{C_tL^\infty}
 &\leq P/M, &\|\nabla D_+\|_{C_tL^\infty}&\leq P,\\
 \sup_{0\leq t\leq a}\|D_+(t)\|_\infty &\leq N^{-\ell/20}.
 \end{aligned}
\end{equation}
\item Let $\phi=\phi_0\circ\bar \Xi^{-1}$ be the physical phase. With $k=\nabla_x\phi$ and the envelope and ray amplitudes from
\eqref{pf:leading} evaluated at $y=\bar \Xi^{-1}(t,x)$,
\begin{equation}\label{hf:packet}
 \nabla D_+=\chi\left(\frac{AJk\otimes k}{|k|^2},\,\sigma k\right)\psi'(M\phi)+O(PK/M).
\end{equation}
The leading term is extended by zero off the packet. The oscillatory profiles
are supported within distance $P/H$ of $\bar \Xi(t,y_*)$. The gradient of
the mean increment is bounded by $P(K/M)^2$ on the annulus.
The phase along corrected particles satisfies \eqref{hf:phase} below.
\end{enumerate}
\end{proposition}

\begin{proof}
\emph{Correction.}
Let $D_*=\ell_+$, $s=4\ell_++8$ and $\eta=(K/M)^{\ell_+-2}=N^{-3(\ell_+-2)/20}$.
Since $Mv(K/M)^2=1$ for $v=(KH)^{-1/2}$, Proposition~\ref{pf:complete}
and \eqref{hf:smootheddefect} yield, for $\Xi^a=\bar\Xi\circ C^a$,
\begin{equation}\label{hf:fulldefect}
 \|r_{\Xi^a_M}\|_{C_tH^{s+1}}
 \leq P\big[Mv(K/M)^{\ell_+}+M^2N^{-2\ell/5}\big]
 =P\big[\eta+N^{14/5-2\ell/5}\big]\leq P\eta .
\end{equation}
In dilated labels write $F^a=D \Xi^a_M$ and let $Q^a_M$ be the trial scalar.
Apply Proposition~\ref{pf:bounds} and Lemma~\ref{pf:relative} to the relative
position equation, its time derivative and the initial scalar gradient. Each
normalized derivative costs at most $P$. The Jacobian identity then implies
\[
 \|(F^a,F^a_t,\nabla Q^a_M)\|_{C_tW^{s+3,\infty}}
 +\|(F^a)^{-1}\|_\infty\leq P .
\]
Thus $H_{\rm ep}\leq P$ and $P_s(H_{\rm ep})\|r_{\Xi^a_M}\|_{C_tH^{s+1}}\leq1$
for $N$ large at this order. For $Y=\Xi^a_M\circ S$, $S=\mathrm{id}+h$,
\eqref{ep:bound} yields
\begin{equation}\label{hf:precision}
 \|h\|_{C_t^2H^s}+\|Y-\Xi^a_M\|_{C_t^1H^s}
 +\|\Pi_Y-\Pi_{\Xi^a_M}\circ S\|_\infty\leq P\eta .
\end{equation}

\emph{Common initial labels.}
Let $S_0=S(0)$ and $R=S\circ S_0^{-1}$. In dilated units the path
and scalar with the original initial placement are $\Xi^a_M\circ R$ and $Q^a_M\circ S_0^{-1}$.
By \eqref{ep:restore} and Sobolev embedding,
\[
 \|R-\mathrm{id}\|_{C_t^1C^{4\ell_++2}}
 +\|S_0^{-1}-\mathrm{id}\|_{C^{4\ell_++2}}\leq P\eta .
\]
In physical coordinates \eqref{ep:fields} yields
$\|(\mathbf{v}_+-\mathbf{v}^a,\varrho_+-\varrho^a)\|_{C_tC^d}\leq PM^{d-1}\eta$ for $d=0,1$.
In the same dilated chart the restored deformation is $(F^a\circ R)DR$.
Its time derivative is
\[
 (F_t^a\circ R)DR+(DF^a\circ R)[R_t]DR+(F^a\circ R)DR_t .
\]
The scalar gradient is $(DS_0^{-1})^T(\nabla Q^a_M\circ S_0^{-1})$.
In both formulas the difference from the trial is $O(P\eta)$ in $C^{4\ell_+}$
by the composition estimate and the bounds for $R-\mathrm{id}$ and $S_0^{-1}-\mathrm{id}$.
Returning to the original scale in the outgoing chart, for
$E_V=V_{\Xi_+}-V_{\Xi^a}$ we obtain
\begin{equation}\label{hf:labels}
 \begin{aligned}
 M^{-i}\|D_y^i E_V\|_\infty &\leq P\eta &&(0\leq i\leq4\ell_+),\\
 M^{-9j/10}\|\partial_2^j E_V\|_\infty &\leq P\eta M^{j/10}
 \leq PN^{(44-\ell_+)/100} &&(0\leq j\leq\ell_++1).
 \end{aligned}
\end{equation}

\emph{Field and path increments.}
The trial oscillations have size $P/M$ and support in the image of the label
rectangle under $\bar \Xi$, of diameter at most $P/H$. By \eqref{pf:prefix}
the full-interval mean has size $PK/M^2$ and gradient bounded by $P(K/M)^2$.
Thus \eqref{pf:gradients}, \eqref{hf:force} and \eqref{hf:precision} imply
\eqref{hf:packet} and the field bounds in \eqref{hf:overlap}. For the paths,
\[
 \|\Xi_+-\Xi\|_\infty
 \leq P\eta/M+\|\bar F\|_\infty\|C^a-\mathrm{id}\|_\infty+N^{-4\ell/5}
 \leq P/M .
\]
On $[0,a]$ the oscillations carry the factor $e^{-c/\sqrt\delta}\leq N^{-4\ell}$.
By \eqref{pf:prefix}, \eqref{pf:scalarerror}, \eqref{hf:force} and \eqref{hf:precision},
using $H/(L+1)\leq N^{-1/20}$ and $(K/M)^{\ell_+}\leq\eta$, we obtain
\[
 \sup_{0\leq t\leq a}\|D_+(t)\|_\infty
 \leq P_\ell\big[M^{-1}N^{-4\ell}+KM^{-2}(N^{-\ell/20}+N^{-4\ell})
       +M^{-1}\eta+N^{-4\ell/5}\big]\leq N^{-\ell/20}.
\]

\emph{Outgoing bounds.}
The wave moves particles mainly along its fronts. To measure the change
of phase, let $\widehat R(y)=M^{-1}R(My)$, so
$\Xi_+=\bar \Xi\circ C^a\circ\widehat R$. By \eqref{pf:phaseflow},
\[
 M(\phi\circ \Xi_+-\phi_0)=(\alpha-\zeta)^\sharp\circ\widehat R
       +M(\phi_0\circ\widehat R-\phi_0).
\]
In particular \eqref{pf:phaseflow} yields
$\|(\alpha-\zeta)^\sharp\|_\infty+M^{-1}\|D_y[(\alpha-\zeta)^\sharp]\|_\infty\leq PK/M$.
Since
$M\|\widehat R-\mathrm{id}\|_\infty+\|D\widehat R-I\|_\infty\leq P\eta$
and $\eta\leq K/M$, it follows that
\begin{equation}\label{hf:phase}
 M\|\phi\circ \Xi_+-\phi_0\|_\infty+
 \|\nabla_y(\phi\circ \Xi_+-\phi_0)\|_\infty\leq PK/M .
\end{equation}

Under $y'=\mathcal R(y)$ the relative flow becomes
$\mathcal R\circ C(t,\cdot,\zeta)\circ\mathcal R^{-1}$ and the phase becomes
$\phi_0\circ\mathcal R^{-1}$. In these labels, writing
$\bar F=D_y\bar \Xi$ and $\bar Q=\bar\varrho\circ\bar \Xi$, the trial satisfies
\[
 F^a=\big[(\bar F\circ C)(D_y C+M\partial_\zeta C\otimes\nabla_y\phi_0)\big]^\sharp,
 \qquad Q^a=\bar Q+(\xi^f)^\sharp(0).
\]
Under $K^{-1}D_y,\partial_\zeta$ the bounds for $C-y,C_t$ in
\eqref{pf:phaseflow} are $P/M$, also after the smooth change of chart.
Each derivative of $\bar F$ or $\bar F_t$ costs $PK$ and
$\partial_\zeta C=O(P/M)$. For the initial scalar a derivative on
the phase costs $PM$, canceled by the factor $M^{-1}$ in \eqref{pf:ansatz}.
Thus Proposition~\ref{pf:bounds} and Lemma~\ref{hf:smoothlemma} bound
the profiles of $F^a,F_t^a,\nabla_yQ^a$ by $P$ under these derivatives.
By Lemma~\ref{pf:relative}(i), these profiles are independent of $\zeta$
outside the $P/M$ neighborhood of the rectangle. Inside it the chart is rigid and $\partial_2\phi_0=0$.
For each such profile $f$, the chain rule thus reduces to
$\partial_2 f^\sharp=(\partial_2 f)^\sharp$ throughout the chart, whereas
$D_y f^\sharp=(D_y f)^\sharp+M(\partial_\zeta f)^\sharp D_y\phi_0$.
With $q=\ell_++1$,
\eqref{hf:labels} therefore implies
\[
 \begin{aligned}
 \|D_y^{4\ell_+} V_{\Xi_+}\|_\infty
 &\leq P_\ell M^{4\ell_+}\leq M^{4\ell_++1},\\
 M^{-9q/10}\|\partial_2^q V_{\Xi_+}\|_\infty
 &\leq P_\ell\big[(K/M^{9/10})^q+\eta M^{q/10}\big]\\
 &\leq P_\ell\big[N^{-q/100}+N^{(44-\ell_+)/100}\big]\leq1 .
 \end{aligned}
\]
This establishes \eqref{hf:material} for both choices of $\ell_+$.
For the next application of \eqref{hf:physical} and Lemma~\ref{hf:smoothlemma}
we also need $\|V_{\Xi_+}\|_\infty\lesssim G_+^2$. Section~\ref{sec:renew}
deduces this bound from \eqref{hf:packet} and Lemma~\ref{ry:deform}(i).
\end{proof}

\section{Iteration at successive returns}\label{sec:renew}

Fix an interior point $x'_*=(z_*,r_*)$ and let $y_*$ be its initial area label.
Write $x_j(t)$ and $\bar x_j(t)$ for the particles issuing from $x'_*$ in the
exact and filtered flows of stage $j$. The scalar slope $G_j$ determines the
strength of the shear, and $N_j$ is the frequency of the wave producing it.
For a large parameter $B_{\rm init}$ take
\[
 \delta_0=e^{-B_{\rm init}},\qquad G_0=e^{B_{\rm init}^2},\qquad
 N_0=\lceil e^{B_{\rm init}^3}\rceil .
\]
For each successive wave let $G_{j+1}=G_j^{11/10}$ and $N_{j+1}=N_j^{7/5}$.
For every wave, including the first, take the Fej\'er degree
\begin{equation}\label{rn:degree}
 p_j=\lceil G_j^{16}\rceil .
\end{equation}
This choice controls both the positive curvature increment and the action of
the shear on the projected mean.

At release time $a_j$ the target scalar gradient is $-G_j\nu_j$, where
$\nu_j=(\delta_j,\nu_{j,r})$, $\nu_{j,r}=\sqrt{1-\delta_j^2}$.
Start with $a_0=0$. Choose $d_*$ so that $d_*\sqrt{b(r)\nu_{j,r}}>4$
throughout the annulus for $0<\delta_j\leq1/4$. Let $r_j,\bar r_j$ be the
radii of $x_j,\bar x_j$ at $a_j$. The exact shear rate $\Omega_j$ and the
rotation time $\tau_j$ of the incident wave on the filtered flow are
\[
 \Omega_j=\sqrt{b(r_j)G_j},\qquad
 \tau_j=\frac{1}{\delta_j\sqrt{\nu_{j,r}b(\bar r_j)G_j}} .
\]
We follow the shear on $I_j=[a_j,E_j]$, where
$E_j=a_j+d_*/(\delta_j\sqrt{G_j})>a_j+4\tau_j$.

\begin{proposition}[Successive waves]\label{rn:strip}
For every integer $\ell_0\geq50$ and then sufficiently large
$B_{\rm init}$ there exist exact solutions $(\mathbf{v}_j,\varrho_j)$ on $[0,E_j]$,
with $\mathbf{v}_j(0)=0$, and orders $\ell_j\to\infty$ with
$\ell_{j+1}-\ell_j\in\{0,1\}$, satisfying the following estimates.
\begin{enumerate}
\item The intervals $I_j$ are strictly nested, with
\begin{equation}\label{rn:time}
 a_{j+1}-a_j=(2+O(\delta_j^2))\tau_j,\qquad
 \delta_{j+1}=\tfrac12\delta_j+O(\delta_j^3).
\end{equation}
On $I_j$, at $x_j(t)$,
\begin{equation}\label{rn:prep}
 \left|\frac{\nabla \mathbf{v}_j}{\Omega_j}+\Omega_j(t-a_j)\delta_j J\nu_j\otimes\nu_j\right|
 +\left|\frac{\nabla\varrho_j}{G_j}+\nu_j\right|\leq\tfrac12\delta_j^{10}.
\end{equation}
\item On $[0,E_j]$ the curvature is at most $1/4$ and
\begin{equation}\label{rn:global}
 \sup_{[0,E_j]}\|\nabla(\mathbf{v}_j,\varrho_j)\|_\infty\lesssim G_j,\qquad
 \sup_{I_j}\|\nabla \mathbf{v}_j\|_\infty\lesssim\sqrt{G_j}.
\end{equation}
For every $a_j<T\leq E_j$, the filtered flow $\bar\Xi_j$ admits both
inverses in Proposition~\ref{ln:inverse} with $L=\lfloor N_j\rfloor$.
At every common physical point,
\begin{equation}\label{rn:onesided}
 \partial_r(\varrho_{j+1}-\varrho_j)(t,x)\leq 2^{-j},
 \qquad 0\leq t\leq E_{j+1}.
\end{equation}
\item The bounds \eqref{hf:material} hold at $(N_j,G_j,\ell_j)$.
The increments satisfy \eqref{hf:overlap} and \eqref{hf:packet} with
prefactors $P_j\leq N_j^{1/(4\ell_j)}$. Along the marked particle
\eqref{rn:marked} holds with the incident slope normalized by
$q_*(a_{j+1})=G_{j+1}$. The initial wave satisfies
$\sup_{[0,E_0]}\|(\mathbf{v}_0,\varrho_0)\|_\infty\leq P_{\ell_0}(G_0)/N_0$.
\end{enumerate}
\end{proposition}

\begin{proof}
\emph{Choice of orders.}
On any finite sequence satisfying \eqref{rn:time} we have
$\delta_{j+1}\leq3\delta_j/4$ and
$\log(2\delta_{j+1}/\delta_j)=O(\delta_j^2)$. Summing yields
$\log\delta_j^{-1}=B_{\rm init}+j\log2+O(\delta_0^2)$. Thus
\begin{equation}\label{lim:rates}
 \log G_j=(11/10)^j\log G_0,\qquad
 \delta_j^{-1/2}\sim2^{j/2}\delta_0^{-1/2},\qquad
 \log N_j=(7/5)^j\log N_0 .
\end{equation}
Each wave, including the initial wave, contributes at most $C_0G_i$ and
$C_0\sqrt{G_i}$ to the respective bounds in \eqref{rn:global}, as verified below.
The tolerance in Proposition~\ref{ry:return} is fixed and the errors in
\eqref{pf:comparison} and \eqref{hf:packet} are at most one, so $C_0$ depends
only on the annulus and $d_*$. For $G_0^{1/20}\geq2$ and $\alpha\in\{1/2,1\}$,
$G_{i+1}^\alpha/G_i^\alpha=G_i^{\alpha/10}\geq2$ and
$\sum_{k\leq i}G_k^\alpha\leq2G_i^\alpha$.
We fix $2C_0$ in \eqref{rn:global} before choosing the orders.

For fixed order $\ell$ let $P_\ell$ dominate the finitely many polynomial
prefactors in the two steps $\ell\to\ell$ and $\ell\to\ell+1$, including
the outgoing derivative bounds and the next filtering. By \eqref{rn:degree}
it suffices to allow polynomials in $G_{j+1},\delta_j^{-1},2^j$. Writing
$R=B_{\rm init}$ in this calculation, we have
\[
 \begin{aligned}
 \frac{\log(2+P_\ell)}{\log N_j}
 &\lesssim_\ell\frac{(11/10)^jR^2+R+j}{(7/5)^jR^3}\to0,\\
 \frac{\delta_j^{-1/2}}{\log N_j}
 &\gtrsim\frac{e^{R/2}}{R^3}\left(\frac{\sqrt2}{7/5}\right)^j\to\infty .
 \end{aligned}
\]
Also
$\log(\delta_j^{-1}2^j)/\log G_j\lesssim(R+j)/((11/10)^jR^2)\to0$.
For the finitely many $c,m>0$ needed at order $\ell$ we may therefore require
\[
 P_\ell\leq N_j^{1/(4\ell)},\qquad
 P_\ell N_j^{-c}\leq N_j^{-c/2},\qquad
 e^{-c/\sqrt{\delta_j}}\leq N_j^{-m},\qquad
 G_j^{-c}\leq 2^{-j-m}\delta_j^m .
\]
Include the prefactors in \eqref{pf:comparison}, \eqref{hf:physical} and the
summable errors below. Increasing $B_{\rm init}$ makes these comparisons
uniform for $\ell=\ell_0$, $j\geq0$. Take $J_{\ell_0}=0$ and successively
$J_{\ell+1}>J_\ell+1$ so that they hold at order $\ell+1$ for $j\geq J_{\ell+1}$.
Let $\ell_j=\ell$ for $J_\ell\leq j<J_{\ell+1}$. The factors in $P_\ell$ cover
the last step $\ell\to\ell+1$ of each block. The choices depend only on
bounds for finite sequences of returns.

\smallskip\noindent\emph{The initial wave.}\label{rn:seed}
On the stationary background $\mathbf{v}=\varrho=0$, lift $z$ on an interior
disk about $x'_*$. Multiply the expression
\[
 -\delta_0(z-z_*)-\nu_{0,r}\frac{r^2-r_*^2}{2r_*}
\]
by a smooth cutoff supported there and equal to one on a smaller concentric
disk. Extending by zero yields a periodic phase $\phi_0$, affine in area labels on the smaller disk.
Take the outgoing chart rigid on the smaller disk and the smooth envelope
$0\leq\chi\leq1$ supported there, equal to one near $x'_*$. Here $k=(-\delta_0,-\nu_{0,r}r/r_*)$,
$k(x'_*)=-\nu_0$, and \eqref{ry:system}, \eqref{ry:symbol} yield
\[
 \sigma=G_0,\qquad A=tb(r)k_zG_0,\qquad \lambda=b(r)k_rG_0<0 .
\]
At $x'_*$,
\[
 \left(\sigma k,\frac{AJk\otimes k}{|k|^2}\right)=(-G_0\nu_0,-t b(r_*)G_0\delta_0 J\nu_0\otimes\nu_0).
\]
On $\operatorname{supp}\chi$, $|A|\lesssim E_0\delta_0G_0\lesssim\sqrt{G_0}$
and $\sigma|k|\lesssim G_0$.

Use the stationary construction of Section~\ref{sec:profiles} with
$K=H=1$, $M=N_0$, $D_*=\ell_0$ and degree $p_0$ from \eqref{rn:degree}.
The means satisfy $W_d(E_0)=0$, $(W_d)_t(0)=0$ and
$h_d(0)=I_d(0)-g_0\cdot W_d(0)=0$. The higher oscillatory data vanish,
so the trial starts from rest with scalar
$G_0N_0^{-1}\chi\psi_{p_0}(N_0\phi_0)$.
Since the background defect vanishes, \eqref{pf:defect} and
\eqref{pf:curvature} yield, for $s=4\ell_0+8$,
\[
 \|r_{\Xi^a_{N_0}}\|_{C_tH^{s+1}}\leq PN_0^{1-\ell_0},\qquad
 \sup\kappa_{\rm trial}\leq\frac{CG_0}{p_0-1}+\frac P{N_0}.
\]
By \eqref{rn:degree}, $CG_0/(p_0-1)\leq1/16$. The stationary profile
bounds and Lemma~\ref{pf:relative} yield $P\leq\exp(C_{\ell_0}B_{\rm init}^2)$.
Since $\log N_0\geq B_{\rm init}^3$, Proposition~\ref{ep:correction} yields
an exact flow from rest with curvature at most $1/8$ and dilated error
$PN_0^{1-\ell_0}\leq\eta_0=N_0^{-\ell_0/5}$.

By \eqref{pf:phaseflow}, the proof of \eqref{hf:phase} with
$(K,M,\eta)=(1,N_0,\eta_0)$ bounds the marked phase by $P/N_0$.
Thus \eqref{pf:gradients} yields \eqref{rn:prep} with error $P/N_0$.
The bounds for $A,\sigma k$ imply \eqref{rn:global}, and the corrected
fields have size $P/N_0$.
In the aligned chart each ordinary derivative of the trial costs $N_0$,
whereas tangential derivatives act only on slow factors. Repeating the
scaling in \eqref{hf:labels} with $M=N_0$, $\eta=\eta_0$ and $q=\ell_0+1$,
we obtain
\[
 \begin{aligned}
 \|D_y^{4\ell_0}V_{\Xi_0}\|_\infty&\leq PN_0^{4\ell_0}\leq N_0^{4\ell_0+1},\\
 N_0^{-9q/10}\|\partial_2^qV_{\Xi_0}\|_\infty
 &\leq P(N_0^{-9q/10}+\eta_0N_0^{q/10})\leq1 ,
 \end{aligned}
\]
since $\eta_0N_0^{q/10}=N_0^{-(\ell_0-1)/10}$.

\smallskip\noindent\emph{Return of the incident wave.}
Suppose the stages through $j$ satisfy the indicated bounds and that
the filtered stage $j$ admits both inverses of Proposition~\ref{ln:inverse} with $L=\lfloor N_j\rfloor$
for every $a_j<T\leq E_j$. The verification of the inverses below applies
to the initial wave and to each successor.

Omit $j$ on incoming quantities and write $+$ for $j+1$.
On a disk about $y_*$ take
$\phi_0(y)=(\bar F(a,y_*)^Te_z)\cdot(y-y_*)$, so $k(a,y_*)=e_z$.
At the common label $y_*$, the identities $(\nabla\mathbf{v})\circ\Xi=F_tF^{-1}$
and $(\nabla\varrho)\circ\Xi=F^{-T}\nabla_yQ$ imply, by \eqref{hf:force},
\[
 |(\nabla\bar{\mathbf{v}},\nabla\bar\varrho)(t,\bar x(t))-
   (\nabla \mathbf{v},\nabla\varrho)(t,x(t))|\leq PN^{-4\ell/5}.
\]
The relative change in $\Omega$ obeys the same bound by smoothness of $b$.
Since $\delta\Omega(E-a)\lesssim1$, the unused half of the tolerance in
\eqref{rn:prep} absorbs these errors. The filtered curvature stays below
one. Write $r(t)$ for the radius of this filtered particle and
$s=\sqrt{b(r(a))G}(t-a)$.

Let $a_+$ be the first zero of $A$ after $s=1$. For the unit wave normal
$n=k/|k|$, take $\nu_+=-n(a_+)$ at the mark. Proposition~\ref{ry:return}(i)
yields \eqref{rn:time} and $(\nu_+)_r>0$. Use the normalization $q_*(a_+)=G_+$ of
Section~\ref{sec:profiles}, where $*$ denotes evaluation at the marked label.
In the rotation variable $\gamma=(t-a)/\tau_j$,
\[
 \frac{E_+-a_+}{\tau_j}
 =d_*\sqrt{b(r(a))\nu_r}\,\frac{\delta}{\delta_+}G^{-1/20}
 \lesssim G^{-1/20}.
\]
Hence $I_+\subset[a+\tau_j,a+5\tau_j/2]\subset I_j$.
Integrating Proposition~\ref{ry:return}(iii) from $a_+$ on $I_+$ yields
\begin{equation}\label{rn:slow}
 \left|\frac q{G_+}-1\right|+\frac{|n+\nu_+|}{\delta}
 +\left|\frac{h(t)}{h(a_+)}-1\right|\lesssim G^{-1/20}.
\end{equation}
In particular $n_z=-\delta_+(1+O(G^{-1/20}))$.
Let $\Omega'=\sqrt{b(r(a_+))G_+}$. Since $A(a_+)=0$ and
$b(r(t))/b(r(a_+))=(h(t)/h(a_+))^{-3}$, \eqref{ry:system} implies
\begin{equation}\label{rn:after}
 \frac{A(t)}{\Omega'}=\int_{a_+}^t
 \frac{h(t)b(r(v))q(v)n_z(v)}{h(v)\Omega'}\,\mathrm dv
 =-\Omega'(t-a_+)\delta_+\big(1+O(G^{-1/20})\big).
\end{equation}
Here $\Omega'(t-a_+)\delta_+\leq d_*\sqrt{\sup b}$.

\smallskip\noindent\emph{Curvature before correction.}
By Lemma~\ref{ry:deform}(ii), the bound on $q_*$ preceding
Proposition~\ref{pf:bounds} and \eqref{pf:comparison}, we have $0<q\lesssim G_+$
throughout the packet. From \eqref{ry:system} and $A(0)=0$, on each ray
\[
 |A(t)|\leq h(t)\int_0^t\frac{b(r(v))q(v)|n_z(v)|}{h(v)}\,dv
 \lesssim tG_+, \qquad 0 \leq t\leq E_+.
\]
On $I_+$ the stronger bound $|A|\lesssim\sqrt{G_+}$ follows from
\eqref{rn:after} and \eqref{pf:comparison}.

By \eqref{pf:curvature} and \eqref{pf:gradients} the leading increments of
curvature and radial derivative have the form
\[
 \chi\Theta_{p_+}(M\phi)\big(\lambda n\otimes n,\sigma k_r\big).
\]
For $f=\lambda$ or $\sigma k_r$, \eqref{ry:symbol} and \eqref{rn:global}
at the incoming stage yield $|f_*|\lesssim G_+^2$, since
$|\lambda_*|\leq bq_*+2|A_*|\|\nabla\bar{\mathbf{v}}\|_\infty$.
By Proposition~\ref{ry:return}(ii),(iii),
\[
 |f_*|\lesssim G_+^2e^{-c/\sqrt\delta}\quad(s\leq1),\qquad
 f_*<0\quad(s\geq1,\ t\leq E_+).
\]
The same scalar inequality controls both increments,
\[
 [\chi\Theta_{p_+} f_*]_+\leq[f_*]_++\frac{[-f_*]_+}{p_+-1}.
\]
Indeed $n\otimes n$ is an orthogonal projection. For $f_*<0$ and $\chi=1$,
Figure~\ref{fig:one-sided-wave} shows the increment divided by $|f_*|$.

\begin{figure}[tbp]
\centering
\begin{tikzpicture}[x=1cm,y=1cm,>=stealth,font=\small,line cap=round]
  \draw[mechanismRust,dashed] (-4.7,.32)--(4.7,.32)
    node[right,inner sep=3pt] {$1/7$};
  \draw[->,black!65] (-4.98,0)--(5.02,0) node[right] {$s$};
  \foreach \x/\lab in {-4.7/{-\pi},4.7/{\pi}} {
    \draw[black!65] (\x,-.07)--(\x,.07);
    \node[below,inner sep=2pt] at (\x,-.09) {$\lab$};
  }
  \draw[black!35,densely dotted] (0,0)--(0,-2.24);
  \draw[mechanismBlue,line width=1pt] plot[domain=-1:1,samples=161,variable=\u]
    ({4.7*\u},{-2.24*(7*cos(180*\u)+6*cos(360*\u)+5*cos(540*\u)
      +4*cos(720*\u)+3*cos(900*\u)+2*cos(1080*\u)+cos(1260*\u))/28});
  \fill[mechanismBlue] (0,-2.24) circle (1.8pt);
  \node[below] at (0,-2.29) {$-\Theta_8(0)=-1$};
\end{tikzpicture}
\caption{The Fej\'er increment for $p=8$. At the mark $-\Theta_p(0)=-1$,
while $\sup_s[-\Theta_p(s)]_+\leq(p-1)^{-1}$ (dashed line).
Thus $p$ controls the positive increments of curvature and radial slope
without changing the slope at the mark.}
\label{fig:one-sided-wave}
\end{figure}
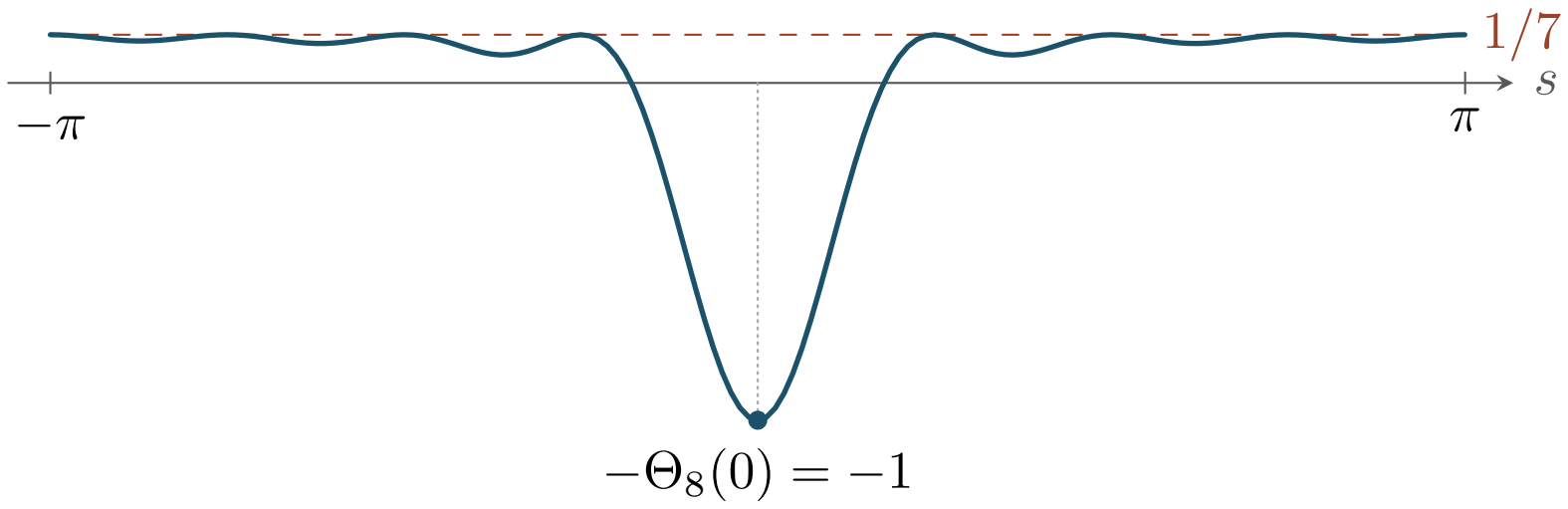

The errors in \eqref{pf:comparison}, \eqref{pf:curvature} and \eqref{hf:force}
total at most $P(N^{-1/20}+K/M+N^{-4\ell/5})\lesssim PN^{-1/20}$,
since $K/M=N^{-3/20}$. Thus on $[0,E_+]$,
\begin{equation}\label{rn:curv}
 \kappa_{\rm trial}(t)\leq\kappa_j(t)
 +CG_+^2\big(e^{-c/\sqrt\delta}+(p_+-1)^{-1}\big)+PN^{-1/20}.
\end{equation}

By \eqref{rn:degree} and \eqref{lim:rates}, the increment in \eqref{rn:curv}
plus $P\eta=P(K/M)^{\ell_+-2}$ is at most $2^{-j-4}$, with constants large
enough for both $\lambda$ and $\sigma k_r$. Starting from
$\sup\kappa_0\leq1/8$ and $E_0\leq1$, \eqref{rn:curv} verifies \eqref{ln:jac}
for the trial under the inductive bound
\begin{equation}\label{rn:allowance}
 \sup_{[0,E_j]}\kappa_j\leq\tfrac18+\sum_{i<j}2^{-i-4}\leq\tfrac14 .
\end{equation}
Proposition~\ref{pf:complete} and \eqref{hf:fulldefect} permit the correction
in Proposition~\ref{ep:correction}. Relabeling preserves the spatial supremum,
and \eqref{hf:precision} adds at most $P\eta$, so \eqref{rn:allowance} holds at
$j+1$. Proposition~\ref{hf:handoff} yields \eqref{hf:material}, \eqref{hf:overlap}
and \eqref{hf:packet} at the indicated orders. For $f=\sigma k_r$, the same
bound in \eqref{hf:packet} yields $[\partial_r(\varrho_+-\varrho)(t,x)]_+
\leq2^{-j-4}$ at every common physical point, hence \eqref{rn:onesided}.

Since $|\Theta_{p_+}|\leq1$, the bounds for $\chi A,\chi q$ above and
\eqref{hf:packet} yield
\[
 \sup_{[0,E_+]}\|\nabla D_+\|_\infty\leq C_0G_+,\qquad
 \sup_{I_+}\|\nabla(\mathbf{v}_+-\mathbf{v})\|_\infty\leq C_0\sqrt{G_+}.
\]
Summation on the nested intervals yields \eqref{rn:global} with the
constant chosen above.

\smallskip\noindent\emph{The corrected particle.}
Let $y(t)=\bar \Xi^{-1}(t,x_+(t))$. By \eqref{hf:overlap},
\eqref{hf:force} and \eqref{hf:phase},
\[
 |y(t)-y_*|\leq P/M,\qquad M|\phi_0(y(t))|\leq PK/M .
\]
Thus $\chi(y(t))=1$ and $\Theta_{p_+}(M\phi_0(y(t)))=1+O(PK/M)$.
The slow coefficients differ from their values at $y_*$ by $O(PK/M)$.
By \eqref{hf:overlap} and \eqref{hf:physical},
$|x_+-x|\,\|D^2(\mathbf v,\varrho)\|_\infty\leq PN^{1+1/(4\ell)}/M\leq PK/M$.
Hence on $[a,E_+]$,
\begin{equation}\label{rn:marked}
 \begin{aligned}
 &(\nabla \mathbf{v}_+,\nabla\varrho_+)(t,x_+(t))
       -(\nabla \mathbf{v},\nabla\varrho)(t,x(t))\\
 &\qquad=(A Jn\otimes n,\sigma k)(t,y_*)+O(PN^{-1/20}).
 \end{aligned}
\end{equation}
On $I_+$, \eqref{rn:global} implies
$\|\nabla\mathbf v\|_\infty/\Omega'\lesssim G^{-1/20}$ and
$\|\nabla\varrho\|_\infty/G_+\lesssim G^{-1/10}$.
The release radii differ by $O(P/M)$, so $\Omega_+/\Omega'=1+O(P/M)$.
By \eqref{rn:slow}, \eqref{rn:after} and \eqref{rn:marked}, the left-hand side of
\eqref{rn:prep} at stage $j+1$ is at most
$C_{d_*}G^{-1/20}+PN^{-1/20}\leq\tfrac12\delta_+^{10}$ by \eqref{lim:rates}.

\smallskip\noindent\emph{The two inverses at a completed stage.}
At each completed stage $i$, \eqref{rn:global}, Lemma~\ref{ry:deform}(i),
the bounded initial charts and
$F_{i,t}=(\nabla \mathbf{v}_i\circ \Xi_i)F_i$ imply
\[
 \|F_i\|_\infty+\|F_i^{-1}\|_\infty+\|\nabla_y Q_i\|_\infty\lesssim G_i,
 \qquad \|F_{i,t}\|_\infty\lesssim G_i^2 ,
\]
where $F_i=D_y\Xi_i$ and $Q_i=\varrho_i(0)\circ \Xi_i(0)$.
This supplies the low-order material bound for the next step.

Fix $a_i<T\leq E_i$. Initial rest, \eqref{rn:allowance} and
\eqref{hf:force} imply \eqref{ln:jac} after filtering. For \eqref{ln:small}
we test the wave directly in the norm $\|FY\|_2$ of the filtered flow
$\Xi=\bar \Xi_i$, where $F=D_y\Xi$ and $g_0=\nabla_y(\bar\varrho_i\circ \Xi)$.

Let $M=N_i$. In the same aligned chart write $\Xi_o=\bar \Xi_{i-1}$,
$K=N_{i-1}^{5/4}$ for $i\geq1$. For $i=0$ take the stationary background
and $K=1$. Let $\phi=\phi_0\circ \Xi_o^{-1}$, $k=\nabla_x\phi$ and
$\Psi=\phi\circ \Xi$. Since $\|k\|_\infty+K^{-1}\|Dk\|_\infty\leq P$,
replacing $\Xi_i$ by $\Xi$ in \eqref{hf:phase} costs at most $PM^{1-4\ell_i/5}$
by \eqref{hf:force}. Hence
\[
 M\|\Psi-\phi_0\|_\infty+
 \|F^T(k\circ \Xi)-\nabla_y\phi_0\|_\infty\leq PK/M .
\]
On the support of $\chi\circ \Xi_o^{-1}\circ \Xi$, both $y$ and
$\Xi_o^{-1}(t,\Xi(t,y))$ lie in the affine disk, since their distance is
at most $P/M$ by the path bounds. Write $n_o=\nabla_y\phi_0$ there,
so $n_o=|n_o|(1,0)$ and $|k\circ \Xi|^{-1}\leq P$.
The common factor in the action of the leading gradients in
\eqref{hf:packet} on $FY$ therefore satisfies
\[
 \Theta_{p_i}(M\Psi)\frac{(k\circ \Xi)\cdot FY}{|k\circ \Xi|}
 =\Theta_{p_i}(M\phi_0)\frac{|n_o|Y_1}{|k\circ \Xi|}+O(PK/M)|Y| .
\]
Indeed $\|\Theta_{p_i}'\|_\infty\leq P$ and
$|n_o|/|k\circ \Xi|\leq\|D_y\Xi_o\|_\infty\lesssim G_i$.
Pulling back $e_z$ at release yields $|n_o|^{-1}\lesssim G_i$,
also immediate for the initial wave. On the disk $M\phi_0=M|n_o|y_1+\beta$
for a constant $\beta$. Applying \eqref{ln:fejer} on the whole strip to this affine
function with $L=\lfloor M\rfloor$, then restricting to the disk, yields
\[
 \|\Theta_{p_i}(M\phi_0)Y_1\|_{L^2(\mathrm{disk})}
 \lesssim (G_i/p_i)^{1/2}\|Y\|_2, \qquad Y \in P_L\mathcal S.
\]
For $Y=(0,w)$ the product vanishes.

Write $\Delta=T-a_i$. In
\[
 (F_tY,g_0\cdot Y)=
 \big((\nabla\bar{\mathbf{v}}_i\circ \Xi)FY,(\nabla\bar\varrho_i\circ \Xi)\cdot FY\big)
\]
the preceding fields act directly on $FY$. For the increments use
\eqref{hf:force}, \eqref{hf:packet} and the preceding estimate, with
\eqref{pf:gradients} for the first wave. The amplitude, the ratio
$|n_o|/|k\circ\Xi|$, the Fej\'er bound and $\|F^{-1}\|_\infty$ contribute
$G_i\cdot G_i\cdot(G_i/p_i)^{1/2}\cdot G_i=G_i^{7/2}p_i^{-1/2}$
up to a constant independent of the degree. For either class of nonzero tests,
\[
 \frac{\Delta\|F_tY\|_2+\Delta^2 B_{\max}\|g_0\cdot Y\|_2}{\|FY\|_2}
 \lesssim \Delta\sqrt{G_{i-1}}+\Delta^2G_{i-1}
          +G_i^{7/2}p_i^{-1/2}+PK/M .
\]
For $i\geq1$, $[a_i,T]\subset I_{i-1}$ and
$\Delta\leq d_*/(\delta_i\sqrt{G_i})$, so
\[
 \Delta\sqrt{G_{i-1}}+\Delta^2G_{i-1}
 \lesssim \delta_i^{-1}G_{i-1}^{-1/20}+\delta_i^{-2}G_{i-1}^{-1/10}.
\]
These terms vanish on the stationary background for $i=0$.
By \eqref{rn:degree}, $G_i^{7/2}p_i^{-1/2}\leq G_i^{-9/2}$, and
$K/M=N_{i-1}^{-3/20}$ for $i\geq1$, $K/M=N_0^{-1}$ for $i=0$.
Thus \eqref{lim:rates} bounds the quotient by $1/8$ uniformly in $T$.
Both inverses hold at every completed stage. The corrected displacement
belongs to $C_t^2H^{4\ell_j+8}$, which suffices for the next smoothing step.
\end{proof}

\section{The singular limit and the terminal circle}\label{sec:limit}

\begin{proof}[Proof of Theorem~\ref{intro:main}]
\emph{Convergence of the fields and paths.}
By Proposition~\ref{rn:strip} and \eqref{lim:rates},
$I_{j+1}\subset I_j$ and $|I_j|=d_*/(\delta_j\sqrt{G_j})\to0$.
Thus $\bigcap_j I_j=\{T_*\}$ with $0<a_1<T_*<E_0$, $a_j\to T_*^-$ and $E_j\to T_*^+$.
We compare the fields on their common interval $[0,T_*]$.
Write $D_j=(\mathbf{v}_{j+1}-\mathbf{v}_j,\varrho_{j+1}-\varrho_j)$.
Let $P_j\leq N_j^{1/(4\ell_j)}$ bound the prefactors in
\eqref{hf:overlap} and \eqref{hf:packet}.
For $N=N_j$, $M=N_{j+1}$ let $K=N^{5/4}$ and $H=N^{19/20}$.
Let $A_j(t)$ be the image of the label rectangle under $\bar\Xi_j(t)$.
Conservation of $r\,dz\,dr$ and $r\geq r_->0$ imply
$|A_j(t)|\lesssim\int_{A_j(t)}r\,dz\,dr\lesssim(KH)^{-1}=N_j^{-11/5}$.
By \eqref{hf:overlap} and \eqref{hf:packet},
\[
 \|D_j\|_\infty\leq P_j/M,\qquad
 |\nabla D_j(t,y)|\lesssim P_j\big(\mathbf{1}_{A_j(t)}(y)+K/M\big).
\]
Taking the $L^p$ norm, for $1\leq p<\infty$ we obtain
\begin{equation}\label{lim:sobolev}
 \|D_j\|_{C([0,T_*];W^{1,p}(D))}
 \lesssim P_j\big(N_j^{-11/(5p)}+N_j^{-3/20}\big).
\end{equation}
Since $\ell_j\to\infty$, the right side is summable. Thus $(\mathbf v_j,\varrho_j)\to(\mathbf v,\varrho)$
in $C_tW^{1,p}$ for every finite $p$ and in $C_tC^\alpha$ for $0<\alpha<1$ by
Morrey's inequality with $p>2/(1-\alpha)$ \cite[Ch.~4]{adams}.
The path estimate \eqref{hf:overlap} is uniform in the common initial labels.
In particular the marked paths have a limit $x$ with
\begin{equation}\label{lim:paths}
 \|x-x_j\|_\infty\leq\sum_{i\geq j}P_i/N_{i+1}\leq N_{j+1}^{-1+o(1)} .
\end{equation}
Indeed each summand is at most $N_{i+1}^{-1+5/(28\ell_j)}$ and $N_{i+1}=N_{j+1}^{(7/5)^{i-j}}$.
The seed speed is at most $P_{\ell_0}(G_0)/N_0$. For large $B_{\rm init}$,
$\|x-x'_*\|_\infty\leq E_0P_{\ell_0}(G_0)/N_0+\sum_{i\geq0}P_i/N_{i+1}
<\tfrac12\operatorname{dist}(x'_*,\partial D)$.

Fix an integer $k\geq1$. Before release, for $j$ large enough that $4\ell_j\geq2k$,
\eqref{hf:overlap} and \eqref{hf:physical} imply
$\|D_j\|_{C_tL^\infty}\leq N_j^{-\ell_j/20}$ and
$\|D_j\|_{C_tC^{2k}}\leq N_j^{o(1)}M^{2k-1}$ on $[0,a_j]$.
Here $M^{(2k-1)/(4\ell_{j+1})}=N_j^{o(1)}$. Spatial interpolation \cite[Lecture~II]{nir} yields
\begin{equation}\label{lim:cauchy}
 \|D_j\|_{C([0,a_j];C^k)}
 \lesssim_k N_j^{-\ell_j/40+o(1)}M^{k-1/2}+N_j^{-\ell_j/20}
 \leq N_j^{-2}.
\end{equation}
For $S<T_*$ choose $j_0$ so that $S<a_{j_0}$ and \eqref{lim:cauchy} holds for all $j\geq j_0$.
Then $\sum_{j\geq j_0}\|D_j\|_{C([0,S];C^k)}\leq\sum_{j\geq j_0}N_j^{-2}<\infty$.
The weighted projection $\mathbb P_r$ of Section~\ref{sec:handoff} is bounded on each Sobolev space used here
by the Neumann estimate \cite{adn}. Passing to the limit in the time integrals yields
\[
 \mathbf{v}_t=\mathbb P_r(B\varrho-\mathbf{v}\cdot\nabla \mathbf{v}),\qquad
 \varrho_t=-\mathbf{v}\cdot\nabla\varrho,\qquad \mathbf{v}(0)=0.
\]
The complementary projection recovers $\nabla p_{\mathrm m}$. Repeated differentiation
in time yields a smooth solution of \eqref{intro:reduced}. Likewise,
$x(t)=x'_*+\int_0^t \mathbf{v}(s,x(s))\,ds$.

Take $C>1+r_*^3\|\varrho(0)\|_\infty$ in Section~\ref{sec:swirl}.
By transport and continuity, $\Gamma^2=C+r_*^3\varrho\geq1$ on $[0,T_*]$.
Since $u^\theta=\Gamma/r$, $r\geq r_->0$ and $\nabla\Gamma=r_*^3\nabla\varrho/(2\Gamma)$,
we obtain $u\in C_tW^{1,p}\cap C_tC^\alpha$ with smooth pure-swirl data.
For $x(t)=(z(t),r(t))$ and initial azimuth $\theta_0$, the full trajectory is
\[
 X_*(t)=\big(z(t),r(t)\cos\theta(t),r(t)\sin\theta(t)\big),\qquad
 \theta(t)=\theta_0+\int_0^t u^\theta(s,x(s))/r(s)\,ds .
\]
Thus $x_*=X_*(0)$ and $X_*(t)\to X_*(T_*)\in\mathcal C_*$ over $x_\infty=x(T_*)$.

\medskip\noindent\emph{The rate along the marked particle.}
Sum \eqref{rn:onesided} using \eqref{lim:cauchy}. By \eqref{hf:physical} and
\eqref{lim:paths}, transferring the stage gradient to $x(t)$ costs
$\|D^2\varrho_j\|_\infty\|x-x_j\|_\infty\leq N_j^{-2/5+o(1)}$.
Together with \eqref{rn:prep} this yields
\begin{equation}\label{lim:stage}
 \begin{aligned}
 \partial_r\varrho(t,y)&\leq\partial_r\varrho_j(t,y)+2^{1-j}
       &&(t<T_*,\ y\in\overline D),\\
 -\partial_r\varrho_j(t,x(t))&=(1+o(1))G_j &&(a_j\leq t\leq T_*).
 \end{aligned}
\end{equation}
Along the marked particle $\Gamma=\Gamma_*:=\Gamma(0,x'_*)$.
By \eqref{intro:axial} and \eqref{lim:stage}, $W(t):=-\omega_z(t,X_*(t))\gtrsim G_j$ on $[a_j,T_*)$.
On $[a_j,a_{j+1}]$, \eqref{lim:cauchy} bounds the gradient tail after stage $j+1$ by
$\sum_{i\geq j+1}N_i^{-2}=o(1)$.
The path estimate above at $j+1$, \eqref{rn:marked} and \eqref{rn:prep} therefore yield
$-\partial_r\varrho(t,x(t))=(1+o(1))G_j-(\sigma k_r)(t,y_*)$ uniformly on this interval.
Since $k(a_j,y_*)=e_z$, \eqref{intro:axial} yields $W(a_j)/G_j\to r_*^3/(2r_\infty\Gamma_*)$.
Now $G_j/G_{j+1}\to0$ and $q_*(a_{j+1})=G_{j+1}$. Proposition~\ref{ry:return}(iii) implies
\[
 \frac{W(t)}{W(a_{j+1})}=\frac{\gamma}{2}e^{1-2/\gamma}+o(1),\qquad
 \gamma=\frac{t-a_j}{\tau_j},\qquad a_j+\tau_j\leq t\leq a_{j+1}.
\]
In particular $W(t)\gtrsim G_{j+1}$ there.

Let $s_j=T_*-a_j$. Since $s_{j+1}\leq E_{j+1}-a_{j+1}\lesssim G_j^{-1/20}\tau_j$,
\eqref{rn:time} yields $s_j=(2+o(1))\tau_j$. Also $2^j\delta_j\to d_\infty>0$
since $\sum_j|\log(2\delta_{j+1}/\delta_j)|\lesssim\sum_j\delta_j^2<\infty$.
By \eqref{hf:force} and \eqref{lim:paths}, $\bar r_j\to r_\infty$, so
$s_j^2G_j\delta_j^2\to4/b(r_\infty)$ and $\Lambda(a_j)=(\tfrac12+o(1))\log G_j$.
Since $(11/10)^{\beta_*}=4$ and $b(r_\infty)=(r_*/r_\infty)^3$, \eqref{lim:rates} yields
\[
 \frac{W(a_j)}{R(a_j)}\to
 \frac{2r_\infty^2}{\Gamma_* d_\infty^2(\tfrac12\log G_0)^{\beta_*}}>0 .
\]
Up to $a_j+\tau_j$, $R(t)\sim R(a_j)\sim G_j$ and thereafter
$R(t)\leq R(a_{j+1})\sim G_{j+1}$ (Figure~\ref{fig:stage-windows}). The two bounds on $W$
and the release limit imply (ii).

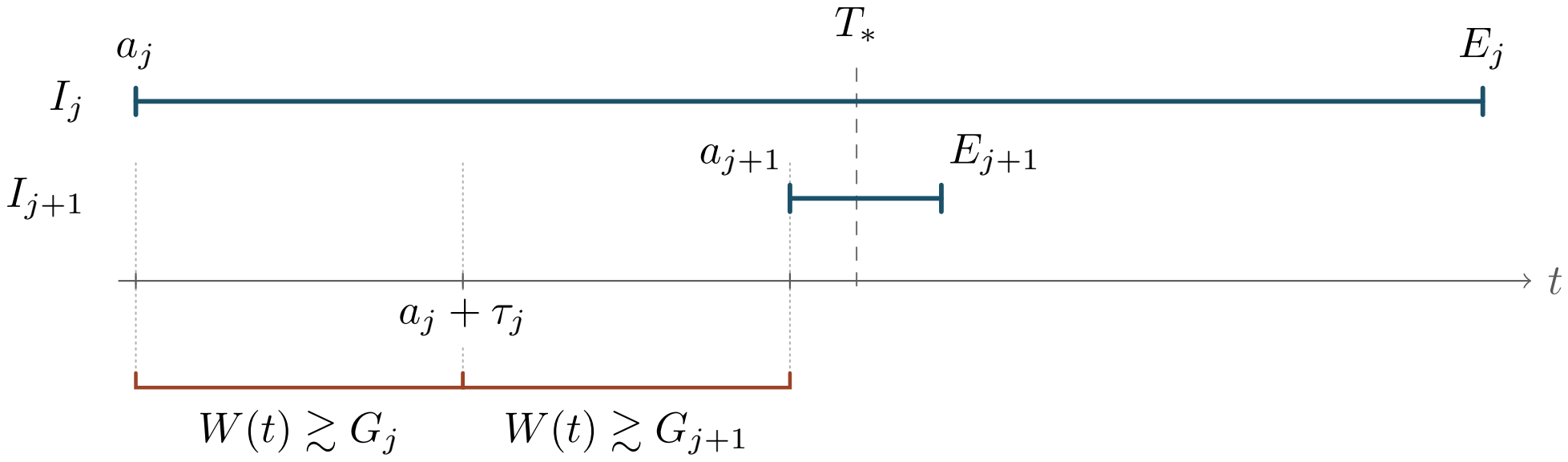
\begin{figure}[tbp]
\centering
\begin{tikzpicture}[x=1cm,y=1cm,font=\small,line cap=round]
  \draw[black!30,densely dotted] (0,.97)--(0,-.85);
  \draw[black!30,densely dotted] (2.7,.97)--(2.7,-.85);
  \draw[black!30,densely dotted] (5.4,.97)--(5.4,-.85);
  \draw[black!55,dashed] (5.95,-.04)--(5.95,1.80);
  \node[above] at (5.95,1.83) {$T_*$};

  \node[anchor=east] at (-.28,1.48) {$I_j$};
  \draw[mechanismBlue,line width=1.1pt] (0,1.48)--(11.12,1.48);
  \foreach \x in {0,11.12} \draw[mechanismBlue,line width=1.1pt] (\x,1.37)--(\x,1.59);
  \node[above] at (0,1.61) {$a_j$};
  \node[above] at (11.12,1.61) {$E_j$};

  \node[anchor=east] at (-.28,.68) {$I_{j+1}$};
  \draw[mechanismBlue,line width=1.1pt] (5.4,.68)--(6.65,.68);
  \foreach \x in {5.4,6.65} \draw[mechanismBlue,line width=1.1pt] (\x,.57)--(\x,.79);
  \node[anchor=south east,inner sep=1.5pt] at (5.4,.81) {$a_{j+1}$};
  \node[anchor=south west,inner sep=1.5pt] at (6.65,.81) {$E_{j+1}$};

  \draw[->,black!65] (-.14,0)--(11.52,0) node[right] {$t$};
  \foreach \x in {0,2.7,5.4} \draw[black!65] (\x,-.06)--(\x,.06);
  \node[below,fill=white,inner sep=2pt] at (2.7,-.07) {$a_j+\tau_j$};

  \draw[mechanismRust,line width=.85pt] (0,-.76)--(0,-.88)--(2.7,-.88)--(2.7,-.76);
  \draw[mechanismRust,line width=.85pt] (2.7,-.76)--(2.7,-.88)--(5.4,-.88)--(5.4,-.76);
  \node[below] at (1.35,-.93) {$W(t)\gtrsim G_j$};
  \node[below] at (4.05,-.93) {$W(t)\gtrsim G_{j+1}$};
\end{tikzpicture}
\caption{Two successive intervals $I_i=[a_i,E_i]$, shown schematically.
The release times increase to $T_*$ and the endpoints decrease to $T_*$.
Along the marked particle the old slope supplies the lower bound for
$W(t)=-\omega_z(t,X_*(t))$ up to $a_j+\tau_j$.
From this time to the next release $a_{j+1}=a_j+(2+O(\delta_j^2))\tau_j$,
the incident wave already supplies the larger slope $G_{j+1}$.}
\label{fig:stage-windows}
\end{figure}

\medskip\noindent\emph{The terminal circle.}
Fix $A>0$. By \eqref{lim:stage} we may choose $j$ so large that
$\partial_r\varrho_j(T_*,x_\infty)+2^{1-j}<-2A$.
By continuity of this fixed stage, $\partial_r\varrho(t,y)\leq-A$ near
$(T_*,x_\infty)$ for $t<T_*$. As $A$ is arbitrary, \eqref{intro:axial}
and axisymmetry imply that $\omega_z(t,x)\to-\infty$ jointly as
$t\to T_*^-$ and $\operatorname{dist}(x,\mathcal C_*)\to0$.
Since $u^\theta/r$ is bounded, the same holds for
$\partial_r u^\theta=\omega_z-u^\theta/r$.
Consequently, for every $A>0$, all $t<T_*$ sufficiently close to $T_*$
and all sufficiently small $|h|>0$,
\[
 \frac{u^\theta(t,z_\infty,r_\infty+h)-u^\theta(t,z_\infty,r_\infty)}{h}
 =\int_0^1\partial_r u^\theta(t,z_\infty,r_\infty+\xi h)\,d\xi
 \leq-A .
\]
Let $t\to T_*^-$ at fixed $h$. Uniform convergence preserves the bound $-A$
for either sign of $h$. Since $A$ is arbitrary, the terminal quotient tends to $-\infty$ as $h\to0$.
\end{proof}

\begin{corollary}[Regularity off the terminal circle]\label{lim:offring}
Every spatial derivative of $u$ extends continuously to $t=T_*$ locally on
$\mathcal D\setminus\mathcal C_*$, including at both walls.
\end{corollary}
\begin{proof}
Fix $y_0\in\overline D$ with $|y_0-x_\infty|=4d>0$ and take $t_0<T_*$ so that
$|x(t)-x_\infty|<d$ for $t\geq t_0$. By \eqref{hf:force}, \eqref{lim:paths}
and \eqref{hf:packet}, for all large $j$ the leading packet is supported within
$P_j/H<d$ of $\bar x_j(t)$ and $|\bar x_j(t)-x(t)|<d$.
Thus the leading term vanishes on $B_d(y_0)\cap\overline D$, where
$|\nabla D_j|\lesssim P_jK/M$.
Since $\sum_jP_jN_j^{-3/20}<\infty$, $\nabla\mathbf v$ and $\nabla\varrho$ are uniformly bounded there.

Let $L=\nabla \mathbf{v}$, $\omega_m=\partial_z u^r-\partial_r u^z$ and
$W=(\omega_m/r,\nabla\varrho)$. By \eqref{intro:reduced},
\[
 D_tW=\big((b/r)\partial_z\varrho,-L^T\nabla\varrho\big),\qquad
 \operatorname{div}\mathbf{v}=-u^r/r,\qquad \operatorname{curl}\mathbf{v}=rW_1 .
\]
We bound $D^k(W,L)$ in $L^2$ on successively smaller relative balls.
Assume the orders below $k\geq1$ are bounded on a larger ball $B$. Take
$\chi(t,y)=\eta(|y-y_0|+A(t-t_0))$ with $A>\|\mathbf v\|_\infty$ and $\eta$ a smooth
nonincreasing cutoff. Choose $\eta$ and $t_0$ so that $0\leq\chi\leq1$,
$\chi=1$ on the smaller ball and $\operatorname{supp}\chi\subset B$ up to $T_*$.
Then $D_t\chi\leq0$. At a wall restrict $\chi$ to the strip.

Apply \eqref{ln:divcurl} at order $k+1$ to the tangent field $\chi \mathbf{v}$,
interchanging the strip coordinates. Derivatives on $\chi$ and the term
$u^r/r$ require at most $k$ derivatives of $\mathbf{v}$. Consequently
\begin{equation}\label{lim:divcurl}
 \|\chi D^kL\|_2\lesssim 1+\|\chi D^kW\|_2 .
\end{equation}
Differentiating the transport equation produces products
$D^i L\,D^{k-i}W$, $0\leq i\leq k$. The first derivative bounds control
the undifferentiated factors. For each component $Z$ of $D^iL$ or $D^iW$, $1\leq i<k$, the Sobolev
embedding $W^{1,1}(D)\hookrightarrow L^2(D)$ on the strip \cite[Ch.~4]{adams},
the induction hypothesis and \eqref{lim:divcurl} yield
\[
 \|\sqrt\chi Z\|_4^2=\|\chi|Z|^2\|_2
 \lesssim\|Z\|_{L^2(B)}^2+\|Z\|_{L^2(B)}\|\chi DZ\|_2
 \lesssim 1+\|\chi D^kW\|_2 .
\]
H\"older's inequality now bounds $\|\chi D^i L\,D^{k-i}W\|_2$ by the same
quantity. Test the differentiated equation against $\chi^2D^kW$ with
$d\mu=r\,dz\,dr$. Slip, $\operatorname{div}(r\mathbf{v})=0$ and $D_t\chi\leq0$ yield
\[
 \frac{d}{dt}\|\chi D^k W\|_{L^2(d\mu)}^2
 \lesssim 1+\|\chi D^k W\|_{L^2(d\mu)}^2 .
\]
Gronwall's inequality and \eqref{lim:divcurl} yield local uniform bounds for
$D^k(W,L)$ at every fixed order. On a smaller relative ball $B'$ and for $m\geq1$, let
$f=(\mathbf{v},\varrho)(t)-(\mathbf{v},\varrho)(t')$. Interpolation and the uniform higher
Sobolev bounds yield
\[
 \|f\|_{C^m(B')}\lesssim_m\|f\|_{H^{m+2}(B')}
 \lesssim_m\|f\|_{L^2(B')}^{1/2}\|f\|_{H^{2m+4}(B')}^{1/2}
 \to0\qquad \text{as } \ t,t'\to T_*^-.
\]
The same conclusion holds for $u$ by reconstruction, including at both walls.
\end{proof}

\subsection{Particle paths during the first stage}\label{sec:firstpaths}

\begin{figure}[htbp]
\centering
\begin{tikzpicture}[x=1cm,y=1cm,font=\small,line cap=round,line join=round,>=stealth,
  seedstart/.style={draw=mechanismBlue,fill=white,line width=.85pt},
  seedend/.style={draw=mechanismBlue,fill=mechanismBlue,line width=.55pt}]
  \node[font=\small\bfseries] at (0,3.03) {Leading azimuthal motion};
  \node[font=\small\bfseries] at (6.88,3.03) {Magnified meridional view};
  \fill[mechanismBlue!3] (-2.36,-1.35)
    arc[start angle=180,end angle=360,x radius=2.36,y radius=1.0856]
    --(2.36,1.35) arc[start angle=0,end angle=180,x radius=2.36,y radius=1.0856]
    --cycle;
  \foreach \z in {-1.35,1.35}{
    \draw[black!33] (0,\z) ellipse[x radius=2.36,y radius=1.0856];
    \draw[black!28] (0,\z) ellipse[x radius=.89,y radius=.4094];
  }
  \foreach \x in {-2.36,2.36}
    \draw[black!38] (\x,-1.35)--(\x,1.35);
  \foreach \x in {-.89,.89}
    \draw[black!26,densely dashed] (\x,-1.35)--(\x,1.35);
  \draw[black!30,densely dotted,->] (0,-1.95)--(0,2.62) node[right,text=black] {$z$};
  \draw[black!46,densely dotted] (0,0) ellipse[x radius=1.70,y radius=.782];
  \draw[black!37,densely dashed] (1.70,0)--(0,0)--(0,.782);
  \draw[black!50] (.20,0)--(.20,.095)--(0,.095);
  \node[font=\footnotesize,inner sep=1pt,fill=mechanismBlue!3] at (.46,.24) {$\pi/2$};
  \draw[black!40] (.89,1.35)--(1.45,1.81)--(2.43,1.81);
  \node[right,inner sep=2pt,font=\footnotesize] at (2.43,1.81) {$r_-$};
  \draw[black!40] (2.36,-1.12)--(2.64,-1.12);
  \node[right,inner sep=2pt,font=\footnotesize] at (2.64,-1.12) {$r_+$};
  \foreach \a in {0,120,240}{
    \draw[white,line width=2.8pt] ({1.70*cos(\a)},{.782*sin(\a)})
      arc[start angle=\a,delta angle=90,x radius=1.70,y radius=.782];
    \draw[mechanismBlue,line width=1.05pt] ({1.70*cos(\a)},{.782*sin(\a)})
      arc[start angle=\a,delta angle=90,x radius=1.70,y radius=.782];
    \draw[mechanismBlue,line width=1.05pt,->]
      ({1.70*cos(\a+57)},{.782*sin(\a+57)})
      arc[start angle={\a+57},delta angle=13,x radius=1.70,y radius=.782];
    \draw[seedstart] ({1.70*cos(\a)},{.782*sin(\a)}) circle[radius=2.05pt];
    \begin{scope}[shift={({1.70*cos(\a+45)},{.782*sin(\a+45)})}]
      \fill[mechanismRust] (0,.061)--(.061,0)--(0,-.061)--(-.061,0)--cycle;
    \end{scope}
    \draw[seedend] ({1.70*cos(\a+90)},{.782*sin(\a+90)}) circle[radius=2.05pt];
  }
  \begin{scope}[shift={(6.88,0)},x=.38cm,y=.38cm]
    \draw[black!50] (-6.55,-6.55) rectangle (6.55,6.55);
    \foreach \tick in {-6,-3,0,3,6}{
      \draw[black!12] (\tick,-6.52)--(\tick,6.52) (-6.52,\tick)--(6.52,\tick);
      \draw[black!55] (\tick,-6.55)--(\tick,-6.75)
        node[below,inner sep=1.3pt,text=black!85,font=\footnotesize] {$\tick$};
      \draw[black!55] (-6.55,\tick)--(-6.75,\tick)
        node[left,inner sep=1.3pt,text=black!85,font=\footnotesize] {$\tick$};
    }
    \node[right,inner sep=2.5pt] at (6.55,-6.55) {$Z$};
    \node[above,inner sep=2.5pt] at (-6.55,6.55) {$R$};
    \foreach \v/\h in {-6/-2.836098531,-3/-2.370643392,3/2.370643392,6/2.836098531}{
      \draw[mechanismBlue,line width=1.05pt] (0,\v)--({2*\h},{\v-2*\h});
      \draw[mechanismBlue,line width=1.05pt,->]
        ({.91*\h},{\v-.91*\h})--({1.35*\h},{\v-1.35*\h});
      \draw[seedstart] (0,\v) circle[radius=2.05pt];
      \begin{scope}[shift={({.5*\h},{\v-.5*\h})}]
        \fill[mechanismRust] (0,.16)--(.16,0)--(0,-.16)--(-.16,0)--cycle;
      \end{scope}
      \draw[seedend] ({2*\h},{\v-2*\h}) circle[radius=2.05pt];
    }
    \fill[mechanismBlue] (0,0) circle[radius=1.9pt];
    \node[below left,inner sep=2pt,font=\footnotesize] at (0,0) {$v=0$};
    \node[right,inner sep=3pt,font=\footnotesize] at (0,6) {$v=6$};
  \end{scope}
  \draw[seedstart] (.86,-3.42) circle[radius=2.05pt];
  \node[right,inner sep=4pt] at (.86,-3.42) {$\tau=0$};
  \fill[mechanismRust] (3.00,-3.359)--(3.061,-3.42)--(3.00,-3.481)--(2.939,-3.42)--cycle;
  \node[right,inner sep=4pt] at (3.00,-3.42) {$\tau=1/2$};
  \draw[seedend] (5.49,-3.42) circle[radius=2.05pt];
  \node[right,inner sep=4pt] at (5.49,-3.42) {$\tau=1$};
\end{tikzpicture}
\caption{Particle paths during the first stage. Left, the circular arcs
show the leading motion of the marked particle and two rotations a third
of a turn apart. The drawing holds $r=r_*$ and $z=z_*$ fixed and omits
the meridional drift of the marked particle.
The wall spacing is schematic.
Right, leading paths from \eqref{intro:seed-path} for the five initial
labels $v=0,\pm3,\pm6$. Halfway in time a particle has completed one
quarter of its leading meridional displacement. At the next release, $t=a_1$, the particle
with $v=3$ has crossed $r=r_*$, while the one with $v=6$ is still outside it.}
\label{fig:particle-paths}
\end{figure}
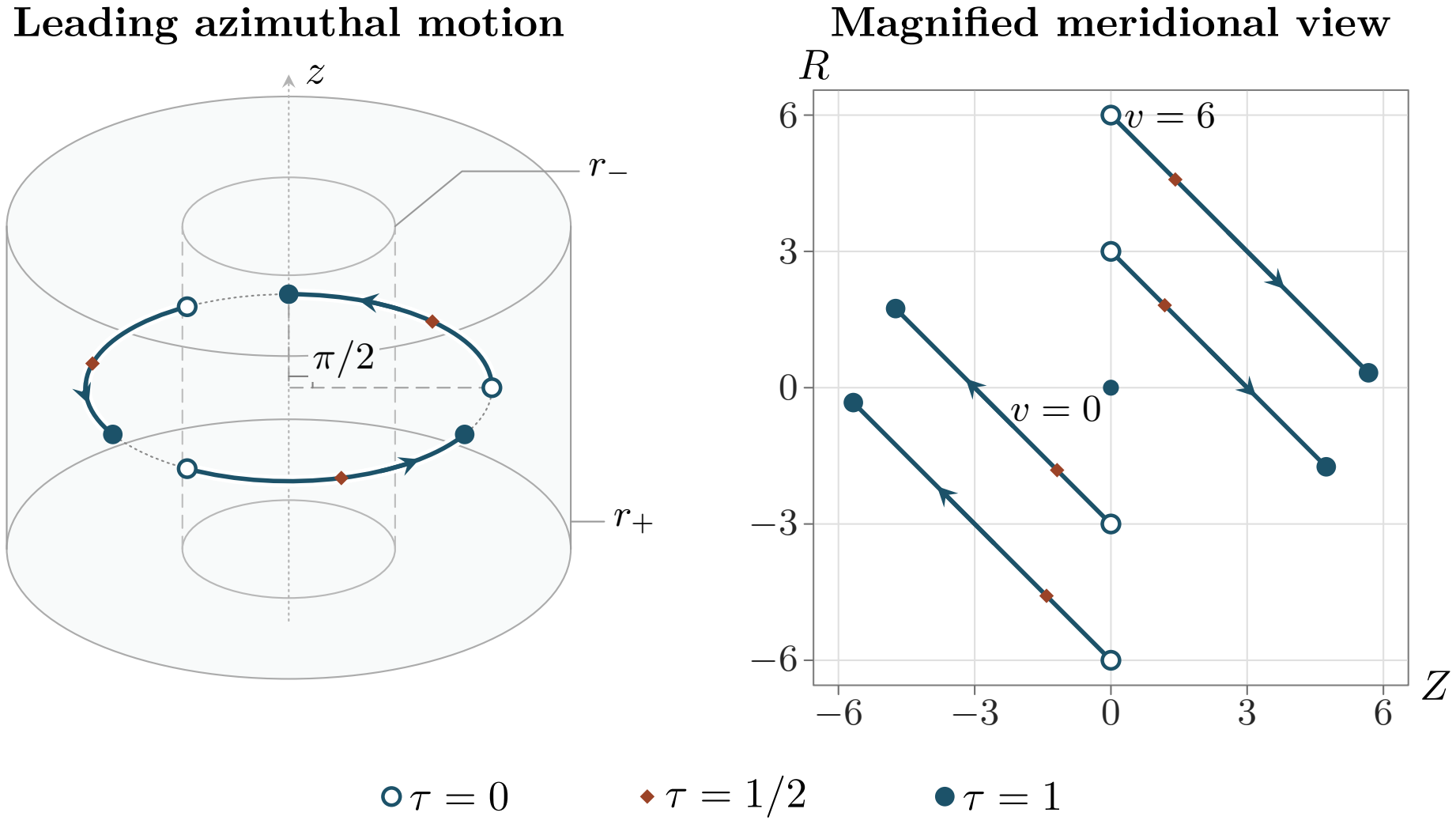

Let $N=N_0$ be the initial frequency, $p=p_0$ the Fej\'er degree and
$(\delta,m)=\nu_0$ the initial unit normal. Fix $L>0$. For $|v|\leq L$, let $x_v(t)=(z(t),r(t))$
be the meridional trajectory starting at $y_v=(z_*,r_v)$, where
$r_v^2=r_*^2+2r_*v/(Npm)$. In the rescaled coordinates
$Z=Np\delta(z-z_*)$, $R=Npm(r-r_*)$ and $\tau=t/a_1$, its path satisfies
\begin{equation}\label{intro:seed-path}
 (Z,R)=\bigl(2\tau^2\mathcal F(v),\,v-2\tau^2\mathcal F(v)\bigr)+O_L(\delta^2),
 \qquad \mathcal F(v)=\int_0^v\left(\frac{\sin(s/2)}{s/2}\right)^2\,ds,
\end{equation}
uniformly for $|v|\leq L$ and $0\leq\tau\leq1$ as $B_{\rm init}\to\infty$
with $\ell_0$ fixed (Figure~\ref{fig:particle-paths}).

On the stationary background $\chi(y_v)=1$ for bounded $v$ and large $N$,
$N\phi_0(y_v)=-v/p$, and $k=\nabla\phi_0(y_v)=(-\delta,-m r_v/r_*)$.
Write $x_{0,v}(t)$ for the corrected seed trajectory with this initial point.
In \eqref{pf:phaseflow}, $FJn=(\det F)Jk$ converts the displacement to
physical coordinates, and the seed curl amplitude is $A(t)=t b(r_v)k_zG_0$.
Integration and restoration of the initial label by \eqref{ep:restore} yield
\[
 x_{0,v}(t)=y_v+
 \frac{t^2 b(r_v)G_0 k_z}{2N|k|^2}\,\psi_p(-v/p)\,Jk
 +O(P/N^2).
\]
Indeed the restoration costs $O(P\eta_0/N)$ in physical coordinates,
with $\eta_0=N^{-\ell_0/5}$. By \eqref{hf:overlap} in common initial
labels, $|x_v-x_{0,v}|\leq\sum_{i\geq0}P_i/N_{i+1}
\lesssim N^{-7/5+1/(4\ell_0)}$ on $[0,a_1]$. The maps converge there to
the trajectories of the smooth limiting velocity by the integral flow equation.

Let $\gamma=t/\tau_0=\delta\sqrt{m b(r_*)G_0}\,t$ and
$\mathcal F_p(v)=p\psi_p(v/p)$. Substitution of $k$ in the preceding displacement,
using $r_v/r_*=1+O_L((Np)^{-1})$ and the oddness of $\psi_p$, yields
\[
 (Z,R)=\left(\tfrac12\gamma^2 \mathcal F_p(v),\,v-\tfrac12\gamma^2\mathcal F_p(v)\right)
       +O_L\!\left((Np)^{-1}+pP/N+Np\,N^{-7/5+1/(4\ell_0)}\right).
\]
The Fej\'er formula yields
\[
 \mathcal F_p'(v)=\frac{p}{p-1}
   \left(\frac{\sin(v/2)}{p\sin(v/(2p))}\right)^2-\frac{1}{p-1},
 \qquad \mathcal F_p(0)=0 ,
\]
with the ratio extended continuously at zero. Thus $\mathcal F_p=\mathcal F+O_L(p^{-1})$.
Here $p,P\leq\exp(C_{\ell_0} B_{\rm init}^2)$ and
$\log N\geq B_{\rm init}^3$. The spatial errors and $p^{-1}$ are
$o(\delta^2)$ by \eqref{rn:degree}. Since
$a_1/\tau_0=2+O(\delta^2)$ by \eqref{rn:time}, we obtain
\eqref{intro:seed-path}.

At $v=0$ the leading meridional displacement vanishes, so
$|x_v(t)-x'_*|\lesssim d:=P/N^2+\sum_{i\geq0}P_i/N_{i+1}$ throughout $[0,a_1]$.
Write $I(t)=\int_0^t r(s)^{-2}\,ds$ along this particle. Take
$\Gamma_*=\pi/(2I(a_1))$ and $C=\Gamma_*^2-r_*^3\varrho(0,x'_*)$.
This choice is admissible for large $B_{\rm init}$ since $a_1\to0$ and
$\|\varrho(0)\|_\infty=o(1)$ by Proposition~\ref{rn:strip}(iii) and \eqref{hf:overlap}.
Since $r(t)=r_*+O(d)$, the angular displacement satisfies
$\theta(t)-\theta_0=\Gamma_*I(t)=\pi I(t)/(2I(a_1))=\pi\tau/2+O(d/r_*)$
uniformly on $[0,a_1]$, with $\theta(a_1)-\theta_0=\pi/2$.

\begin{thebibliography}{99}

\bibitem{adams}
R.~A.~Adams and J.~J.~F.~Fournier,
\emph{Sobolev Spaces}, 2nd ed., Pure and Applied Mathematics 140,
Academic Press, 2003.

\bibitem{adn}
S.~Agmon, A.~Douglis, and L.~Nirenberg, Estimates near the boundary for solutions of elliptic
partial differential equations satisfying general boundary conditions. I. \emph{Comm. Pure
Appl. Math.} \textbf{12} (1959), 623--727.

\bibitem{abbous}
L.~Alp\"oge and T.~Buckmaster,
\href{https://cims.nyu.edu/~tristanb/boussinesq.pdf}{Blowup for the Boussinesq equations with smooth forcing}.
Preprint (2026).

\bibitem{abeuler}
L.~Alp\"oge and T.~Buckmaster,
\href{https://cims.nyu.edu/~tristanb/euler.pdf}{Blowup for the Euler equations with smooth forcing}.
Preprint (2026).

\bibitem{abc}
L.~Alp\"oge, T.~Buckmaster, and M.~P.~Coiculescu, Finite-time singularity formation for
the three-dimensional Euler equations.
\href{https://arxiv.org/abs/2611.26772}{arXiv:2611.26772} (2026).

\bibitem{arnold}
V.~Arnold, Sur la g\'eom\'etrie diff\'erentielle des
groupes de Lie de dimension infinie et ses applications \`a l'hydrodynamique des fluides parfaits.
\href{https://doi.org/10.5802/aif.233}{\emph{Ann. Inst. Fourier (Grenoble)}} \textbf{16} (1966), no.~1, 319--361.

\bibitem{bc1}
J.~Bang and A.~Cheskidov, Sharp ill-posedness of the Euler equations in Lorentz spaces.
\href{https://arxiv.org/abs/2605.16502}{arXiv:2605.16502} (2026).

\bibitem{bc2}
J.~Bang and A.~Cheskidov, Sharp finite-time blow-up for unforced axisymmetric Euler without
swirl via multiscale data. \href{https://arxiv.org/abs/2611.18151}{arXiv:2611.18151} (2026).

\bibitem{bkm}
J.~T.~Beale, T.~Kato, and A.~Majda, Remarks on the breakdown of smooth solutions for the 3-D
Euler equations. \emph{Comm. Math. Phys.} \textbf{94} (1984), 61--66.

\bibitem{bb}
J.-P.~Bourguignon and H.~Brezis, Remarks on the Euler equation. \emph{J. Funct. Anal.}
\textbf{15} (1974), 341--363.

\bibitem{chenI}
J.~Chen, Asymptotically self-similar blowup for 3D incompressible Euler with $C^{1,1/3-}$
velocity I: $C^\infty$ 1D limiting profiles.
\href{https://arxiv.org/abs/2605.15149}{arXiv:2605.15149} (2026).

\bibitem{chenII}
J.~Chen, Asymptotically self-similar blowup for 3D incompressible Euler with $C^{1,1/3-}$
velocity II: 3D profiles, blowup, and limiting behavior.
\href{https://arxiv.org/abs/2605.15130}{arXiv:2605.15130} (2026).

\bibitem{chenhou}
J.~Chen and T.~Y.~Hou, Singularity formation in 3D Euler equations with smooth initial data
and boundary. \emph{Proc. Natl. Acad. Sci. USA} \textbf{122} (2025), e2500940122.

\bibitem{chenhouI}
J.~Chen and T.~Y.~Hou, Stable nearly self-similar blowup of the 2D Boussinesq and 3D Euler
equations with smooth data I: Analysis.
\href{https://arxiv.org/abs/2210.07191v4}{arXiv:2210.07191v4} (2026).

\bibitem{chenhouII}
J.~Chen and T.~Y.~Hou, Stable nearly self-similar blowup of the 2D Boussinesq and 3D Euler
equations with smooth data II: Rigorous numerics. \emph{Multiscale Model. Simul.} \textbf{23}
(2025), 25--130. Revised version,
\href{https://arxiv.org/abs/2305.05660v3}{arXiv:2305.05660v3} (2026).

\bibitem{chx}
X.~Chen, H.~Hou, and H.~Xiang, On finite-time blow-up of the 2D inviscid Boussinesq equations.
Hexagon preprint \href{https://hexagonmath.org/2611.00792v1}{2611.00792v1} (2026).

\bibitem{cdp}
A.~Cheskidov, M.~Dai, and S.~Palasek, Instantaneous Type I blow-up and non-uniqueness of
smooth solutions of the Navier--Stokes equations.
\href{https://arxiv.org/abs/2511.09556v2}{arXiv:2511.09556v2} (2026).

\bibitem{cdpcascade}
A.~Cheskidov, M.~Dai, and S.~Palasek, Cascade mechanisms for Navier--Stokes blow-up.
\href{https://arxiv.org/abs/2609.26790v1}{arXiv:2609.26790v1} (2026).

\bibitem{cl}
A.~Cheskidov and X.~Luo, \href{https://doi.org/10.1007/s00222-022-01116-x}{Sharp nonuniqueness
for the Navier--Stokes equations}. \emph{Invent. Math.} \textbf{229} (2022), 987--1054.

\bibitem{cmz}
D.~C\'ordoba and L.~Mart\'inez-Zoroa, Blow-up for the incompressible 3D-Euler equations
with uniform $C^{1,1/2-\varepsilon}\cap L^2$ force.
\href{https://arxiv.org/abs/2309.08495}{arXiv:2309.08495} (2023).

\bibitem{cmzz}
D.~C\'ordoba, L.~Mart\'inez-Zoroa, and F.~Zheng,
Finite time singularities to the 3D
incompressible Euler equations for solutions in
$C^\infty(\mathbb R^3\setminus\{0\})\cap C^{1,\alpha}\cap L^2$.
\href{https://doi.org/10.1007/s40818-025-00214-2}{\emph{Ann. PDE}} \textbf{11} (2025), Paper No.~19.

\bibitem{cc}
A.~D.~D.~Craik and W.~O.~Criminale,
Evolution of wavelike disturbances in shear flows: a class of exact solutions of the Navier--Stokes equations,
\href{https://doi.org/10.1098/rspa.1986.0061}{\emph{Proc. Roy. Soc. London Ser.~A}} \textbf{406} (1986), 13--26.

\bibitem{dls}
C.~De Lellis and L.~Sz\'ekelyhidi Jr.,
\href{https://doi.org/10.1007/s00222-012-0429-9}{Dissipative continuous Euler flows}.
\emph{Invent. Math.} \textbf{193} (2013), 377--407.

\bibitem{ebin}
D.~G.~Ebin and J.~E.~Marsden, Groups of diffeomorphisms and the motion of an incompressible
fluid. \emph{Ann. of Math.} (2) \textbf{92} (1970), 102--163.

\bibitem{elgindi}
T.~M.~Elgindi, Finite-time singularity formation for $C^{1,\alpha}$ solutions to the
incompressible Euler equations on $\mathbb R^3$. \emph{Ann. of Math.} (2) \textbf{194} (2021),
647--727.

\bibitem{egm}
T.~M.~Elgindi, T.-E.~Ghoul, and N.~Masmoudi,
On the stability of self-similar blow-up for
$C^{1,\alpha}$ solutions to the incompressible Euler equations on $\mathbb R^3$.
\href{https://arxiv.org/abs/1910.14071}{\emph{Camb. J. Math.}} \textbf{9} (2021), 1035--1075.

\bibitem{ep}
T.~M.~Elgindi and F.~Pasqualotto, From instability to singularity formation in incompressible fluids.
\href{https://arxiv.org/abs/2310.19780}{arXiv:2310.19780} (2023).


\bibitem{gt}
D.~Gilbarg and N.~S.~Trudinger, \emph{Elliptic Partial Differential Equations of Second
Order}, second edition. Springer, Berlin, 1983.

\bibitem{houinterior}
T.~Y.~Hou,
\href{https://arxiv.org/abs/2107.05870}{Potential singularity of the 3D Euler equations in the interior domain},
\emph{Found. Comput. Math.} \textbf{23} (2023), 2203--2249.

\bibitem{lh}
A.~Lifschitz and E.~Hameiri,
Local stability conditions in fluid dynamics,
\href{https://doi.org/10.1063/1.858153}{\emph{Phys. Fluids A}} \textbf{3} (1991), 2644--2651.

\bibitem{luohou}
G.~Luo and T.~Y.~Hou, Potentially singular solutions of the 3D axisymmetric Euler equations.
\emph{Proc. Natl. Acad. Sci. USA} \textbf{111} (2014), 12968--12973.

\bibitem{nir}
L.~Nirenberg, On elliptic partial differential equations. \emph{Ann. Scuola Norm. Sup. Pisa
Cl. Sci.} (3) \textbf{13} (1959), 115--162.

\bibitem{openai}
OpenAI,
\href{https://cdn.openai.com/pdf/315b36cd-ec98-4023-8342-93345194ece1/euler.pdf}{Finite time blowup for the Euler equation},
preprint, 2026.

\bibitem{rayleigh}
Lord Rayleigh, \href{https://doi.org/10.1098/rspa.1917.0010}{On the dynamics of revolving fluids}.
\emph{Proc. Roy. Soc. London Ser.~A} \textbf{93} (1917), 148--154.

\bibitem{swzz}
F.~Shao, D.~Wei, P.~Zhang, and Z.~Zhang, Self-similar blow-up solutions of $d$-dimensional
incompressible Euler equations with $C^{1,(1-2/d)-}$ velocity.
\href{https://arxiv.org/abs/2605.19716}{arXiv:2605.19716} (2026).

\bibitem{swz}
F.~Shao, D.~Wei, and Z.~Zhang, Finite-time blow-up for axisymmetric Euler equations with
swirl. Preprint \href{https://arxiv.org/abs/2612.10322v1}{arXiv:2612.10322} (2026).

\bibitem{shkoller}
S.~Shkoller, Incompressible Euler blowup at the $C^{1,1/3}$ threshold.
\href{https://arxiv.org/abs/2603.10945}{arXiv:2603.10945} (2026).

\bibitem{taylor1923}
G.~I.~Taylor,
\href{https://doi.org/10.1098/rsta.1923.0008}{Stability of a viscous liquid
contained between two rotating cylinders}.
\emph{Philos. Trans. Roy. Soc. London Ser.~A} \textbf{223} (1923), 289--343.

\bibitem{zhengeuler}
F.~Zheng,
Finite-time blowup of the Euler equation without forcing.
\href{https://arxiv.org/abs/2610.02509}{arXiv:2610.02509} (2026).

\bibitem{zhengipm}
F.~Zheng, Finite-time blowup of the IPM equation from smooth initial data without forcing.
\href{https://arxiv.org/abs/2610.06544}{arXiv:2610.06544} (2026).

\end{thebibliography}
\end{document}